\documentclass[10pt,twoside,reqno,final]{affinedeformation-manuscript}

\usepackage[numbers,sort&compress]{natbib}

\hypersetup{
  colorlinks=true,
  linkcolor=black,
  citecolor=blue,
  filecolor=blue,
  urlcolor=blue
}

\graphicspath{{./figures/}}

\newcommand{\R}{\mathbb{R}}
\newcommand{\C}{\mathbb{C}}
\newcommand{\Hom}{\operatorname{Hom}}
\newcommand{\End}{\operatorname{End}}
\newcommand{\Sym}{\operatorname{Sym}}
\newcommand{\tr}{\operatorname{tr}}
\newcommand{\Ann}{\operatorname{Ann}}
\newcommand{\Sing}{\operatorname{Sing}}
\newcommand{\Spec}{\operatorname{Spec}}
\newcommand{\GL}{\operatorname{GL}}
\newcommand{\diag}{\operatorname{diag}}

\title{Right Primitive Cohomology and Deformation of Affine Manifolds}

\shorttitle{Right Primitive Cohomology and Affine Deformations}

\author[1]{Ming Li}
\author[1]{Kefeng Liu}

\affil{Mathematical Science Research Center, Chongqing University of Technology}
\author[2]{Cong Xu}
\affil{School of Mathematical Sciences, Chongqing Normal University}
\shortauthor{M. Li, K. Liu, C. Xu}

\date{}

\begin{document}

\maketitle
\thispagestyle{firststyle}

\begin{abstract}
We construct an elliptic differential graded Lie algebra of right primitive forms for deformations of flat torsion-free connections. Smooth families on a closed affine manifold admit local Kuranishi representatives depending smoothly on the parameters. At a compact Euclidean affine structure the obstruction map is exactly quadratic, and its real zero set gives the local marked deformation space. At such a structure, all sufficiently small deformations are geodesically complete precisely when the first Betti number vanishes. In dimension three we compute the equations for all eight real holonomy representations.
\end{abstract}

\tableofcontents

\section{Introduction and Main Results}
An \emph{affine manifold} is a smooth manifold $M$ whose tangent bundle admits a flat torsion-free connection $\nabla$. Equivalently, $M$ admits an atlas whose transition functions are restrictions of elements of $\mathsf{Aff}(\mathbb R^n)=\mathsf{GL}(n,\mathbb R)\ltimes\mathbb R^n$.
The deformation of an affine structure involves both the flatness and the torsion-free condition. Our purpose is to describe this problem by an explicit complex of tensor fields, to construct a Kuranishi-type family by its elliptic theory, and to apply the resulting model to concrete obstruction calculations.

The deformation theory of complex structures developed by Kodaira and Spencer identifies infinitesimal deformations with the first cohomology of the sheaf of infinitesimal automorphisms and places obstruction classes in its second cohomology \cite{KodS12,KodS3,KoBook,MK}. Spencer developed the infinitesimal and nonlinear theories for structures defined by transitive pseudogroups \cite{Sp1,Sp1b,Sp2}. Let $\Theta$ be the sheaf of germs of infinitesimal affine transformations of $(M,\nabla)$. Its local sections are vector fields with affine coefficients in affine coordinates. Goldschmidt explicitly includes $\Theta$ in his construction of reduced resolutions for Lie equations of finite type \cite[pp.~2, 4 and Theorem~3.1, p.~25]{Goldschmidt1985}. In the affine case the first differential has order two and the subsequent differentials have order one.

For structures on a compact manifold defined by an analytic transitive elliptic pseudogroup, Ng\^o Van Qu\^e constructed a finite-dimensional real analytic parameter space and treated deformations over an interval \cite[Chapter~II, Theorem~4.1, p.~204]{Ngo1969}. Moolgavkar proved the existence of a versal deformation germ for structures on a closed manifold defined by a continuous transitive elliptic Lie pseudogroup of finite order \cite[Main Theorem, p.~181]{Moolgavkar1975}. This applies to the standard affine pseudogroup. Translations act transitively, and the defining equation for its local diffeomorphisms is $\partial_i\partial_j f=0$. The symbol of the linearized equation at a nonzero covector $\lambda$ sends $v$ to $\lambda\otimes\lambda\otimes v$ and is injective.

We realize the reduced affine resolution by right primitive forms and write the nonlinear equation directly in terms of the difference of two connections. The Hodge operators for this complex yield the estimates used in the analytic Kuranishi construction of Goldman and Millson \cite[Theorem~2.3, pp.~342--344]{GM1990}. We normalize smooth families by pullback and obtain smooth dependence on the parameters in these coordinates. At a compact Euclidean affine structure the harmonic representatives are closed under the bracket. The bracket then gives the full obstruction map and the equations of the local marked deformation space. The scalar coefficient case also gives Euler characteristic vanishing, with an elementary covering-space proof (Proposition~\ref{prop:euclidean-euler}). The affine Hopf example following Theorem~\ref{thm:euclidean-quadratic} has $H^1(M;\Theta)\cong\End(\mathbb R^4)$ and $H^2(M;\Theta)=0$. Its normalized Kuranishi base is smooth, although no nonzero degree-one class has a parallel representative.

\subsection{Right Primitive Cohomology}
Let $\mathscr A^{p,q}$ be the sheaf of smooth sections of $\Lambda^pT^*M\otimes\Lambda^qT^*M$. The flat torsion-free connection defines operators $\partial$ and $\bar\partial$ acting on the two exterior factors. The transfer operators $T_L,T_R$, together with the weight operator $H^-$, define a natural $\mathfrak{sl}_2(\mathbb R)$-representation on double forms. This construction is related to the double-form methods of Calabi and subsequent work \cite{Cal,Kul72,Lab05}.

A double form is called \emph{right primitive} if it lies in the kernel of $T_R$. We denote the corresponding bundle by $P_R^{p,q}$. In particular, $P_R^{1,1}=S^2T^*M$ is the symmetric square of the cotangent bundle. For a flat vector bundle $F$, write $P_R^{1,q}(M;F)$ for the smooth sections of $P_R^{1,q}\otimes F$. We obtain the complex
\begin{equation}\label{eq:introcomplex}
 0\longrightarrow\Gamma(F)\xrightarrow{\partial\bar\partial}
 P_R^{1,1}(M;F)\xrightarrow{\bar\partial}
 P_R^{1,2}(M;F)\longrightarrow\cdots\longrightarrow P_R^{1,n}(M;F)
 \longrightarrow0.
\end{equation}
Its positive-degree cohomology groups are denoted by $\mathfrak P_R^{1,q}(M;F)$. Let $\mathcal{AF}^0$ be the sheaf of affine functions, as a sheaf of real vector spaces, and let $\mathcal P_\nabla(F)$ be the local system of parallel sections of $F$.

\begin{theorem}[Primitive resolution and Hodge theory]
The sheaf complex associated with \eqref{eq:introcomplex} is a fine resolution of $\mathcal{AF}^0\otimes_{\mathbb R}\mathcal P_\nabla(F)$, and the complex \eqref{eq:introcomplex} is elliptic. For $F=TM$, it resolves $\Theta$, so that
\[
 H^q(M;\Theta)\cong\mathfrak P_R^{1,q}(M;TM),\qquad q\ge1.
\]
If $M$ is closed, these groups are finite dimensional and admit unique harmonic representatives after inner products have been chosen.
\end{theorem}
The first differential has order two and the remaining differentials have order one. The Laplacians in degrees zero and one are therefore chosen to have order four. Their Green-operator identities are used in the deformation theory.

\subsection{Affine Kodaira--Spencer Theory}
Every torsion-free connection on $M$ can be written uniquely as $\nabla+\varphi$, where $\varphi\in P_R^{1,1}(M;TM)$. The \emph{connection difference} $\varphi$ defines an affine structure precisely when
\begin{equation}\label{eq:introMC}
 \bar\partial\varphi-\tfrac12[\varphi,\varphi]=0.
\end{equation}
In positive degrees the bracket is defined by algebraic contractions of tensor fields, with the sign convention in \eqref{eq:introMC}. The complex with $L^0=\Gamma(TM)$ and $L^q=P_R^{1,q}(M;TM)$ for $q\ge1$ admits a differential graded Lie algebra structure. Its differential is $d_0=\partial\bar\partial$ in degree zero and $d_q=\bar\partial$ in positive degrees. The degree-zero bracket is the bracket of vector fields, and $[\xi,\varphi]=\mathcal L_\xi\varphi$. Diffeomorphisms act by pullback on connections. The obstruction calculations below use this primitive complex and its tensor operations.

For a differentiable family $\mathcal M\to B$ of affine manifolds, the derivatives of its transition functions define the affine Kodaira--Spencer map
\[
 \mathsf{KS}:T_tB\longrightarrow H^1(M_t;\Theta_t)
 \cong\mathfrak P_R^{1,1}(M_t;TM_t).
\]
We relate this map to the derivative of the connection difference. The class of $\tfrac12[\eta,\eta]$ is the first obstruction to extending a closed first-order tensor $\eta$ to a solution of \eqref{eq:introMC}. Higher-order obstructions also lie in the second primitive cohomology group.

\subsection{The Kuranishi-type Family}
Assume that $M$ is closed. Let $\mathscr H^q$ be the harmonic spaces, $\mathbb H_q$ their orthogonal projections, and $G_q$ the Green operators. For small $\eta\in\mathscr H^1$, we solve
\begin{equation}\label{eq:introK}
 \varphi=\eta+\tfrac12\bar\partial^*G_2[\varphi,\varphi].
\end{equation}
For a fixed integer $k>\dim M/2+2$, the solution is unique in a small $H^k$ neighborhood and is smooth on $M$. The map $\eta\mapsto\varphi(\eta)$ is real analytic with values in $H^k$. Set
\[
 \kappa(\eta)=\tfrac12\mathbb H_2[\varphi(\eta),\varphi(\eta)],
 \qquad S=\{\eta\in B_\epsilon\subset\mathscr H^1:\kappa(\eta)=0\}.
\]
Then $\nabla+\varphi(\eta)$ is flat if and only if $\eta\in S$.

\begin{theorem}[Kuranishi-type completeness]
The set $S$ is a finite-dimensional real analytic subset of $B_\epsilon$, and the structures $\{M_\eta\}_{\eta\in S}$ form a Kuranishi-type family. Every sufficiently small smooth deformation of $\nabla$, measured in a fixed sufficiently high Sobolev norm, is affinely equivalent to some $M_\eta$ by a diffeomorphism isotopic to the identity. For a jointly smooth family through $\nabla$ over a finite-dimensional smooth base, the parameter $\eta$ and the normalizing diffeomorphism can be chosen smoothly near the base point.
\end{theorem}
Here smoothness of the parameter map means smoothness into $\mathscr H^1$, with image in $S$. The family over $S$ is described in Remark~\ref{rem:singularbase}. Theorem~\ref{thm:completeness} and Proposition~\ref{prop:smooth-family-normalization} give the pointwise and parametric statements.

\begin{theorem}[Unobstructedness]
If $\mathfrak P_R^{1,2}(M;TM)=0$, then $S=B_\epsilon$. The corresponding differentiable family has a Kodaira--Spencer map at the central fiber which is an isomorphism. In particular, every infinitesimal affine deformation is induced by an actual family.
\end{theorem}

\subsection{Quadratic Bases at Euclidean Structures}
Let $(M,\nabla_0)$ be a compact Euclidean affine manifold, written as $V/\Gamma$, where $V=\mathbb R^n$ and the Bieberbach group $\Gamma$ has translation lattice $\Lambda$ and finite linear holonomy $H=\Gamma/\Lambda$. Use the flat Euclidean metrics in the Hodge construction. The primitive complex then has a particularly simple harmonic model.

\begin{theorem}[Quadratic Euclidean model]
The harmonic spaces of the primitive complex are the parallel $H$-invariant tensors, and they form a zero-differential sub-DGLA quasi-isomorphic to $L$. The Kuranishi equation has the solution $\varphi(\eta)=\eta$, and $\kappa(\eta)=\tfrac12[\eta,\eta]$. Consequently, the normalized Kuranishi base is the germ at zero of
\[
 S_H=\{\mu\in\operatorname{Hom}_H(\operatorname{Sym}^2V,V):
 [\mu(x,-),\mu(y,-)]=0\text{ for all }x,y\in V\}.
\]
Its real points are the $H$-invariant commutative associative products on $V$. Each sufficiently small smooth affine deformation is equivalent under a diffeomorphism isotopic to the identity to a unique member of this family. The real germ of $S_H$ is homeomorphic to the germ of the marked deformation space at the Euclidean structure.
\end{theorem}
Theorems~\ref{thm:euclidean-quadratic} and~\ref{thm:marked-parallel} give the quadratic reduction and the marked identification. Geodesic completeness within $S_H$ is equivalent to the linear equations $\tr\mu(x,-)=0$ for all $x$, and also to nilpotence of the product. These are instances of the completeness criterion for left-symmetric algebras \cite[Theorem~3.31]{Burde}. Corollary~\ref{cor:betti-completeness} shows that every sufficiently small deformation is geodesically complete precisely when $b_1(M)=0$.

In dimension three, the ten Bieberbach types give eight real holonomy representations \cite[Theorems 3.5.5 and 3.5.9]{Wolf}. We calculate the invariant quadratic ideals and describe their components, singular loci, and complete loci. For the Hantzsche--Wendt manifold the ideal is $(ab,bc,ca)$ in three coordinates. The tangent space at the Euclidean point is three-dimensional, and the marked germ consists of the three coordinate axes. On the three-torus the complete locus has transverse equations $U^2+W^2=0$ and $U^2-W^2=0$ at its definite and indefinite rank-two nilpotent laws. The first transverse real zero set is a point and the second consists of two crossing lines. Appendix~\ref{app:atlas} distinguishes the equation ideals from their reduced real-algebraic supports and cites the classification of low-dimensional associative algebras used there. For the two-torus, the primitive model has $\dim H^1=6$ and $\dim H^2=4$. The trace equations cut out the twisted cubic cone described by Goldman \cite{Goldman2025TwistedCubic}.

\subsection*{Organization of the paper}
Section~\ref{sec:cohomologyFB} recalls the cohomology of flat bundles. Section~\ref{sec:primitivedec} develops primitive forms and the resolution of $\Theta$. Section~\ref{sec:locdeformation} studies affine families, connection differences, the affine DGLA, and formal obstructions. Section~\ref{sec:elliptic} establishes ellipticity, Hodge decomposition, and the required estimates. Section~\ref{sec:unobstructed} solves the Kuranishi-type equation and proves unobstructedness. Section~\ref{sec:complete} constructs the Kuranishi parameter set and normalizes individual structures and smooth parameter families. Section~\ref{sec:euclideanquadratic} identifies the local marked deformation space at Euclidean structures, describes geodesic completeness, and compares the two-dimensional calculation with Goldman's twisted cubic. Appendix~\ref{app:atlas} gives the detailed three-dimensional calculations. Proposition~\ref{prop:euclidean-euler} applies the harmonic model to the Euler characteristic, and Example~\ref{ex:affine-hopf} records a non-Euclidean case with nonparallel infinitesimal deformations.

\section{Cohomology Groups of Flat Bundles on Smooth Manifolds}
\label{sec:cohomologyFB}
We recall the relation between flat bundles and local systems. This provides the sheaf-theoretic interpretation of the primitive complex constructed in the next section.

Let $F\to M$ be a smooth vector bundle equipped with a flat connection $\nabla^F$, and let $\mathcal P_\nabla(F)$ denote its sheaf of parallel sections. The exterior covariant derivative gives the complex
\[
 0\longrightarrow A^0(M;F)\xrightarrow{d_{\nabla^F}}
 A^1(M;F)\xrightarrow{d_{\nabla^F}}\cdots
 \xrightarrow{d_{\nabla^F}}A^n(M;F)\longrightarrow0.
\]
Its cohomology is denoted by $H^q_{\mathrm{dR}}(M;F)$.

\begin{theorem}\label{thm:PoincarelemPar}
The sheaf complex
\[
 0\longrightarrow\mathcal P_\nabla(F)\longrightarrow\mathscr A^0(F)
 \xrightarrow{d_{\nabla^F}}\mathscr A^1(F)\longrightarrow\cdots
 \longrightarrow\mathscr A^n(F)\longrightarrow0
\]
is a fine resolution. Consequently, $H^q(M;\mathcal P_\nabla(F))\cong H^q_{\mathrm{dR}}(M;F)$.
\end{theorem}
\begin{proof}
Choose a contractible coordinate neighborhood $U$ over which $F$ admits a parallel frame $s_1,\ldots,s_r$. Every $F$-valued $q$-form has a unique expression
\[
 u=\sum_{a=1}^r s_a\otimes u^a,\qquad
 d_{\nabla^F}u=\sum_{a=1}^r s_a\otimes du^a.
\]
At degree zero, $d_{\nabla^F}u=0$ means that each $u^a$ is locally constant, which is exactly the condition that $u$ be parallel. At positive degree, if $d_{\nabla^F}u=0$, the ordinary Poincar\'e lemma gives $u^a=dv^a$ after shrinking $U$ if necessary. Therefore $u=d_{\nabla^F}(\sum_a s_a\otimes v^a)$, proving local exactness at every term.

Multiplication by a smooth partition of unity acts on $\mathscr A^q(F)$, so each of these sheaves is fine. The sequence is consequently a fine resolution of $\mathcal P_\nabla(F)$. Taking its global sections computes the sheaf cohomology, and gives the asserted isomorphism; see also~\cite{Wells,Shi}.
\end{proof}

If $TM$ is equipped with a flat connection, the bundles $F\otimes\Lambda^pT^*M$ are also flat. We write $\mathcal P^p_\nabla(F)=\mathcal P_\nabla(F\otimes\Lambda^pT^*M)$.
The same resolution applies to these coefficient bundles. On a closed manifold, after metrics have been chosen, the associated elliptic complex gives unique harmonic representatives of the cohomology classes.

We next construct a resolution of the affine automorphism sheaf by right primitive forms. The differential operators and tensor operations in that resolution will be used throughout the deformation theory.

\section{Primitive Forms and the Affine Automorphism Sheaf}
\label{sec:primitivedec}

Shima studied the double-form complex with coefficients in a flat vector bundle $F$ \cite[pp.~183--185]{Shi86}. With our convention for the order of the two exterior factors, the complex is $(A^{p,*}(M;F),\bar\partial)$ and its cohomology is $H^{p,q}_{\bar\partial}(M;F)$.

The sheaves $\mathscr{A}^{p,*}$ of germs of $(p,*)$-forms provide a fine resolution of the sheaves $\mathcal P^p_\nabla$, consisting of germs of locally parallel $p$-forms with respect to a flat connection $\nabla$ on $TM$. By standard sheaf-theoretic arguments, the sheaf cohomology $H^q(M, \mathcal P^p_\nabla)$ is isomorphic to the Dolbeault-type cohomology group $H^{p,q}_{\bar{\partial}}(M;\mathbb{R})$.

The flat-bundle cohomology of Section~\ref{sec:cohomologyFB} is available without a torsion-free assumption. The double-form operators used below are defined with respect to an affine structure, and throughout this section the connection on $TM$ is flat and torsion-free.

\subsection{Affine Manifolds}

Let $M$ be a smooth manifold. We say that $M$ is an \emph{affine manifold} if it admits an atlas whose transition maps are affine transformations.

\begin{lemma}\label{lem:affconn}
    $M$ is an affine manifold if and only if its tangent bundle $TM$ admits a torsion-free flat connection $\nabla^{TM}$.
\end{lemma}

\begin{proof}
An affine atlas defines a connection by declaring each coordinate frame parallel. The constant Jacobians of affine coordinate changes make these local connections agree. Their Christoffel symbols vanish, so the connection is flat and torsion-free.

Conversely, a flat connection admits a parallel coframe $\omega^1,\ldots,\omega^n$ on a sufficiently small simply connected neighborhood. For vector fields $X,Y$, parallelness gives
\[
 d\omega^\alpha(X,Y)=\omega^\alpha(\nabla_XY-\nabla_YX-[X,Y])=0,
\]
by torsion-freeness. Thus $\omega^\alpha=dx^\alpha$ locally. Independence of the coframe makes the functions $x^\alpha$ coordinates. Two such parallel coframes differ by a constant invertible matrix, so their coordinate systems differ by an affine transformation. This gives an affine atlas; see also~\cite{Shi}.
\end{proof}

\begin{remark}
    The tangent bundle $TM$ is flat if and only if it admits a flat connection. However, the flatness of $TM$ alone does not imply that $M$ is an affine manifold; the torsion-free condition is essential.
\end{remark}

\subsection{Double Complexes on Affine Manifolds}

We now reformulate the complex
\[
(A^*(M;F\otimes\Lambda^*(T^*M)), d^{\nabla^{F\otimes\Lambda^*(T^*M)}})
\]
for a flat vector bundle $F$ over an affine manifold $M$.

Consider the sheaf of bigraded modules
\begin{equation*}
\mathscr{A}^{*,*} := \mathscr{A}^* \otimes \mathscr{A}^* = \bigoplus_{p,q=0}^n \mathscr{A}^{p,q}, \quad \text{where } \mathscr{A}^{p,q} := \mathscr{A}^p \otimes \mathscr{A}^q,
\end{equation*}
defined over the sheaf of rings $\mathscr{A}^0$.

Let $F$ be any smooth vector bundle over $M$ with sheaf of smooth sections $\mathscr{F}$. The sheaf of $F$-valued $(p,q)$-forms is defined as
\begin{equation*}
\mathscr{A}^{p,q}(F) := \mathscr{F} \otimes \mathscr{A}^{p,q} = \mathscr{F} \otimes \mathscr{A}^p \otimes \mathscr{A}^q.
\end{equation*}
We denote the global smooth sections by $A^{*,*}(M;F) := \Gamma(M, \mathscr{A}^{*,*}(F))$.

Assume now that $M$ is an affine manifold with a fixed torsion-free flat connection $\nabla^{TM}$, and that $F \to M$ is a flat bundle with flat connection $\nabla^F$. Let $\{(U, x^\alpha)\}$ be an affine atlas such that $F$ is locally trivial on each $U$ and admits a $\nabla^F$-parallel frame $\{s_a\}$.

Locally, a section $\varphi \in \mathscr{A}^{p,q}(F)(U)$ admits the expansion
\begin{equation*}
\varphi = \frac{1}{p! q!} \varphi^a_{A_p,B_q} \, s_a \otimes dx^{A_p} \otimes d\bar{x}^{B_q},
\end{equation*}
The coefficient arrays are skew-symmetric separately in $A_p$ and $B_q$, and repeated indices are summed. The barred symbols distinguish the second copy of the real cotangent bundle; they do not denote complex conjugation. Here $dx^{A_p} := dx^{\alpha_1} \wedge \cdots \wedge dx^{\alpha_p}$ and $d\bar{x}^{B_q} := d\bar{x}^{\beta_1} \wedge \cdots \wedge d\bar{x}^{\beta_q}$.

\begin{definition}\label{def:ddbar}
Define the extended exterior differentials
\[
\bar{\partial}^F: \mathscr{A}^{p,q}(F)(U) \to \mathscr{A}^{p,q+1}(F)(U), \qquad
\partial^F: \mathscr{A}^{p,q}(F)(U) \to \mathscr{A}^{p+1,q}(F)(U)
\]
by
\begin{align}
\bar{\partial}^F \varphi &= \frac{1}{p!q!} s_a \otimes dx^{A_p} \otimes \left[ \left( \frac{\partial \varphi^a_{A_p,B_q}}{\partial x^\gamma} \, d\bar{x}^\gamma \right) \wedge d\bar{x}^{B_q} \right], \label{dbar} \\
\partial^F \varphi &= \frac{1}{p!q!} s_a \otimes \left[ \left( \frac{\partial \varphi^a_{A_p,B_q}}{\partial x^\gamma} \, dx^\gamma \right) \wedge dx^{A_p} \right] \otimes d\bar{x}^{B_q}.
\end{align}
For simplicity, we denote $\bar{\partial}^F$ and $\partial^F$ by $\bar{\partial}$ and $\partial$, respectively.
\end{definition}

Define an involution operator
\[
\tau: \mathscr{A}^{p,q} \to \mathscr{A}^{q,p}, \quad \text{by } \tau(\xi \otimes \eta) := (-1)^{pq} \eta \otimes \xi.
\]
Extend this to $\mathscr{A}^{p,q}(F)$ by $1 \otimes \tau$, still denoted $\tau$. Then
\[
\partial \varphi = (-1)^q \tau \circ \bar{\partial} \circ \tau \varphi, \quad \forall \varphi \in \mathscr{A}^{p,q}(F)(U).
\]

\begin{lemma}
The operators $\bar{\partial}$ and $\partial$ are well-defined and can be expressed as
\begin{equation}\label{dbaro}
\bar{\partial} = \sum_{\gamma=1}^n 1 \otimes 1 \otimes d\bar{x}^\gamma \wedge \frac{\partial}{\partial x^\gamma}, \quad
\partial = \sum_{\gamma=1}^n 1 \otimes dx^\gamma \wedge \frac{\partial}{\partial x^\gamma} \otimes 1.
\end{equation}
Moreover, they satisfy the following relations:
\begin{equation}\label{dbarc}
\bar{\partial}^2 = \partial^2 = 0, \quad \bar{\partial} \partial = \partial \bar{\partial}.
\end{equation}
For double-form operators of bidegrees $(a,b)$ and $(c,d)$, we use the commutator convention $[A,B]=AB-(-1)^{ac+bd}BA$. In particular, $\partial$ and $\bar\partial$ have bidegrees $(1,0)$ and $(0,1)$, and their commutators satisfy
\begin{equation*}
    [\bar{\partial},\bar{\partial}]=0, \quad [\partial,\partial]=0,\quad [\bar{\partial},\partial]=0.
\end{equation*}

\end{lemma}

\begin{proof}
On the overlap of two affine coordinate charts, write $\widetilde x=Ax+b$, where $A$ and $b$ are constant. The coefficients of $\partial/\partial\widetilde x^\alpha$ transform by $A^{-1}$, while $d\widetilde x^\alpha$ and $d\overline{\widetilde x}^{\alpha}$ transform by $A$. The contracted sums in~\eqref{dbaro} are therefore unchanged. Changes between parallel frames of $F$ are also constant, which proves independence of that choice.

Applying $\bar\partial$ twice differentiates each coefficient twice and wedges the two derivative covectors in the right factor. The derivatives are symmetric and the wedge is skew-symmetric, so $\bar\partial^2=0$. The same calculation in the left factor gives $\partial^2=0$. In $\bar\partial\partial$ and $\partial\bar\partial$, the derivative covectors lie in different exterior factors, and the equality of mixed coefficient derivatives gives $\bar\partial\partial=\partial\bar\partial$.
\end{proof}

Consequently, we obtain the complex
\begin{equation*}
0 \to A^{p,0}(M;F) \xrightarrow{\bar{\partial}} A^{p,1}(M;F) \xrightarrow{\bar{\partial}} \cdots \xrightarrow{\bar{\partial}} A^{p,n}(M;F) \to 0,
\end{equation*}
or simply $(A^{p,*}(M;F); \bar{\partial})$. The associated cohomology groups are defined as
\begin{equation*}
H^{p,q}_{\bar{\partial}}(M;F) := \frac{\ker\left( \bar{\partial}: A^{p,q}(M;F) \to A^{p,q+1}(M;F) \right)}{\bar{\partial} A^{p,q-1}(M;F)}.
\end{equation*}

\begin{remark}\label{rm:dbar=d}
Note that the operator $\bar{\partial}$ coincides with the differential $d^{\nabla^{F \otimes \Lambda^*(T^*M)}}$, and enjoys the explicit local expression \eqref{dbar} in affine coordinates.
\end{remark}

\begin{corollary}\label{cor:cohomologyParaaff}
The complex $(A^{p,*}(M;F); \bar{\partial})$ is isomorphic to the twisted de Rham complex $(A^*(M; F \otimes \Lambda^p(T^*M)); d)$. Therefore, their cohomology groups agree:
\[
H^{p,q}_{\bar{\partial}}(M;F) = H^q_{dR}(M; \Lambda^p(T^*M) \otimes F) \cong H^q(M; \mathcal P^p_\nabla(F)).
\]
In particular, for $p=0$ and the trivial flat line bundle $F=M\times\mathbb R$, the coefficient sheaf $\mathcal P^0_\nabla(F)$ is the constant sheaf $\mathbb R$, and $H^{0,q}_{\bar{\partial}}(M; \mathbb{R}) \cong H^q(M; \mathbb{R})$.
\end{corollary}

\subsection{Primitive Decomposition of Double Complexes}

The Hessian $\partial\bar{\partial}f$ of a function $f$ is a symmetric $(1,1)$-form. A function $f$ is locally affine if and only if $\partial\bar{\partial}f = 0$. In order to construct a fine resolution of the sheaf $\mathcal{AF}^0$, it is necessary to understand the behavior of symmetric $(1,1)$-forms $\varphi$ under the action of the differential operator $\bar{\partial}$.

Calabi \cite{Cal} conducted a foundational study on the algebraic structure of the bigraded sheaf $\mathscr{A}^{*,*}$ in the context of deformation theory for spaces of constant curvature. In his work, he introduced a primitive decomposition of $\mathscr{A}^{*,*}$ using what he called the \emph{left} and \emph{right transfer operators}. This decomposition is analogous to the primitive decomposition in the Hermitian exterior algebra, as discussed in Weil’s book \cite{Weil}.

One can verify that $\bar{\partial}\varphi$, where $\varphi$ is a symmetric $(1,1)$-form, satisfies the Bianchi identity. In fact, the primitive property generalizes the notion of satisfying the Bianchi identity. Similar algebraic results on $\mathscr{A}^{*,*}$ were obtained independently by Kulkarni \cite{Kul72} and later by Labbi \cite{Lab05} in their studies of curvature structures.

The primitive decomposition of the Hermitian exterior algebra is most naturally formulated using the representation theory of $\mathfrak{sl}_2(\mathbb{C})$ (cf. \cite{GH,Wells}, etc.). For similar reasons, we rederive Calabi's main results concerning the primitive decomposition of $\mathscr{A}^{*,*}$ from the perspective of $\mathfrak{sl}_2(\mathbb{R})$ -representation theory.

Although the results discussed in this section are presented for the sheaf $\mathscr{A}^{*,*}$ over an affine manifold $M$, they are in fact purely algebraic and remain valid for $\Lambda^*(V) \otimes \Lambda^*(V)$ over any finite-dimensional real vector space $V$. Moreover, these results naturally extend to $\mathscr{A}^{*,*}(F)$ on affine manifolds by twisting with any flat vector bundle $F \to M$.

\subsubsection{Left and Right Transfer Operators on Double Complexes}
Let $M$ be an affine manifold with $\dim M=n$. The right transfer operator \( T_R \) and the left transfer operator \( T_L \) on the bigraded module \( \mathscr{A}^{*,*} \) play the roles of the Lefschetz operator and its dual in the context of Hermitian exterior algebra. Let \( U \) be an affine coordinate chart on $M$, and \( \mathscr{A}^{*,*}(U) \) be the set of local sections of \( \mathscr{A}^{*,*} \).

\begin{definition}
    The following operators on \( \mathscr{A}^{*,*}(U) \) are well-defined:
    \begin{equation}\label{TRTLdef}
        T_R := \sum_{\gamma=1}^n i_{\frac{\partial}{\partial x^\gamma}} \otimes d\bar{x}^\gamma \wedge, \quad T_L := \sum_{\gamma=1}^n dx^\gamma \wedge \otimes i_{\frac{\partial}{\partial \bar{x}^\gamma}}.
    \end{equation}
    We use the same notations \( T_R \) and \( T_L \) to denote the induced operators on the stalks of the sheaf \( \mathscr{A}^{*,*} \).
\end{definition}

The actions of \( T_R \) and \( T_L \) on local sections are fundamental for deriving further algebraic properties. Let \( \varphi \in \mathscr{A}^{p,q}(U) \), where \( U \) is a local affine coordinate chart, and
\begin{equation}\label{varphilocal}
    \varphi = \frac{1}{p!q!} \varphi_{A_p,B_q} dx^{A_p} \otimes d\bar{x}^{B_q} = \frac{1}{p!q!} \varphi_{\alpha_1 \cdots \alpha_p, \beta_1 \cdots \beta_q} dx^{\alpha_1} \wedge \cdots \wedge dx^{\alpha_p} \otimes d\bar{x}^{\beta_1} \wedge \cdots \wedge d\bar{x}^{\beta_q}.
\end{equation}

\begin{lemma}\label{lem:TRTLact}

     $T_R:\mathscr{A}^{p,q}(U)\to\mathscr{A}^{p-1,q+1}(U)$ acts on $\varphi$ as
    \begin{equation}\label{TRact}
        T_R\varphi=(-1)^{p-1}\frac{1}{(p-1)!q!}\varphi_{\alpha_1\cdots\alpha_p,\beta_1\cdots\beta_q}dx^{\alpha_1}\wedge\cdots \wedge dx^{\alpha_{p-1}}\otimes d\bar{x}^{\alpha_p}\wedge d\bar{x}^{\beta_1}\wedge\cdots\wedge d\bar{x}^{\beta_q}.
    \end{equation}
   Similarly,
     $T_L:\mathscr{A}^{p,q}(U)\to\mathscr{A}^{p+1,q-1}(U)$ acts on $\varphi$ as
    \begin{equation}\label{TLact}
        T_L\varphi=(-1)^p\frac{1}{p!(q-1)!}\varphi_{\alpha_1\cdots\alpha_p,\beta_1\cdots\beta_q}dx^{\alpha_1}\wedge\cdots \wedge dx^{\alpha_p}\wedge dx^{\beta_1}\otimes d\bar{x}^{\beta_2}\wedge\cdots\wedge d\bar{x}^{\beta_q}.
    \end{equation}
Furthermore, on $\mathscr{A}^{p,q}(U)$, $T_R$ and $T_L$ satisfy:
\begin{equation}\label{TR=tTLt}
    T_R=(-1)^{p+q+1}\tau\circ T_L\circ \tau.
\end{equation}
\end{lemma}
\begin{proof}
   By using the definition of $T_R$ in \eqref{TRTLdef} and  the local expression \eqref{varphilocal} of $\varphi$, we apply $T_R$ on $\varphi$ to obtain
\begin{equation*}
\begin{split}
    &T_R\varphi=\sum_{\gamma=1}^ni_{\frac{\partial}{\partial x^\gamma}}\otimes d\bar{x}^\gamma\wedge (\varphi)\\
    =&\frac{1}{p!q!}\sum_{\gamma=1}^n \varphi_{\alpha_1\cdots\alpha_p,\beta_1\cdots\beta_q}i_{\frac{\partial}{\partial x^\gamma}} (dx^{\alpha_1}\wedge\cdots \wedge dx^{\alpha_p})\otimes d\bar{x}^\gamma\wedge d\bar{x}^{\beta_1}\wedge\cdots\wedge d\bar{x}^{\beta_q}\\
    =&\frac{1}{p!q!}\sum_{\gamma=1}^n\varphi_{\alpha_1\cdots\alpha_p,\beta_1\cdots\beta_q}\sum_{l=1}^p(-1)^{l-1}\delta_\gamma^{\alpha_l}dx^{\alpha_1}\wedge\cdots\wedge \widehat{dx^{\alpha_l}}\wedge\cdots \wedge dx^{\alpha_p}\otimes d\bar{x}^\gamma\wedge d\bar{x}^{\beta_1}\wedge\cdots\wedge d\bar{x}^{\beta_q}\\
    =&\frac{1}{p!q!}\sum_{l=1}^p(-1)^{l-1}\varphi_{\alpha_1\cdots\alpha_p,\beta_1\cdots\beta_q}dx^{\alpha_1}\wedge\cdots\wedge \widehat{dx^{\alpha_l}}\wedge\cdots \wedge dx^{\alpha_p}\otimes d\bar{x}^{\alpha_l}\wedge d\bar{x}^{\beta_1}\wedge\cdots\wedge d\bar{x}^{\beta_q}\\
    =&(-1)^{p-1}\frac{1}{(p-1)!q!}\varphi_{\alpha_1\cdots\alpha_p,\beta_1\cdots\beta_q}dx^{\alpha_1}\wedge\cdots \wedge dx^{\alpha_{p-1}}\otimes d\bar{x}^{\alpha_p}\wedge d\bar{x}^{\beta_1}\wedge\cdots\wedge d\bar{x}^{\beta_q}.
\end{split}
\end{equation*}
This verifies~\eqref{TRact}. For $T_L$, contraction in the right factor gives $q$ equal contributions; moving the inserted $dx^{\beta_1}$ past the $p$ left covectors contributes $(-1)^p$. This proves~\eqref{TLact}. To verify~\eqref{TR=tTLt}, the first interchange of the factors contributes $(-1)^{pq}$ and the second contributes $(-1)^{(q+1)(p-1)}$. Their product is $(-1)^{p+q+1}$, giving the stated identity. The formulas containing $(p-1)!$ or $(q-1)!$ apply for $p\ge1$ or $q\ge1$, respectively; the corresponding transfer is zero at the endpoint.
\end{proof}
The operators $T_R$ and $T_L$ on sheaf of bigraded modules $\mathscr{A}^{*,*}$ have bidegrees $(-1,1)$ and $(1,-1)$, respectively. The commutator of $T_R$ and $T_L$ is given by $[T_R,T_L]=T_RT_L-T_LT_R$. Using the formulae \eqref{TRact} and \eqref{TLact} in Lemma \ref{lem:TRTLact}, one easily derives the commutator of $T_R$ and $T_L$, which is essential for applying the theory of $\mathfrak{sl}_2(\mathbb{R})$ representation.
\begin{lemma}\label{lem:[TLTR]}
    If $\varphi\in\mathscr{A}^{p,q}(U)$, then
    \begin{equation}\label{[TLTR]}
        [T_R,T_L]\varphi=(q-p)\varphi.
    \end{equation}
\end{lemma}
\begin{proof}
Put $\varepsilon_i=dx^i\wedge$, $\bar\varepsilon_i=d\bar x^i\wedge$, and denote contractions in the two factors by $\iota_i,\bar\iota_i$. The contraction identities are
\[
 \iota_i\varepsilon_j+\varepsilon_j\iota_i=\delta_{ij},\qquad
 \bar\iota_j\bar\varepsilon_i+\bar\varepsilon_i\bar\iota_j=\delta_{ij}.
\]
Using $T_R=\sum_i\iota_i\otimes\bar\varepsilon_i$ and $T_L=\sum_j\varepsilon_j\otimes\bar\iota_j$, we find
\[
 T_RT_L=1\otimes\sum_i\bar\varepsilon_i\bar\iota_i -\sum_{i,j}\varepsilon_j\iota_i\otimes\bar\varepsilon_i\bar\iota_j,\qquad T_LT_R=\sum_i\varepsilon_i\iota_i\otimes1 -\sum_{i,j}\varepsilon_j\iota_i\otimes\bar\varepsilon_i\bar\iota_j.
\]
The first terms act by $q$ and $p$, respectively, on a $(p,q)$-form. Subtracting proves~\eqref{[TLTR]}.
\end{proof}

\begin{definition}\label{def:countingop}
   The counting operator $H^-$ associated with the left and right transfer operators is defined as
\begin{equation}\label{countingop}
    H^- := \sum_{p,q=0}^n (q - p)\, \Pi^{p,q},
\end{equation}
where $\Pi^{p,q}$ denotes the projection from $\mathscr{A}^{*,*}$ onto $\mathscr{A}^{p,q}$.
\end{definition}
 It follows that $H^-$ has bidegree $(0,0)$. An element $\varphi$ of the pure graded sheaf $\mathscr{A}^{p,q}$ is clearly an eigenvector of the counting operator $H^-$ with eigenvalue $q - p$, that is, $H^- \varphi = (q - p)\varphi$.
We refer to the eigenvalue $q - p$ as the \emph{weight} of $\varphi$ with respect to $H^-$.

The eigenvalues of $H^-$ are given by the set $\{-n, -(n-1), \dotsc, -1, 0, 1, \dotsc, n-1, n\}$.
Let $m$ be an eigenvalue of $H^-$. The corresponding eigenspace is denoted by $\mathscr{A}^{m-}$ and admits the following weight decomposition:
\begin{equation*}
    \mathscr{A}^{m-} := \bigoplus_{q - p = m} \mathscr{A}^{p,q}.
\end{equation*}
Note that $\mathscr{A}^{n-} = \mathscr{A}^{0,n}$, $\mathscr{A}^{-n-} = \mathscr{A}^{n,0}$, and
\begin{equation*}
    \mathscr{A}^{0-} = \mathscr{A}^{0,0} \oplus \mathscr{A}^{1,1} \oplus \cdots \oplus \mathscr{A}^{n-1,n-1} \oplus \mathscr{A}^{n,n}.
\end{equation*}

\begin{definition}\label{def:LRprimitive}
An element $\varphi \in \mathscr{A}^{p,q}$ is called \emph{right primitive} (resp.\ \emph{left primitive}) if $T_R \varphi = 0$ (resp.\ $T_L \varphi = 0$).
\end{definition}

The subsheaf of all right primitive elements $\varphi \in \mathscr{A}^{p,q}$ is denoted by $\mathscr{P}_R^{p,q} \subset \mathscr{A}^{p,q}$. We refer to $\mathscr{P}_R^{p,q}$ as the sheaf of right primitive local $(p,q)$-forms. It follows that $\mathscr{P}_R^{p,q}$ is locally free and corresponds to a subbundle of $\Lambda^p(T^*M) \otimes \Lambda^q(T^*M)$, denoted by $P_R^{p,q}$.

By grouping together the primitive elements of the same weight $m$, we define
\begin{equation*}
    \mathscr{P}_R^{m} := \bigoplus_{q - p = m} \mathscr{P}_R^{p,q}.
\end{equation*}
The global sections of the primitive sheaves are denoted by
\[
    P_R^{p,q}(M) := \Gamma(M, \mathscr{P}_R^{p,q}),\qquad
    P_R^{m}(M) := \bigoplus_{q-p=m} P_R^{p,q}(M).
\]

The same notation with subscript $L$ is used for the left primitive sheaves and their global sections.

\begin{lemma}\label{lem:primitiveshfine}
The sheaves $\mathscr{P}_R^{*,*}$ and $\mathscr{P}_L^{*,*}$ are fine and hence acyclic.
\end{lemma}

\begin{proof}
The transfer operators have constant rank in local frames of the double-form bundles; their kernels are therefore smooth vector subbundles. If $\rho$ is a smooth function, then
$T_R(\rho\varphi)=\rho T_R\varphi$ and $T_L(\rho\varphi)=\rho T_L\varphi$. Thus multiplication by each member of a smooth partition of unity preserves both primitive subsheaves. These multiplication maps have the required supports and sum to the identity, proving fineness. Fine sheaves are acyclic on the smooth manifold $M$.
\end{proof}

\subsubsection{\texorpdfstring{{\boldmath$\mathfrak{sl}_2(\mathbb{R})$}}{sl(2,R)}-Representations on Double Complexes}

The Lie algebra $\mathfrak{sl}_2(\mathbb{R})$ has dimension $3$. A  basis of $\mathfrak{sl}_2(\mathbb{R})$ is given by
\begin{equation*}
    \mathsf{X}=\begin{pmatrix}
    0 & 1 \\
    0 & 0
\end{pmatrix},\quad \mathsf{Y}=\begin{pmatrix}
    0 & 0 \\
    1 & 0
\end{pmatrix}, \quad \mathsf{H}=\begin{pmatrix}
    1 & 0 \\
    0 & -1
\end{pmatrix},
\end{equation*}
with the commutation relations
\begin{equation*}
    [\mathsf{H},\mathsf{X}]=2\mathsf{X},\quad [\mathsf{H},\mathsf{Y}]=-2\mathsf{Y},\quad [\mathsf{X},\mathsf{Y}]=\mathsf{H}.
\end{equation*}

\begin{lemma}\label{lem:sl2rep}
    The operators $T_R$, $T_L$ and $H^-$ acting on $\mathscr{A}^{*,*}$ satisfy the commutation relations:

\begin{equation}\label{[HT]}
    [H^-, T_R]=2T_R,\quad [H^-,T_L]=-2T_L,\quad [T_R,T_L]=H^-.
\end{equation}
Therefore the action of $T_R$, $T_L$ and $H^-$ defines a natural $\mathfrak{sl}_2(\mathbb{R})$-representation $\rho$ on $\mathscr{A}^{*,*}$, such that
\begin{equation}\label{repCalabi}
\rho(\mathsf{X})=T_R,\quad\rho(\mathsf{Y})=T_L,\quad\rho(\mathsf{H})=H^-.
\end{equation}
\end{lemma}
\begin{proof}
The relation $[T_R,T_L]=H^-$ follows from Lemma~\ref{lem:[TLTR]}.

   Let $\varphi \in \mathscr{A}^{p,q}$. Then $T_R \varphi \in \mathscr{A}^{p-1,q+1}$. By the definition of $H^-$, we compute
\begin{equation*}
    T_R H^- \varphi = (q - p)\, T_R \varphi, \quad
    H^- T_R \varphi = (q - p + 2)\, T_R \varphi.
\end{equation*}
Thus $[H^-,T_R]=H^-T_R-T_RH^-=2T_R$. A similar argument shows that $[H^-, T_L]=-2T_L$ holds.
\end{proof}

One observes that the action of the right transfer operator $T_R$ increases the weight of a bigraded form by $2$, while the action of the left transfer operator $T_L$ decreases the weight by $2$.

The following statements follow by applying the finite dimensional representation theory of $\mathfrak{sl}_2(\mathbb{R})$ fiberwise. All sums are finite because the exterior degrees are bounded by $n$.

A fundamental fact about finite-dimensional representations of $\mathfrak{sl}_2(\mathbb{R})$ is that the representation space always contains at least one primitive element, that is, an element annihilated by the raising operator. It is standard to construct subrepresentations of $\mathfrak{sl}_2(\mathbb{R})$ by starting with such primitive elements and applying the lowering operator iteratively.

\begin{lemma}\label{lem:irrbyPL}
    Let $\varphi \ne0$ be a right primitive vector of bidegree $(p,q)$ in a fiber of the bundle of double forms. Define
\begin{equation*}
    v_r := \frac{1}{r!} T_L^r \varphi,\quad r=0,1,2,\ldots,
\end{equation*}
where each nonzero $v_r$ has bidegree $(p+r,q-r)$. Then
\begin{equation}\label{HTLTRonPE}
    H^- v_r = (q - p - 2r) v_r, \quad
    T_L v_r = (r + 1) v_{r + 1}, \quad
    T_R v_r = (q - p - r + 1) v_{r - 1}.
\end{equation}
In particular, a nonzero right primitive vector has $q-p\ge0$, and $T_L^r\varphi=0$ for all $r\ge q-p+1$. With $v_{-1}=0$, the displayed identities include $r=0$. The vectors $\{v_0,v_1,\ldots,v_{q-p}\}$ are linearly independent. Let
$V_{\varphi}=\text{span}\{v_0,v_1,\ldots,v_{q-p}\}$, then $\dim V_\varphi=q-p+1$.
\end{lemma}
\begin{proof}
Write $m=q-p$ and $E=T_R$, $F=T_L$. The commutators~\eqref{[HT]} imply by induction
\[
 EF^r\varphi=r(m-r+1)F^{r-1}\varphi,\qquad
 H^-F^r\varphi=(m-2r)F^r\varphi.
\]
For the first formula, apply $EF=FE+H^-$ and then the induction hypothesis; the coefficient becomes $(r-1)(m-r+2)+(m-2r+2)=r(m-r+1)$.

Because exterior degrees are bounded, $F$ is nilpotent. Let $N$ be the greatest integer with $F^N\varphi\ne0$. Substitution of $r=N+1$ in the first formula gives
$0=(N+1)(m-N)F^N\varphi$, so $N=m\ge0$. The vectors $F^r\varphi$, $0\le r\le m$, are nonzero and have distinct weights; hence they are linearly independent. Dividing the two identities by $r!$ proves~\eqref{HTLTRonPE}, as well as the vanishing assertion and the dimension formula.
\end{proof}

Since $q - p + 1 \leq 0$ for $0 \leq q < p$, we have the following consequence.

\begin{corollary}\label{cor:-mP=0}
If $0 \leq q < p$, then $\mathscr{P}_R^{p,q} = 0$.
\end{corollary}

Lemma~\ref{lem:irrbyPL} shows that a right primitive element $\varphi_0$ of weight $q - p \geq 0$ generates an irreducible representation of dimension $q - p + 1$ by successive application of the ladder operator $T_L$ to $\varphi_0$.

\begin{lemma}\label{lem:TRTLids}
      Let $V$ be an irreducible subrepresentation of $\rho$ of dimension $m+1$, $m\geq0$. The nonzero right primitive elements in $V$ all have the same weight $m$. The weights of elements in $V$ form the set $\{ -m, -m+2,\ldots, -m+2r,\ldots,m-2, m\}$.

As in Lemma~\ref{lem:irrbyPL}, choose a right primitive vector $v_0$ of weight $m$. Its successive images give a basis $\{v_m,v_{m-1},\ldots,v_1,v_0\}$ of $H^-$-eigenvectors in $V$.

The following identities are useful for further study:
\begin{align}
    T_L^sT_R^sv_r&=\frac{(m-r+s)!r!}{(m-r)!(r-s)!}v_r, && s\leq r, \label{TLsTRsvr}\\
    T_R^sT_L^sv_r&=\frac{(m-r)!(r+s)!}{(m-r-s)!r!}v_r, && s\leq m-r. \label{TRsTLsvr}
\end{align}
In particular,
\begin{align}
    T_L^rT_R^rv_r&=\frac{m!r!}{(m-r)!}v_r, \label{TLrTRrvr}\\
    T_R^rT_L^r v_0&=\frac{m!r!}{(m-r)!}v_0. \label{TRrTLrvr}
\end{align}

   Now, let $\varphi \in V$ be an eigenvector of $H^-$ with weight $m - 2r$ for some $r \geq 0$. Then there exists a primitive vector $\varphi_0$ such that $\varphi=T_L^r\varphi_0$.
\end{lemma}
\begin{proof}
Let $v_0$ be a nonzero right primitive vector of maximal weight in $V$. Lemma~\ref{lem:irrbyPL} constructs an invariant space from its successive $T_L$ images. Irreducibility makes this space all of $V$. Its highest weight is $m=\dim V-1$, and its weights are $m-2r$, $0\le r\le m$.

Repeated application of~\eqref{HTLTRonPE} gives
\[
 T_R^sv_r=\frac{(m-r+s)!}{(m-r)!}v_{r-s},\qquad
 T_L^sv_r=\frac{(r+s)!}{r!}v_{r+s},
\]
in their respective indicated ranges. Applying the other operator $s$ times proves~\eqref{TLsTRsvr} and~\eqref{TRsTLsvr}. Their special cases give~\eqref{TLrTRrvr} and~\eqref{TRrTLrvr}. Every weight space in $V$ is one dimensional, so a vector of weight $m-2r$ is a multiple of $T_L^rv_0$, proving the final assertion.
\end{proof}

We refer to the following theorem as the \emph{Calabi decomposition theorem} for the bigraded exterior algebra $\mathscr{A}^{*,*}$. This theorem is now considered one of the fundamental results in the theory of finite-dimensional representations of $\mathfrak{sl}_2(\mathbb{R})$.

\begin{theorem}\label{thm:Calabipd}
The eigenspace $\mathscr{A}^{m-}$ of $H^-$ with weight $m$ admits the following direct sum decomposition
 \begin{equation}\label{Calabipd}
     \mathscr{A}^{m-}=\mathscr{P}_R^{m}\oplus T_L\mathscr{P}_R^{(m+2)}\oplus\cdots\oplus T_L^s\mathscr{P}_R^{(m+2s)}\oplus\cdots,
 \end{equation}
 which means that any element $\varphi\in \mathscr{A}^{m-}$ can be decomposed as
 \begin{equation}\label{Calabipde}
     \varphi=\psi_0+T_L\psi_1+T_L^2\psi_2+\cdots+T_L^s\psi_s+\cdots,
 \end{equation}
 where
 \begin{equation*}
     \psi_0\in \mathscr{P}_R^{m},\quad \psi_1\in \mathscr{P}_R^{(m+2)},\quad \psi_2\in \mathscr{P}_R^{(m+4)},\cdots, \psi_s\in \mathscr{P}_R^{(m+2s)},\cdots.
 \end{equation*}
If $\varphi$ has bidegree $(p,q)$, then only the summands with $\max(0,p-q)\le s\le\min(p,n-q)$ are needed. In this range the coefficients $\psi_s\in\mathscr P_R^{p-s,q+s}$ are uniquely determined. We take all remaining coefficients to be zero.
\end{theorem}
\begin{proof}
The finite-dimensional representation on each fibre is a direct sum of the irreducible representations described in Lemma~\ref{lem:TRTLids}. Within such a summand, a vector of weight $m$ is obtained by applying $T_L^s$ to a right primitive vector of weight $m+2s$. Summing over the irreducible summands gives~\eqref{Calabipd}. The transfer operators change bidegrees by $(-1,1)$ and $(1,-1)$, so the primitive term contributing to bidegree $(p,q)$ has bidegree $(p-s,q+s)$. In a ladder of highest weight $m+2s$, the $s$th lowering map from the highest-weight line is injective for $s\le m+2s$ and vanishes otherwise. Thus $s\ge\max(0,-m)$ for the contributing terms. The bounds $p-s\ge0$ and $q+s\le n$ give the upper limit.

We give the explicit construction when $q\ge p$, which includes the positive-weight forms used below. Put $m=q-p\ge0$ and start with $u_p=\varphi$. Suppose that $u_s$ has been obtained and $T_R^{s+1}u_s=0$. Then $T_R^su_s$ is primitive of weight $m+2s$. By~\eqref{TRrTLrvr},
\[
 T_R^sT_L^s(T_R^su_s)
       =\frac{(m+2s)!s!}{(m+s)!}\,T_R^su_s.
\]
Set
\[
 \psi_s=\frac{(m+s)!}{(m+2s)!s!}T_R^su_s,\qquad
       u_{s-1}=u_s-T_L^s\psi_s.
\]
It follows that $T_R^su_{s-1}=0$. Beginning at $s=p$ and proceeding down to $s=1$ leaves a primitive residual $\psi_0=u_0$, and yields~\eqref{Calabipde}. If $T_R^su_s=0$, this step simply sets $\psi_s=0$.

For $q<p$, the ladder formulas show that $T_L^{p-q}$ is an isomorphism from the weight $p-q$ space to the weight $q-p$ space: on every irreducible summand it maps the corresponding one-dimensional weight spaces by a nonzero coefficient. It preserves the total exterior degree, so it restricts to an isomorphism from $\mathscr A^{q,p}$ to $\mathscr A^{p,q}$. Apply the construction already given to its inverse image and then apply $T_L^{p-q}$. This avoids factorials with negative arguments. The resulting primitive summands are intrinsic, since they are obtained from the transfer operators. They therefore vary smoothly and give the asserted decomposition of sheaves.
\end{proof}
This decomposition is formally analogous to the classical Lefschetz decomposition in Hodge theory, where a cohomology group decomposes into primitive components under the action of an $\mathfrak{sl}_2$-triple generated by the Lefschetz operator, its adjoint, and the grading operator. Here, $T_L$, $T_R$, and $H^-$ play roles analogous to the Lefschetz operator, its dual, and the weight operator, respectively, yielding a similar hierarchical structure for the sheaf of double forms.

We now collect several useful results related to the Calabi decomposition that will play a key role in the arguments below.

\begin{corollary}\label{cor:calabideccor}
 The Calabi decomposition of $\mathscr{A}^{*-}$ satisfies the following properties:
\begin{enumerate}
    \item[(a)] If $m < 0$, then $\mathscr{P}_R^{m} = 0$.

    \item[(b)] If $m \geq 0$, then the map $T_L^m : \mathscr{A}^{m-} \to \mathscr{A}^{-m-}$ is bijective.

    \item[(c)] If $m \geq 0$, then $\mathscr{P}_R^{m} = \ker\left( T_L^{m+1} : \mathscr{A}^{m-} \to \mathscr{A}^{-m-2-} \right)$.

    \item[(d)] Let $\varphi \in \mathscr{A}^{0-}$. Then $T_R \varphi = 0$ if and only if $T_L \varphi = 0$. In other words, $\mathscr{P}_R^0 = \mathscr{P}_L^0$.
\end{enumerate}
\end{corollary}
\begin{proof}
Part (a) is Lemma~\ref{lem:irrbyPL}. For the other assertions it suffices to use a single irreducible ladder. On a summand of highest weight $h$, the weight $m\ge0$ vector is $v_r$ with $h=m+2r$. Applying $T_L^m$ gives a nonzero multiple of $v_{r+m}$, the vector of weight $-m$. This proves (b). Further,
$T_L^{m+1}v_r=0$ exactly when $r=0$: if $r\ge1$, then $r+m+1\le m+2r=h$. Thus its kernel on the weight $m$ space is exactly the primitive part, proving (c). At weight zero, the same ladder shows that $T_L$ and $T_R$ have the same kernel, which is the highest-weight-zero summand. This proves (d).
\end{proof}

\begin{remark}\label{rem:TLdecomp}
    Observing that the transfer operators $T_R$ and $T_L$ satisfy the relation~\eqref{TR=tTLt}, we note that the theory of right primitive decomposition for the bigraded sheaf $\mathscr{A}^{*,*}$ admits a mirror counterpart: the left primitive decomposition theory. This duality reflects the symmetry between the left and right transfer structures.
\end{remark}

\subsection{Commutators of Operators on Affine Manifolds}
Let $M$ be an affine manifold. At the level of differential forms, we first establish the relations among the operators $\bar{\partial}$, $\partial$, $T_R$, and $T_L$. These operators arise naturally from the affine structure of $M$ and the associated bigraded complex $\mathscr{A}^{*,*}$.

 \begin{lemma}\label{lem:Calabiid}
   The differential operators $\bar{\partial}$ and $\partial$, together with the left and right transfer operators $T_L$ and $T_R$ acting on the bigraded sheaf $\mathscr{A}^{*,*}$, satisfy the following commutation relations:
     \begin{equation}\label{dbarTR}
      [T_R, \bar{\partial}] =   T_R \bar{\partial} + \bar{\partial} T_R=0, \quad [T_R , \partial] = T_R \partial + \partial T_R  = \bar{\partial},
     \end{equation}
     \begin{equation}\label{dTL}
        [T_L, \partial] = T_L\partial + \partial T_L  = 0, \quad [T_L, \bar{\partial}] = T_L \bar{\partial} + \bar{\partial} T_L = \partial.
     \end{equation}
     Furthermore, the operators $\partial$ and $\bar{\partial}$ interact with higher powers of the transfer operators $T_R$ and $T_L$ via the following identities:
\begin{align}
    T_R^s \bar{\partial} &=(-1)^s \bar{\partial} T_R^s, \label{dbarTRs}\\
    T_L^s \partial &=(-1)^s \partial T_L^s, \label{dTLs}\\
    T_L^{s} \bar{\partial} &=(-1)^s  \bar{\partial} T_L^{s}+ s T_L^{s-1} \partial, \label{dbarTL2r}\\
    T_R^{s} \partial &=(-1)^s \partial T_R^{s} + s T_R^{s-1} \bar{\partial}. \label{dTR2r}
\end{align}
 \end{lemma}
 \begin{proof}
     On an affine chart $U$, write $\varphi\in\mathscr A^{p,q}(U)$ using increasing multi-indices, so that the factorials in the component expansion are omitted.
     \begin{equation*}
         \varphi=\varphi_{A_p,B_q}dx^{A_p}\otimes d\bar{x}^{B_q}.
     \end{equation*}
     On the one hand, we compute:
\[
 T_R\bar{\partial}\varphi=T_R\left(\frac{\partial\varphi_{A_p,B_q}}{\partial x^\gamma}dx^{A_p}\otimes d\bar{x}^\gamma\wedge d\bar{x}^{B_q}\right) =\frac{\partial \varphi_{A_p,B_q}}{\partial x^\gamma}\left(i_{\frac{\partial}{\partial x^\mu}}dx^{A_p}\right)\otimes d\bar{x}^\mu\wedge d\bar{x}^\gamma\wedge d\bar{x}^{B_q}.
\]
   On the other hand, we have:
\[
 \bar{\partial}T_R\varphi=\bar{\partial}\left(\varphi_{A_p,B_q}\left(i_{\frac{\partial}{\partial x^\mu}}dx^{A_p}\right)\otimes d\bar{x}^\mu\wedge d\bar{x}^{B_q}\right) =\frac{\partial \varphi_{A_p,B_q}}{\partial x^\gamma}\left(i_{\frac{\partial}{\partial x^\mu}}dx^{A_p}\right)\otimes d\bar{x}^\gamma\wedge d\bar{x}^\mu\wedge d\bar{x}^{B_q}.
\]
Comparing the two expressions, we conclude that $T_R\bar{\partial}\varphi=-\bar{\partial}T_R\varphi$.
Similarly, we have
\begin{equation*}
     \begin{split}
          &T_L\bar{\partial}\varphi=T_L\left(\frac{\partial\varphi_{A_p,B_q}}{\partial x^\gamma}dx^{A_p}\otimes d\bar{x}^\gamma\wedge d\bar{x}^{B_q}\right)\\
          =&\frac{\partial \varphi_{A_p,B_q}}{\partial x^\gamma}dx^\mu\wedge dx^{A_p}\otimes i_{\frac{\partial}{\partial \bar{x}^\mu}}\left( d\bar{x}^\gamma\wedge d\bar{x}^{B_q}\right)\\
          =&\frac{\partial \varphi_{A_p,B_q}}{\partial x^\gamma}dx^\gamma\wedge dx^{A_p}\otimes d\bar{x}^{B_q}-\frac{\partial \varphi_{A_p,B_q}}{\partial x^\gamma}dx^\mu\wedge dx^{A_p}\otimes  d\bar{x}^\gamma\wedge \left(i_{\frac{\partial}{\partial \bar{x}^\mu}}d\bar{x}^{B_q}\right)\\
          =&\partial \varphi-\frac{\partial \varphi_{A_p,B_q}}{\partial x^\gamma}dx^\mu\wedge dx^{A_p}\otimes  d\bar{x}^\gamma\wedge \left(i_{\frac{\partial}{\partial \bar{x}^\mu}}d\bar{x}^{B_q}\right).
     \end{split}
     \end{equation*}
On the other hand, we compute:
     \begin{equation*}
          \bar{\partial}T_L\varphi=\bar{\partial}\left(\varphi_{A_p,B_q}dx^\mu\wedge dx^{A_p}\otimes \left(i_{\frac{\partial}{\partial \bar{x}^\mu}}d\bar{x}^{B_q}\right)\right)
          =\frac{\partial \varphi_{A_p,B_q}}{\partial x^\gamma}dx^\mu\wedge dx^{A_p}\otimes  d\bar{x}^\gamma\wedge \left(i_{\frac{\partial}{\partial \bar{x}^\mu}}d\bar{x}^{B_q}\right).
     \end{equation*}
Therefore $T_L\bar{\partial}\varphi=\partial\varphi-\bar{\partial}T_L\varphi$.
The other two identities can be seen directly from the same contraction rules. With $\varepsilon_\mu=dx^\mu\wedge$ and $\bar\varepsilon_\mu=d\bar x^\mu\wedge$,
\[
 T_R\partial+\partial T_R =\sum_{i,\mu}(\iota_i\varepsilon_\mu+\varepsilon_\mu\iota_i) \otimes\bar\varepsilon_i\,\partial_\mu =\bar\partial,\qquad T_L\partial+\partial T_L =\sum_{i,\mu}(\varepsilon_i\varepsilon_\mu+\varepsilon_\mu\varepsilon_i) \otimes\bar\iota_i\,\partial_\mu=0.
\]
Thus all identities in~\eqref{dbarTR} and~\eqref{dTL} hold. The higher-order formulas \eqref{dbarTRs} and \eqref{dTLs} follow directly from \eqref{dbarTR} and \eqref{dTL}, respectively, by repeated application.

We now prove identities \eqref{dbarTL2r} and \eqref{dTR2r} by mathematical induction on $s$. The base case $s=1$ is valid by \eqref{dbarTR} and \eqref{dTL}, which has already been established. Assume that \eqref{dbarTL2r} holds for some fixed $s \geq 1$. We show that the formula also holds for $s+1$,
\begin{equation*}
    \begin{split}
      T_L^{s+1}\bar{\partial}=&T_LT_L^s\bar{\partial}=T_L(sT_L^{s-1}\partial+(-1)^s\bar{\partial}T_L^s)\\
      =&sT_L^s\partial+(-1)^sT_L\bar{\partial}T_L^s
      =sT_L^s\partial+(-1)^s(\partial-\bar{\partial}T_L)T_L^s\\
      =&sT_L^s\partial+(-1)^s\partial T_L^s-(-1)^s\bar{\partial}T_L^{s+1}
      =(s+1)T_L^s\partial+(-1)^{s+1}\bar{\partial}T_L^{s+1}.
    \end{split}
\end{equation*}
The identity \eqref{dTR2r} can be proved in the same manner.
\end{proof}

The sheaves of the double forms $\mathscr{A}^{*,*}$ inherit a natural algebraic structure from $\mathscr{A}^*$.
\begin{definition}
Let $\varphi\in\mathscr{A}^{p,q}(U)$ and $\psi\in\mathscr{A}^{p',q'}(U)$ on an affine chart $U$. Using increasing multi-indices, write
\begin{equation}\label{eq:locex}
    \varphi=\varphi_{A_p,B_q}dx^{A_p}\otimes d\bar{x}^{B_q},\quad \psi=\psi_{A_{p'},B_{q'}}dx^{A_{p'}}\otimes d\bar{x}^{B_{q'}}.
\end{equation}
We define the multiplication of $\varphi$ and $\psi$ as:
  \begin{equation}\label{multi1}
  \varphi\cdot\psi=\varphi_{A_p,B_q}\psi_{A_{p'},B_{q'}}(dx^{A_p}\wedge dx^{A_{p'}})\otimes(d\bar{x}^{B_q}\wedge d\bar{x}^{B_{q'}}).
  \end{equation}
  \end{definition}
  We observe that the multiplication \eqref{multi1} satisfies the associative law, distributive law and
  \begin{equation}\label{eq:cdotcomm}
      \psi\cdot\varphi=(-1)^{pp'+qq'}\varphi\cdot\psi.
  \end{equation}

\begin{lemma}\label{lem:dbarTRmult}
    The operators $\partial$, $\bar{\partial}$, $T_R$ and $T_L$ act as derivations with respect to the multiplication on $\mathscr{A}^{*,*}$.

    Let $\varphi\in\mathscr{A}^{p,q}(U)$ and $\psi\in\mathscr{A}^{p',q'}(U)$. The operators $\partial$, $\bar{\partial}$ and the multiplication operator satisfy
\begin{align}
    \bar{\partial}(\varphi\cdot\psi) &=(\bar{\partial}\varphi)\cdot\psi+(-1)^{q}\varphi\cdot(\bar{\partial}\psi), \label{dbarmult}\\
    \partial(\varphi\cdot\psi) &=(\partial\varphi)\cdot\psi+(-1)^{p}\varphi\cdot(\partial\psi). \label{dmult}
\end{align}
The operators $T_R$, $T_L$, and the multiplication operator satisfy
\begin{align}
    T_R(\varphi\cdot\psi) &=(T_R\varphi)\cdot\psi+(-1)^{p+q}\varphi\cdot(T_R\psi), \label{TRmult}\\
    T_L(\varphi\cdot\psi) &=(T_L\varphi)\cdot\psi+(-1)^{p+q}\varphi\cdot(T_L\psi). \label{TLmult}
\end{align}
\end{lemma}
\begin{proof}
The two differential identities follow by applying the ordinary exterior product rule in their respective factors. We spell out the signs for the transfer operators. Since the identities are bilinear, write $\varphi=\alpha\otimes\beta$ and $\psi=\alpha'\otimes\beta'$, of bidegrees $(p,q)$ and $(p',q')$. The contraction rule gives
\[
 T_R(\varphi\cdot\psi) ={}\sum_i(\iota_i\alpha)\wedge\alpha'\otimes d\bar x^i\wedge\beta\wedge\beta' +(-1)^p\sum_i\alpha\wedge\iota_i\alpha'\otimes d\bar x^i\wedge\beta\wedge\beta'.
\]
The first sum is $(T_R\varphi)\cdot\psi$. Moving $d\bar x^i$ past $\beta$ in the second sum contributes $(-1)^q$, so the second sum is $(-1)^{p+q}\varphi\cdot T_R\psi$. This proves~\eqref{TRmult}. For $T_L$, the contraction in the right factor contributes $(-1)^q$ to the second term; moving the inserted $dx^i$ past $\alpha$ contributes $(-1)^p$. This proves~\eqref{TLmult}. The same calculations with variable coefficients give~\eqref{dbarmult} and~\eqref{dmult} by differentiating the coefficient products.
\end{proof}

\subsection{Poincar\'e-type Lemmas for Right Primitive Forms}

We now study the existence of local solutions to the $\bar{\partial}$-equation for primitive forms.
These Poincar\'e-type lemmas are analogous to the classical Poincar\'e and $\partial\bar{\partial}$-lemmas in complex geometry. They guarantee the local exactness of right primitive forms under $\bar{\partial}$ and $\partial\bar{\partial}$, respectively, and thus provide the fundamental tools needed to compute the cohomology of right primitive forms and to construct explicit resolutions of affine sheaves. This analogy highlights the structural similarity between the affine Kodaira--Spencer deformation theory and the classical deformation theory of complex structures.

For every $q\ge p\ge0$, Li and Liu proved that a $\bar\partial$-closed right primitive form of bidegree $(p,q+1)$ on a star-shaped affine chart has a right primitive $\bar\partial$-potential of bidegree $(p,q)$ \cite[Theorem~2(1), p.~3, and \S3.6, Theorem~9, pp.~25--28]{LiLiuPrimitiveI}. The same local statement with flat coefficients follows by using a parallel frame. We give the proof for $p=0,1$, the cases used in the deformation complex.

\begin{theorem}\label{thm:pincarePr1}
    Let $U$ be a star-shaped affine coordinate chart on the affine manifold $M$.   Suppose that $p=0,1$, and $q\geq p$.
    If $\xi\in\mathscr{P}_R^{p,q+1}(U)$ is $\bar{\partial}$-closed, i.e., $\bar{\partial}\xi=0$, then there exists $\varphi\in\mathscr{P}_R^{p,q}(U)$ solving the equation $\xi=\bar{\partial}\varphi$.
\end{theorem}

\begin{proof}
By the assumption and the ordinary Poincar\'e lemma (Theorem \ref{thm:PoincarelemPar}), there exists $\tilde{\varphi}\in\mathscr{A}^{p,q}(U)$, such that
    \begin{equation}\label{dbartf=x}
        \bar{\partial}\tilde{\varphi}=\xi.
    \end{equation}

Our goal is to modify $\tilde{\varphi}$ into a right primitive form by adding suitable $\bar{\partial}$-exact terms.

\textbf{The case $p = 0$.}

Since $\mathscr{P}_R^{0,q}=\mathscr{A}^{0,q}$, the element $\tilde{\varphi}$ is already right primitive.

\textbf{The case $p = 1$.}

By \eqref{Calabipd}, the section space $\mathscr{A}^{1,q}(U)$ admits the following primitive decomposition:
\begin{equation*}
    \mathscr{A}^{1,q}(U)=\mathscr{P}_R^{1,q}(U)\oplus T_L\mathscr{P}_R^{0,q+1}(U).
\end{equation*}
Then there exist right primitive elements $\psi_0\in\mathscr{P}_R^{1,q}(U)$ and $\psi_1\in\mathscr{P}_R^{0,q+1}(U)$ such that
\begin{equation}\label{tfpc1}
    \tilde{\varphi}=\psi_0+T_L\psi_1.
\end{equation}
Since $\xi$ is right primitive, it follows from \eqref{dbartf=x} and \eqref{tfpc1} that
\begin{equation}\label{TRx}
0=T_R\xi=T_R\bar{\partial}\tilde{\varphi}=T_R\bar{\partial}\psi_0+T_R\bar{\partial}T_L\psi_1.
\end{equation}
Since $T_R\bar{\partial}=-\bar{\partial}T_R$, it follows from Lemma \ref{lem:TRTLids} that
\begin{align}
    T_R\bar{\partial}\psi_0 &=-\bar{\partial}T_R\psi_0=0, \label{TRx1}\\
    T_R\bar{\partial}T_L\psi_1 &=-\bar{\partial}T_RT_L\psi_1= -(q+1)\bar{\partial}\psi_1. \label{TRx2}
\end{align}
From equations \eqref{TRx} - \eqref{TRx2}, we obtain $\bar{\partial}\psi_1=0$.
By the case $p=0$, there exists an element $\beta_1\in\mathscr{P}_R^{0,q}(U)$ such that $\psi_1=\bar{\partial}\beta_1$.
Applying Lemma \ref{lem:TRTLids} and Lemma \ref{lem:Calabiid}, we obtain
\begin{equation}\label{TR(TLpsi+dbarbeta)=0}
    \begin{split}
        &T_R\left(T_L\psi_1+\frac{q+1}{q}\bar{\partial}T_L\beta_1\right)
       = T_RT_L\psi_1+\frac{q+1}{q}T_R\bar{\partial}T_L\beta_1\\
       =& (q+1)\psi_1  -\frac{q+1}{q}\bar{\partial}T_RT_L\beta_1
       = (q+1)\psi_1 -(q+1)\bar{\partial}\beta_1 =0.
    \end{split}
\end{equation}
This shows that the form $T_L\psi_1+\frac{q+1}{q}\bar{\partial}T_L\beta_1$ is right primitive.
Therefore, we obtain a right primitive element
\begin{equation*}
    \varphi:=\tilde{\varphi}+\frac{q+1}{q}\bar{\partial}T_L\beta_1=\psi_0+\left(T_L\psi_1+\frac{q+1}{q}\bar{\partial}T_L\beta_1\right),
\end{equation*}
which differs from $\tilde{\varphi}$ by a $\bar{\partial}$-exact form. Hence
\begin{equation}\label{xi=dbphi}
    \bar{\partial}\varphi=\bar{\partial}\tilde{\varphi}=\xi.
\end{equation}
\end{proof}
The diagonal case uses a $\partial\bar\partial$-potential. We recall the case $p=1$ of the diagonal lemma in \cite[Theorem~2(2), p.~3]{LiLiuPrimitiveI}.
\begin{theorem}\label{thm:pincarePr2}
    Let $U$ be a star-shaped affine coordinate chart on the affine manifold $M$.    If $\xi\in\mathscr{P}_R^{1,1}(U)$ is $\bar{\partial}$-closed, i.e., $\bar{\partial}\xi=0$, then there exists $\beta\in\mathscr{P}_R^{0,0}(U)$ solving the equation $\xi=\partial\bar{\partial}\beta$.
\end{theorem}

\begin{proof}

Suppose that $\xi\in\mathscr{P}_R^{1,1}(U)$ is $\bar{\partial}$-closed, i.e., $\bar{\partial}\xi=0$. Then there exists $\tilde{\varphi}\in \mathscr{A}^{1,0}(U)$ such that $\bar{\partial}\tilde{\varphi}=\xi$.

Since $\tilde{\varphi} \in \mathscr{A}^{1,0}(U)$, we have
$\tilde{\varphi}=T_L\psi_1,$
with $\psi_1 \in \mathscr{A}^{0,1}(U)$. Since $\xi$ is primitive, we obtain
 \begin{equation*}
     0=T_R\xi=T_R\bar{\partial}\tilde{\varphi}=T_R\bar{\partial}T_L\psi_1=-\bar{\partial}T_RT_L\psi_1=-\bar{\partial}\psi_1.
 \end{equation*}
By Theorem \ref{thm:pincarePr1}, there exists $\beta \in \mathscr{P}_R^{0,0}(U)$ such that $\psi_1 = \bar{\partial} \beta$.
By Corollary~\ref{cor:calabideccor} and Lemma~\ref{lem:Calabiid}, one obtains
\begin{equation*}
    \tilde{\varphi} = T_L \bar{\partial} \beta = -\bar{\partial} T_L \beta + \partial \beta = \partial \beta.
\end{equation*}
Hence $\xi=\bar{\partial}\tilde{\varphi}=\bar{\partial}\partial\beta$.
\end{proof}

\subsection{Right Primitive Cohomology and Affine Sheaves}
\label{sec:affform}

\begin{theorem}
    Let $M$ be an affine manifold of dimension $n$ and $F$ a flat bundle over $M$. The sequence
\begin{equation}\label{eq:pc}
    0\longrightarrow \Gamma(F)\stackrel{\partial\bar{\partial}}{\longrightarrow} P_R^{1,1}(M;F)\stackrel{\bar{\partial}}{\longrightarrow} P_R^{1,2}(M;F) \stackrel{\bar{\partial}}{\longrightarrow}\cdots  \stackrel{\bar{\partial}}{\longrightarrow}P_R^{1,n}(M;F)\stackrel{\bar{\partial}}{\longrightarrow}0
\end{equation}
is a cochain complex, with $\Gamma(F)$ in degree zero.
\end{theorem}
\begin{proof}
For a section $s$ of $F$, the transfer identities give
\[
 T_R\partial\bar\partial s
   =\bar\partial^2s-\partial T_R\bar\partial s=0,
\]
because $T_Rs=0$ and $T_R\bar\partial=-\bar\partial T_R$. Thus the first differential has primitive image. If $T_Ru=0$, then $T_R\bar\partial u=-\bar\partial T_Ru=0$, so all subsequent differentials also have primitive image. Finally $\bar\partial\partial\bar\partial=\partial\bar\partial^2=0$ and $\bar\partial^2=0$. These identities prove that~\eqref{eq:pc} is a complex. In a local parallel frame of $F$ they hold coefficientwise and hence also for the twisted forms.
\end{proof}

\begin{definition}
    For $1\le q\le n$, let $\mathfrak P_R^{1,q}(M;F)$ be the degree-$q$ cohomology group of \eqref{eq:pc}. For $q>1$ this gives
    \begin{equation}\label{eq:pcoh1}
     \mathfrak{P}^{1,q}_R(M;F)=\frac{{\rm ker}(\bar{\partial}:P_R^{1,q}(M;F)\to P_R^{1,q+1}(M;F))}{\bar{\partial}P_R^{1,q-1}(M;F)},
\end{equation}
whereas for $q=1$ we have
\begin{equation}\label{eq:pcoh0}
     \mathfrak{P}^{1,1}_R(M;F)=\frac{{\rm ker}(\bar{\partial}:P_R^{1,1}(M;F)\to P_R^{1,2}(M;F))}{\partial\bar{\partial}\Gamma(F)}.
\end{equation}
\end{definition}

This complex \eqref{eq:pc}  is fundamental for developing the affine Kodaira--Spencer deformation theory.

Next, we introduce the sheaf of germs of affine functions on an affine manifold. This sheaf is a specific example within a class of sheaves deeply connected to the right primitive cohomology groups on affine manifolds.

Let $M$ be an affine manifold with $\dim M=n$.
Let $(U;x^i)$ be a connected affine coordinate chart of $M$. A function $f\in\mathscr{A}^0(U)$ is affine and denoted by $f\in\mathcal{AF}^0(U)$, if it has the form
\begin{equation}
	f(x)=\sum_{i=1}^n a_{i}x^i+b
\end{equation}
where $a_{i}$ and $b$ are constants for $i=1,2,\ldots, n$.
\begin{lemma}\label{lem:af=ddbf}
    $f\in\mathcal{AF}^0(U)$ if and only if $\partial\bar{\partial} f=0$.
\end{lemma}
\begin{proof}
A direct computation shows that
\begin{equation}\label{eq:ddbarf=0}
	\partial\bar{\partial} f=dx^i\otimes \bar{\partial}\frac{\partial f}{\partial x^i}.
\end{equation}
By  \eqref{eq:ddbarf=0},  equation $\partial\bar{\partial} f=0$ holds if and only if  $\bar{\partial}\frac{\partial f}{\partial x^i}=0$, which is equivalent to $\frac{\partial f}{\partial x^i}$ being constant on $U$ for $i=1,2,\ldots, n$.
\end{proof}

\begin{definition}
    The \emph{sheaf of affine functions} $\mathcal{AF}^0$ of germs of affine functions of the affine manifold $M$ is the sheaf generated by the presheaf
    \begin{equation}
        \mathcal{AF}^0(U):=\{ f \in \mathscr{A}^0(U)|\, \partial\bar{\partial}f=0\}.
    \end{equation}
  \end{definition}

The primitive Poincar\'e lemmas give a fine resolution of $\mathcal{AF}^0$ and identify its sheaf cohomology with primitive cohomology.

\begin{theorem}\label{thm:cohomologyaffp}
On an affine manifold $M$ with $\dim M=n$, the sheaf $\mathcal{AF}^0$  admits a fine resolution
\begin{equation}\label{DR}
	0\longrightarrow \mathcal{AF}^0\stackrel{i}{\hookrightarrow}\mathscr{A}^0\stackrel{\partial\bar{\partial}}{\longrightarrow} \mathscr{P}_R^{1,1} \stackrel{\bar{\partial}}{\longrightarrow}\mathscr{P}_R^{1,2}\stackrel{\bar{\partial}}{\longrightarrow}\cdots\stackrel{\bar{\partial}}{\longrightarrow}\mathscr{P}_R^{1,n}\to 0
\end{equation}

The cohomology groups of the sheaf $\mathcal{AF}^0$ are related to the primitive cohomology groups as follows:
    \begin{equation}\label{eq:affcohomology1}
        H^q(M;\mathcal{AF}^0)\cong \mathfrak{P}_R^{1,q}(M;\mathbb{R}), \quad q\geq 1,
    \end{equation}
    and
    \begin{equation}\label{eq:affcohomology0}
        H^0(M;\mathcal{AF}^0)=\mathcal{AF}^0(M)=\{f\in \mathscr{A}^0(M)|\,\partial\bar{\partial}f=0\}.
    \end{equation}
\end{theorem}
\begin{proof}
Exactness at $\mathscr A^0$ follows from Lemma~\ref{lem:af=ddbf}. Exactness at the primitive sheaves follows from Theorems~\ref{thm:pincarePr1} and \ref{thm:pincarePr2}. These sheaves are fine by Lemma~\ref{lem:primitiveshfine}. The cohomological statements follow by taking global sections.
\end{proof}

For a flat bundle $F$, put $\mathcal{AF}^0(F)=\mathcal{AF}^0\otimes_{\mathbb{R}}\mathcal P_\nabla(F)$.
This is a tensor product of sheaves of real vector spaces. The sheaf $\mathcal{AF}^0$ is not a sheaf of rings, since products of affine functions need not be affine.

\begin{corollary}\label{cor:affine-resolution}
The following sequence is a fine resolution:
\begin{equation}\label{eq:twisted-affine-resolution}
 0\longrightarrow\mathcal{AF}^0(F)\longrightarrow\mathscr A^0(F)
 \xrightarrow{\partial\bar\partial}\mathscr P_R^{1,1}(F)
 \xrightarrow{\bar\partial}\cdots\xrightarrow{\bar\partial}
 \mathscr P_R^{1,n}(F)\longrightarrow0.
\end{equation}
In particular, for the sheaf $\Theta$ of infinitesimal affine transformations,
\begin{equation}\label{eq:theta-cohomology}
 \Theta\cong\mathcal{AF}^0(TM),\qquad
 H^q(M;\Theta)\cong\mathfrak P_R^{1,q}(M;TM),\quad q\ge1.
\end{equation}
\end{corollary}
\begin{proof}
In a local parallel frame of $F$, the scalar resolution is applied to each coefficient. This gives local exactness, and the sheaves of smooth primitive sections are fine. For $F=TM$, an infinitesimal affine transformation has affine coefficients in every affine coordinate frame. Thus its sheaf is precisely $\mathcal{AF}^0(TM)$.
\end{proof}

\begin{remark}[First jets of affine sections]\label{rem:affine-jets}
The connection of $F$ identifies $J^1F$ with $F\oplus(T^*M\otimes F)$ by $j^1s=(s,\nabla^Fs)$. In this splitting define
\[
 \mathcal D_X(u,A)=(\nabla^F_Xu-A(X),\,\nabla_XA),
\]
where the second component uses the induced connection. In an affine chart and a parallel frame of $F$, the jets of constant and coordinate-linear sections give a parallel frame for $\mathcal D$. In particular, $\mathcal D$ is flat. Regard a right primitive $(1,q)$-form $\beta$ as a $q$-form with values in $T^*M\otimes F$. Then
\[
 d^{\mathcal D}(j^1s)=(0,\partial\bar\partial s),\qquad
 d^{\mathcal D}(0,\beta)=(-T_R\beta,\bar\partial\beta)
                         =(0,\bar\partial\beta).
\]
Thus $s\mapsto j^1s$ in degree zero and $\beta\mapsto(0,\beta)$ in positive degrees give a morphism to the de Rham complex of $(J^1F,\mathcal D)$. Both sheaf complexes are fine resolutions of $\mathcal{AF}^0(F)$, and the morphism agrees with the jet identification on their degree-zero kernels. It therefore induces an isomorphism on cohomology. For $F=TM$ this describes in primitive forms the reduced affine resolution discussed by Goldschmidt \cite[pp.~2, 4 and Theorem~3.1, p.~25]{Goldschmidt1985}.

For $F=TM$, write $E=\mathcal P_\nabla(TM)$ and let $\theta$ be the $TM$-valued one-form $\theta(Y)=Y$. Torsion-freeness gives $d^\nabla\theta=0$. The locally exact sequence
\[
 0\longrightarrow E\longrightarrow\Theta
   \xrightarrow{\ \nabla\ }\End(E)\longrightarrow0
\]
sends a germ of an affine field to its parallel derivative. The connecting homomorphism sends $I\in H^0(M;\End(E))$ to $-[\theta]\in H^1(M;E)$, since the smooth lift $(0,I)$ has $\mathcal D$-derivative $(-\theta,0)$. Thus the radiance obstruction $r=[\theta]$ vanishes precisely when there is a global affine field $X$ with $\nabla X=I$. See Goldman and Hirsch \cite[\S2.4, pp.~641--642]{GoldmanHirsch1984}.

Suppose that $M$ is closed and connected and that $\nabla$ preserves a volume form. By a result of Baues \cite[Corollary~3.7]{Baues2010Prehomogeneous}, evaluation at each $p\in M$ gives an injection $H^0(M;\Theta)\to T_pM$, so that $\dim H^0(M;\Theta)\leq\dim M$.
\end{remark}

\section{Local Deformations of Affine Structures}
\label{sec:locdeformation}
In this section, we develop the affine Kodaira--Spencer map and describe the integrability equation for connection differences. The coefficient sheaf is the affine automorphism sheaf $\Theta$ of Corollary~\ref{cor:affine-resolution}. Its first cohomology describes first-order deformation classes, while obstruction classes lie in its second cohomology.

\subsection{Differentiable Families of Affine Structures}
We begin by introducing the concept of a \emph{differentiable family of affine structures}. This notion parallels the framework for families of complex structures as developed in~\cite{MK,KoBook}, and has also been formulated in a broader context in~\cite{Sp60,Sp1,Sp1b,Sp2}.

Let $\mathbb{R}^n$ denote the standard affine space, and let $\mathsf{Aff}(\mathbb{R}^n)$ denote the group of affine automorphisms (or transformations) of $\mathbb{R}^n$. Each element of $\mathsf{Aff}(\mathbb{R}^n)$ consists of a linear part and a translation, with the linear part necessarily invertible. Let $\Gamma$ denote the set of local affine transformations of $\mathbb{R}^n$; this defines a pseudogroup of local transformations on $\mathbb{R}^n$.

Let $B$ be a smooth manifold, and let $\Omega \subset \mathbb{R}^n$ be an open domain. Consider the product manifold $\Omega \times B$, and let $\pi : \Omega \times B \to B$ be the canonical projection onto the second factor. Suppose $h : \Omega \times B \to \Omega \times B$ is a diffeomorphism satisfying $\pi \circ h = \pi$, i.e., $h$ preserves the fibers of the projection. Then $h$ must be of the form
\begin{equation}
    h : (p, t) \mapsto (h(p,t), t), \quad p \in \Omega,\ t \in B.
\end{equation}
We denote by $h_t$ the restriction of $h$ to the fiber $\Omega \times \{t\}$, so that $h_t(p) = h(p, t)$.

It is straightforward to verify that the collection $\Gamma^B$ of all local diffeomorphisms $h$ of $\mathbb{R}^n \times B$ satisfying $\pi \circ h = \pi$ and $h_t \in \Gamma$ for each $t \in B$ defines a pseudogroup on $\mathbb{R}^n \times B$.

Now, let $\mathcal{M}$ be a differentiable fiber bundle over $B$ whose fibers are closed differentiable manifolds. That is, $\pi:\mathcal{M}\to B$ is a smooth locally trivial bundle with closed fibers $M_t=\pi^{-1}(t)$.
\begin{definition}\label{def:difamilyaffmfd}
A \emph{system of local $\Gamma^B$-coordinates} on a fiber bundle $\mathcal{M}$ over $B$ is a collection $\{h_i\}$ of local diffeomorphisms $h_i:\mathcal{U}_i\to\mathbb{R}^n\times B$ satisfying the following conditions:
\begin{enumerate}
    \item[(1)] The domains $\{\mathcal{U}_i\}$ form an open cover of $\mathcal{M}$;
    \item[(2)] $\pi \circ h_i = \pi|_{\mathcal{U}_i}$;
    \item[(3)] For any $i, k$ with $\mathcal{U}_i \cap \mathcal{U}_k \neq \emptyset$, the transition map $h_i \circ h_k^{-1}$ belongs to $\Gamma^B$ on its domain of definition.
\end{enumerate}

Two systems $\{h_i\}$ and $\{h_i'\}$ of local $\Gamma^B$-coordinates on $\mathcal{M}$ are said to be \emph{$\Gamma^B$-equivalent} if the transition maps $h_i' \circ h_j^{-1}$ belong to $\Gamma^B$ wherever defined. A \emph{$\Gamma^B$-structure} on $\mathcal{M}$ over $B$ is a $\Gamma^B$-equivalence class of such systems of local $\Gamma^B$-coordinates.

A \emph{differentiable family of affine manifolds} is a differentiable fiber bundle $\mathcal{M}$ over a connected differentiable manifold $B$, together with a $\Gamma^B$-structure on $\mathcal{M}$.
\end{definition}

Let $\{h_i\}$ be a system of local $\Gamma^B$-coordinates representing the $\Gamma^B$-structure on the family $\mathcal{M}$. For each $t\in B$, put $h_{i,t}:=h_i|_{\pi^{-1}(t)}$. Then $h_{i,t}$ is a local diffeomorphism from the fiber $\pi^{-1}(t)$ into $\mathbb{R}^n$, by identifying $\mathbb{R}^n \times \{t\}$ with $\mathbb{R}^n$. Consequently, the collection $\{h_{i,t}\}$ defines a system of local $\Gamma$-coordinates on $\pi^{-1}(t)$, thereby inducing an affine structure on the fiber $\pi^{-1}(t)$.

We denote by $M_t$ the fiber $\pi^{-1}(t)$ equipped with the affine structure on $\pi^{-1}(t)$ defined by the collection $\{h_{i,t}\}$. This affine manifold $M_t$ is referred to as the \emph{fiber over $t$} of the family $\mathcal{M}$, and we maintain the notation $M_t = \pi^{-1}(t)$ for consistency.

Given a fiber $M_{t_0}$ of $\mathcal{M}$, any other fiber $M_t$ is called a \emph{deformation of the affine manifold} $M_{t_0}$.

For a submanifold $S \subset B$, the $\Gamma^B$-structure on $\pi : \mathcal{M} \to B$ induces a $\Gamma^S$-structure on $\pi^{-1}(S)$. We refer to $\pi^{-1}(S)$ as the \emph{restriction of the family} $\mathcal{M}$ to $S$, denoted by $\mathcal{M}|_{S}$.

\begin{definition}
Let $\pi : \mathcal{M} \to B$ and $\pi' : \mathcal{M}' \to B$ be two differentiable families of closed affine manifolds, with $\{h_i\}$ and $\{h'_i\}$ denoting their respective systems of local $\Gamma^B$-coordinates. We say that $\mathcal{M}$ and $\mathcal{M}'$ are \emph{differentiably equivalent} if there exists a diffeomorphism $h : \mathcal{M} \to \mathcal{M}'$ such that $\pi' \circ h = \pi$ and
\[
    \{h'_i \circ h \circ h_k^{-1}\} \subset \Gamma^B.
\]
\end{definition}

Let $M$ be a closed affine manifold, and let $\{h_i\}$ be a system of local $\Gamma$-coordinates on $M$. Define the local diffeomorphism
\begin{equation}\label{eqtrivialsys}
    \hat{h}_i : U_i \times B \to \mathbb{R}^n \times B, \quad (p,t) \mapsto (h_i(p), t), \quad \text{for } p \in U_i, \, t \in B.
\end{equation}
Then the collection $\{\hat{h}_i\}$ determines a $\Gamma^B$-structure on $M \times B$, which is referred to as the \emph{trivial $\Gamma^B$-structure}.

\begin{definition}
A family $\mathcal{M} \to B$ is said to be \emph{differentiably trivial} if it is differentiably equivalent to the product family $M_{t_0} \times B \to B$, where $M_{t_0}$ is a fiber of $\mathcal{M}$.

A family $\mathcal{M} \to B$ is said to be \emph{locally differentiably trivial} if, for every point $t \in B$, there exists a neighborhood $S \subset B$ such that the restricted family $\mathcal{M}|_S \to S$ is differentiably trivial.
\end{definition}
\subsection{Affine Kodaira--Spencer Maps}

Let $\pi:\mathcal{M}\to B$ be a differentiable family of closed affine manifolds. Let $\{h_i\}$ be a system of local $\Gamma^B$-coordinates belonging to the  $\Gamma^B$-structure of the family $\mathcal{M}$. Let $\mathcal{U}_i$ denote the domain of $h_i$. For any $p\in\mathcal{U}_i$, we denote that
\begin{equation}
	h_i(p)=(x_i, t)
\end{equation}
where $x_i=x_i(p)\in\mathbb{R}^n$ and $t=\pi(p)$. $(x_i, t)$ is called the local $\Gamma^B$-coordinate of $p$ on $\mathcal{U}_i$. Let $g_{ji}=h_jh_i^{-1}$, then
\begin{equation}
    g_{ji}:(x_i,t)\to(x_j,t)=(f_{ji}(x_i,t),t).
\end{equation}
By Definition \ref{def:difamilyaffmfd}, $f_{ji}(x_i,t)$ is a local affine transformation of $\mathbb{R}^n$ that belongs to $\Gamma$. We can explicitly express $f_{ji}(x_i,t)$ as
\begin{equation}
	f_{ji}(x_i,t)=(f_{ji}^1(x_i, t),\ldots,f_{ji}^n(x_i, t)),
\end{equation}
where each  $f_{ji}^\alpha$ is an affine function in $(x^1_i,\ldots,x^n_i)$. We denote
\begin{equation}\label{trans affine}
	x^\alpha_j=f_{ji}^\alpha(x_i,t)=A_{ji,\beta}^\alpha(t) x_i^\beta+b_{ji}^\alpha (t).
\end{equation}

Let $M_t=\pi^{-1}(t)$ be the fiber over $t\in B$, and let $(t^1,\ldots,t^m)$ be local coordinates on $B$ near $t$.
For any tangent vector
\begin{equation*}
    \frac{\partial}{\partial t}=\sum_{\nu=1}^m c^\nu\frac{\partial}{\partial t^\nu}
\end{equation*}
of $B$ at $t$, we set
\begin{equation}\label{theta}
\theta_{ji}(t):=\theta_{ji}(p,t):=\frac{\partial f_{ji}^\alpha}{\partial t}\frac{\partial}{\partial x_j^\alpha}=	\left(\frac{\partial A_{ji,\beta}^\alpha}{\partial t}(t) x_i^\beta+\frac{\partial b_{ji}^\alpha}{\partial t}(t) \right)\frac{\partial}{\partial x_j^\alpha}.
\end{equation}
An \emph{affine vector field} on an affine manifold $M$ is defined as a smooth vector field whose coefficients are affine functions with respect to every affine coordinate system on $M$. Let $\Theta_t:=\mathcal{AF}^0(TM_t)$ denote the sheaf of germs of affine vector fields over $M_t$.
Then $\theta_{ji}(t)\in\Gamma(\mathcal{U}_j\cap\mathcal{U}_i\cap M_t,\Theta_t)$ represents an affine vector field on $\mathcal{U}_j\cap\mathcal{U}_i\cap M_t$.

\begin{lemma}\label{lem:cycle}
	On $\mathcal{U}_k\cap\mathcal{U}_j\cap\mathcal{U}_i\cap M_t\neq \emptyset$, the following identity holds
	\begin{equation}\label{ks closed}
		\theta_{ki}(t)=\theta_{kj}(t)+\theta_{ji}(t).
	\end{equation}
\end{lemma}
\begin{proof}
From the identity \[
g_{ki}=h_kh^{-1}_i=(h_kh^{-1}_j)(h_jh^{-1}_i)=g_{kj}g_{ji},
\] it follows that
\begin{equation}\label{eq:coortr0}
    (f_{ki}(x_i,t),t)=g_{ki}(x_i,t)=g_{kj}g_{ji}(x_i,t)=g_{kj}(f_{ji}(x_i,t),t)=(f_{kj}(f_{ji}(x_i,t),t),t).
\end{equation}
By comparing the coordinates in \eqref{eq:coortr0}, we derive
	\begin{equation}\label{eq:coortr1}
		f_{ki}(x_i,t)=f_{kj}(f_{ji}(x_i,t),t).
	\end{equation}
Taking the derivative of both sides of \eqref{eq:coortr1} with respect to $t$, we obtain
\begin{equation*}
	\frac{\partial f^{\alpha}_{ki}}{\partial t}=\frac{\partial f^{\alpha}_{kj}}{\partial x^\gamma_j}\frac{\partial f^{\gamma}_{ji}}{\partial t}+\frac{\partial f^{\alpha}_{kj}}{\partial t}.
\end{equation*}
Consequently,
\begin{equation*}
	\theta_{ki}(t)=	\frac{\partial f^{\alpha}_{ki}}{\partial t}\frac{\partial}{\partial x_k^\alpha}=\frac{\partial f^{\alpha}_{kj}}{\partial x^\gamma_j}\frac{\partial f^{\gamma}_{ji}}{\partial t}\frac{\partial}{\partial x_k^\alpha}+\frac{\partial f^{\alpha}_{kj}}{\partial t}\frac{\partial}{\partial x_k^\alpha}=\theta_{kj}(t)+\theta_{ji}(t).
\end{equation*}
This proves the equation \eqref{ks closed}.
\end{proof}

By the equation \eqref{ks closed}, we obtain a class $\{\theta_{ki}(t)\}\in H^1(M_t;\Theta_t)$ in the \v{C}ech cohomology of the sheaf $\Theta_t$. This map is referred to as the \emph{affine Kodaira--Spencer map} (KS-map for short) of the affine family $\mathcal{M}\to B$,
\begin{equation*}
	\mathsf{KS}:T_tB\longrightarrow H^1(M_t;\Theta_t), \quad \forall t\in B,
\end{equation*}
where the class $\{\theta_{ki}(t)\}$ is called the \emph{$\mathsf{KS}$-class} corresponding to $\frac{\partial}{\partial t}$.

The class is independent of the chosen family coordinates. Indeed, replace $x_i$ by $\widetilde x_i=a_i(x_i,t)$, where $a_i$ is affine in $x_i$, and let $v_i$ be the intrinsic affine vector field represented by the derivative of $a_i$ at fixed $x_i$. Differentiating the new transition functions gives
\[
 \widetilde\theta_{ji}=\theta_{ji}+v_j-v_i
\]
after expressing all vector fields in the same coordinates. This changes the cocycle by a coboundary. Refining the cover does not change its cohomology class, and differentiation is linear in the tangent vector of the base. Thus the construction defines the stated linear map intrinsically.

By Corollary~\ref{cor:affine-resolution}, we have
\begin{equation}\label{eq:H1cech=deRam}
    H^1(M_t;\Theta_t)\cong \mathfrak{P}_R^{1,1}(M_t;TM_t).
\end{equation}
Thus the affine $\mathsf{KS}$-map takes image in  $\mathfrak{P}_R^{1,1}(M_t;TM_t)$, i.e.,
\begin{equation*}
	\mathsf{KS}:T_tB\longrightarrow \mathfrak{P}_R^{1,1}(M_t;TM_t), \quad \forall t\in B.
\end{equation*}

This construction generalizes the classical Kodaira--Spencer map for complex structures to the setting of affine manifolds. By encoding infinitesimal deformations in terms of the cohomology of right primitive $(1,1)$-forms with values in the tangent bundle, the affine Kodaira--Spencer map provides a concrete and computable tool for studying families of affine structures. In particular, it allows one to analyze obstructions, compute deformation spaces, and establish analogues of classical results from complex geometry in the affine context.

Choose a local smooth trivialization of the underlying bundle when differentiating the coordinate functions $x_i$ with respect to a base parameter. We now characterize the element $\{\eta\}$ in  $\mathfrak{P}_R^{1,1}(M_t;TM_t)$ that represents the class $\{\theta_{ki}(t)\}$ via the isomorphism \eqref{eq:H1cech=deRam}.

\begin{lemma}\label{lem:KSdeRham}
Let $\mathcal{M}\to B$ be a differentiable family of closed affine manifolds. Let $t\in B$ be a fixed point in the base manifold. Let $\{\eta\}$ denote the image of $\frac{\partial}{\partial t}$ under the affine $\mathsf{KS}$-map in $\mathfrak{P}_R^{1,1}(M_t;TM_t)$. Then $\eta$ admits the local expression
	\begin{equation}
		\eta=\bar{\partial}\partial\xi_k:=-\bar{\partial}\partial\left(\frac{\partial x^\beta_k}{\partial t}\right)\otimes\frac{\partial}{\partial x_k^\beta},
	\end{equation}
 where $\partial$ and $\bar{\partial}$ are the exterior operators of the affine manifold $M_t$.
\end{lemma}
\begin{proof}
Differentiating \eqref{trans affine} in the chosen trivialization gives
\begin{equation*}
	\frac{\partial x^\alpha_j}{\partial t}=A^\alpha_{ji,\beta}\frac{\partial x^\beta_i}{\partial t}+\left(\frac{\partial A_{ji,\beta}^\alpha}{\partial t}(t) x_i^\beta+\frac{\partial b_{ji}^\alpha}{\partial t}(t) \right).
\end{equation*}
Therefore
\begin{equation*}
\begin{split}
    \frac{\partial x^\alpha_j}{\partial t}\frac{\partial}{\partial x_j^\alpha}=&A^\alpha_{ji,\beta}\frac{\partial x^\beta_i}{\partial t}\frac{\partial}{\partial x_j^\alpha}+\left(\frac{\partial A_{ji,\beta}^\alpha}{\partial t}(t) x_i^\beta+\frac{\partial b_{ji}^\alpha}{\partial t}(t) \right)\frac{\partial}{\partial x_j^\alpha}\\
    =&\frac{\partial x^\beta_i}{\partial t}\frac{\partial}{\partial x_i^\beta}+\left(\frac{\partial A_{ji,\beta}^\alpha}{\partial t}(t) x_i^\beta+\frac{\partial b_{ji}^\alpha}{\partial t}(t) \right)\frac{\partial}{\partial x_j^\alpha}.
\end{split}
\end{equation*}
From the definition \eqref{theta}, we obtain
\begin{equation*}
	\theta_{ji}=\frac{\partial x^\alpha_j}{\partial t}\frac{\partial}{\partial x_j^\alpha}-\frac{\partial x^\beta_i}{\partial t}\frac{\partial}{\partial x_i^\beta}.
\end{equation*}
Thus
\[
 \theta_{ji}=\xi_i-\xi_j,\qquad
 \xi_k:=-\frac{\partial x^\beta_k}{\partial t}\frac{\partial}{\partial x_k^\beta}.
\]
Since the coefficients of $\theta_{ji}$ are affine functions on each connected component of an overlap, it follows from Lemma \ref{lem:af=ddbf} that
\begin{equation*}
	0=\partial\bar{\partial}\theta_{ji}=\partial\bar{\partial}\xi_i-\partial\bar{\partial}\xi_j.
\end{equation*}
Therefore \[
\partial\bar{\partial}\xi_i\in\mathscr{P}_R^{1,1}(TM_t)(\mathcal{U}_i\cap M_t),
\]
and $\eta:=\partial\bar{\partial}\xi_k$
defines a global section of $\mathscr{P}_R^{1,1}(TM_t)$. It is closed because $\bar\partial\partial\bar\partial=0$. Using the \v{C}ech coboundary convention $(\delta\xi)_{ji}=\xi_i-\xi_j$, the resolution~\eqref{eq:twisted-affine-resolution} identifies this closed form with the class of $\{\theta_{ji}\}$. A change of the smooth trivialization changes the fields $\xi_i$ by a global vector field, so the resulting $\eta$ changes by a global $\partial\bar\partial$-exact form. This proves the formula and its independence of that auxiliary choice.

\end{proof}

\subsection{Connection Differences and Maurer--Cartan Equations}
\label{sec:MC}
Fix an affine manifold $(M,\nabla)$. The difference between two torsion-free connections is a section of $TM\otimes S^2T^*M=P_R^{1,1}\otimes TM$. Thus every torsion-free connection has a unique expression $\nabla+\varphi$, where $\varphi\in P_R^{1,1}(M;TM)$. We refer to $\varphi$ as a \emph{connection difference}.

We first define the bracket used in the integrability equation. In an affine coordinate chart, write
\[
 \varphi=\varphi^\beta_\alpha\frac{\partial}{\partial x^\beta}\otimes dx^\alpha,
 \qquad
 \psi=\psi^\beta_\alpha\frac{\partial}{\partial x^\beta}\otimes dx^\alpha,
\]
where the coefficients are right exterior forms of degrees $q$ and $q'$, respectively. As matrix-valued forms, define
\begin{equation}\label{eq:brackdef01}
 [\varphi,\psi]^\beta_\alpha
 =(-1)^{qq'}\psi^\beta_\gamma\wedge\varphi^\gamma_\alpha
       -\varphi^\beta_\gamma\wedge\psi^\gamma_\alpha.
\end{equation}
Equivalently, with the double-form multiplication of \eqref{multi1},
\[
 [\varphi,\psi]^\beta
 =\varphi^\gamma\cdot\psi^\beta_\gamma
       -\varphi^\beta_\gamma\cdot\psi^\gamma.
\]
This is the negative of the usual graded commutator of endomorphism-valued forms. It is defined intrinsically by tensor contractions.

\begin{theorem}\label{lem:DGLA}
The complex $(\mathscr A^{1,*}(TM),\bar\partial,[-,-])$ is a differential graded Lie algebra. Its right primitive subcomplex is a differential graded Lie subalgebra. For forms $\varphi,\psi,\chi$ of right degrees $q,q',q''$, respectively,
\begin{align}
 &[\psi,\varphi]=-(-1)^{qq'}[\varphi,\psi],\label{bracket01com}\\
 &(-1)^{qq''}[\varphi,[\psi,\chi]]
 +(-1)^{qq'}[\psi,[\chi,\varphi]]
 +(-1)^{q'q''}[\chi,[\varphi,\psi]]=0,\label{bracket01Jacobi}\\
 &\bar\partial[\varphi,\psi]
 =[\bar\partial\varphi,\psi]+(-1)^q[\varphi,\bar\partial\psi].\label{dbarbracket01}
\end{align}
\end{theorem}
\begin{proof}
All identities may be checked in an affine coordinate chart. Write $\varphi\psi$ for the contraction with coefficients $\varphi^\beta_\gamma\wedge\psi^\gamma_\alpha$. This is only an abbreviation for the double-form multiplication and the contraction in~\eqref{eq:brackdef01}. Associativity of the exterior product and of these contractions gives
$(\varphi\psi)\chi=\varphi(\psi\chi)$. Our bracket is
$[\varphi,\psi]=(-1)^{qq'}\psi\varphi-\varphi\psi$.

Interchanging the two arguments proves~\eqref{bracket01com}. To verify Jacobi, one expands the three nested brackets. For example,
\[
 [\varphi,[\psi,\chi]]=
  (-1)^{q(q'+q'')+q'q''}\chi\psi\varphi
  -(-1)^{q(q'+q'')}\psi\chi\varphi
  -(-1)^{q'q''}\varphi\chi\psi+\varphi\psi\chi.
\]
After multiplication by $(-1)^{qq''}$ and cyclic summation, each of the six possible ordered products occurs twice with opposite coefficients. This proves~\eqref{bracket01Jacobi}.

The product rule~\eqref{dbarmult} gives
\[
 \bar\partial(\varphi\psi)
        =(\bar\partial\varphi)\psi+(-1)^q\varphi\bar\partial\psi.
\]
Substitution in the two terms of the bracket yields
\[
 \bar\partial[\varphi,\psi]
  =(-1)^{qq'}(\bar\partial\psi)\varphi
       +(-1)^{qq'+q'}\psi\bar\partial\varphi
     -(\bar\partial\varphi)\psi-(-1)^q\varphi\bar\partial\psi\,
   =[\bar\partial\varphi,\psi]+(-1)^q[\varphi,\bar\partial\psi].
\]
Thus~\eqref{dbarbracket01} holds.

For the primitive condition, write
\[
 [\varphi,\psi]^\beta
      =\varphi^\gamma\cdot\psi^\beta_\gamma
                        -\varphi^\beta_\gamma\cdot\psi^\gamma.
\]
The coefficients $\varphi^\beta_\gamma$ and $\psi^\beta_\gamma$ have left degree zero, so their right transfers vanish. Applying~\eqref{TRmult} gives the explicit identity
\[
 T_R[\varphi,\psi]^\beta
       =(T_R\varphi^\gamma)\cdot\psi^\beta_\gamma
            -(-1)^q\varphi^\beta_\gamma\cdot T_R\psi^\gamma.
\]
For an auxiliary form $\eta\in\mathscr A^{0,r}(TM)$ of positive right degree, use the following notation for the contractions in this calculation:
\[
 [\eta,\psi]^\beta=\eta^\gamma\cdot\psi^\beta_\gamma,
       \qquad [\psi,\eta]=-(-1)^{rq'}[\eta,\psi].
\]
The preceding identity becomes
\begin{equation}\label{TRbracket01}
 T_R[\varphi,\psi]=[T_R\varphi,\psi]+(-1)^q[\varphi,T_R\psi].
\end{equation}
In particular, the bracket of two primitive forms is primitive. Finally, $T_R\bar\partial=-\bar\partial T_R$ shows that $\bar\partial$ preserves primitive forms. This completes the proof.
\end{proof}

\begin{theorem}\label{thm:integrability}
A connection difference $\varphi\in P_R^{1,1}(M;TM)$ defines an affine structure if and only if
\begin{equation}\label{eqintegrability}
 \bar\partial\varphi-\tfrac12[\varphi,\varphi]=0.
\end{equation}
\end{theorem}
\begin{proof}
Write $\varphi^\alpha_\beta=\varphi^\alpha_{\beta\gamma}d\bar x^\gamma$. The identity $T_R\varphi=0$ says precisely that $\varphi^\alpha_{\beta\gamma}=\varphi^\alpha_{\gamma\beta}$. Thus $\nabla+\varphi$ is torsion-free. In the affine frame $e_\beta=\partial/\partial x^\beta$, we have
\[
 (\nabla+\varphi)_{e_\gamma}e_\beta
                 =\varphi^\alpha_{\beta\gamma}e_\alpha.
\]
Applying this connection twice and subtracting in the two derivative indices gives
\[
 (R^{\nabla+\varphi})^\alpha_\beta
   =\bar\partial\varphi^\alpha_\beta
        +\varphi^\alpha_\gamma\wedge\varphi^\gamma_\beta.
\]
Since both arguments have right degree one,~\eqref{eq:brackdef01} gives
$[\varphi,\varphi]^\alpha_\beta=-2\varphi^\alpha_\gamma\wedge\varphi^\gamma_\beta$. Hence the vanishing of the curvature is exactly~\eqref{eqintegrability}. Lemma~\ref{lem:affconn} then identifies this condition with the existence of local affine coordinates. The converse follows from the same curvature calculation.
\end{proof}

We now relate this intrinsic description to a differentiable family. Choose a smooth trivialization near a base point $t_0$, and identify its fibers with $M=M_{t_0}$. Let $y$ be affine coordinates for the central fiber, and let $x_i(y,t)$ be affine coordinates for the varying structure. Put
\begin{equation}\label{eqJacxy}
 J_i=\left(\frac{\partial x_i^\alpha}{\partial y^\beta}\right),
 \qquad
 \varphi^\beta(t)=\sum_\alpha(J_i^{-1})^\beta_\alpha\,
                     \bar\partial\partial x_i^\alpha(y,t).
\end{equation}
Since the transition functions between the $x_i$ are affine for fixed $t$, these expressions agree on overlaps. Under changes of the background affine coordinates, they transform tensorially. They define a global tensor
\begin{equation}\label{eq:defphi}
 \varphi(t)=\varphi^\beta(t)\frac{\partial}{\partial y^\beta}
          \in P_R^{1,1}(M;TM),\qquad\varphi(t_0)=0.
\end{equation}

\begin{proposition}\label{prop:condif}
After the above identification of fibers, the affine connection of $M_t$ satisfies
\begin{equation}\label{eq:condif}
 \nabla^{TM_t}=\nabla+\varphi(t).
\end{equation}
A smooth function $u$ is affine for this structure precisely when
\begin{equation}\label{af f in z}
 \bar\partial\partial u-\varphi(t)\mathbin{\lrcorner}du=0.
\end{equation}
With the \v{C}ech sign convention of Lemma~\ref{lem:KSdeRham},
\begin{equation}\label{eqKS=1stdefor}
 \mathsf{KS}(v)=\left[-\left.\frac{\partial\varphi}{\partial v}\right|_{t=t_0}\right],
 \qquad v\in T_{t_0}B.
\end{equation}
\end{proposition}
\begin{proof}
Write $e_\beta=\partial/\partial y^\beta$ and $\widetilde e_\alpha=\partial/\partial x_i^\alpha$. Since $x_i$ is an affine coordinate system for $M_t$, the fields $\widetilde e_\alpha$ are parallel for $\nabla^{TM_t}$. The relation between the two frames is $e_\beta=(J_i)^\alpha_\beta\widetilde e_\alpha$. Therefore
\[
 \nabla^{TM_t}_{e_\gamma}e_\beta
   =\frac{\partial (J_i)^\alpha_\beta}{\partial y^\gamma}
                                     \widetilde e_\alpha
   =(J_i^{-1})^\delta_\alpha
       \frac{\partial^2x_i^\alpha}{\partial y^\gamma\partial y^\beta}
                                     e_\delta.
\]
These are exactly the coefficients in~\eqref{eqJacxy}. Since the background $y$-frame is parallel for $\nabla$, this proves~\eqref{eq:condif}.

For a function $u=u(x_i(y,t))$, the chain rule gives
\[
 \frac{\partial^2u}{\partial y^\beta\partial y^\gamma}
   =\frac{\partial^2u}{\partial x_i^\alpha\partial x_i^\delta}
         (J_i)^\alpha_\beta(J_i)^\delta_\gamma
     +\frac{\partial u}{\partial x_i^\alpha}
         \frac{\partial^2x_i^\alpha}{\partial y^\beta\partial y^\gamma}.
\]
The last term is the coefficient of $\varphi(t)\mathbin{\lrcorner}du$. Hence
\[
 \bar\partial\partial u-\varphi(t)\mathbin{\lrcorner}du
  =\frac{\partial^2u}{\partial x_i^\alpha\partial x_i^\delta}
                     \partial x_i^\alpha\otimes\bar\partial x_i^\delta.
\]
Invertibility of $J_i$ shows that this vanishes precisely when the Hessian in the $x_i$-coordinates vanishes. Lemma~\ref{lem:af=ddbf} proves the assertion about affine functions.

At $t=t_0$, the coordinate functions $x_i(y,t_0)$ are affine in $y$, so $\bar\partial\partial x_i(y,t_0)=0$ and $J_i(t_0)$ is constant in $y$. Differentiating~\eqref{eqJacxy} in a base direction $v$ therefore gives
\[
 \left.\frac{\partial\varphi}{\partial v}\right|_{t_0}
  =(J_i(t_0)^{-1})^\beta_\alpha
       \bar\partial\partial\left.\frac{\partial x_i^\alpha}{\partial v}\right|_{t_0}
                  \frac{\partial}{\partial y^\beta}.
\]
The inverse matrix converts the frame $\partial/\partial x_i^\alpha$ into the $y$-frame. Thus this is the negative of the primitive representative in Lemma~\ref{lem:KSdeRham}. This proves~\eqref{eqKS=1stdefor} without requiring $J_i(t_0)=I$.
\end{proof}

\subsection{The Affine Differential Graded Lie Algebra}
\label{sec:DGLA}
The positive-degree primitive complex can be enlarged by the infinitesimal action of vector fields.
\begin{theorem}\label{thm:dgla}
Set $L^0=\Gamma(TM)$, $L^q=P_R^{1,q}(M;TM)$ for $1\le q\le n$, and
\[
 d|_{L^0}=\partial\bar\partial=:D_0,
 \qquad d|_{L^q}=\bar\partial\quad(q\ge1).
\]
Use \eqref{eq:brackdef01} in positive degrees and set
\begin{equation}\label{eq:defbra0q}
 [\xi,\zeta]=[\xi,\zeta]_{\mathrm{vf}},\qquad
 [\xi,\varphi]=-[\varphi,\xi]=\mathcal L_\xi\varphi.
\end{equation}
Then $(L,d,[-,-])$ is a differential graded Lie algebra.
\end{theorem}
\begin{proof}
We verify separately the identities involving vector fields. The positive-degree identities have already been proved in Theorem~\ref{lem:DGLA}.

First, $T_R$ commutes with pullback on tensor fields: its definition contracts one covariant factor against the identity tensor and transfers it to the second exterior factor. Differentiating this identity along the flow of $\xi$ gives
\[
 T_R\mathcal L_\xi\varphi=\mathcal L_\xi T_R\varphi.
\]
Thus $\mathcal L_\xi$ preserves primitive forms. Since Lie differentiation respects tensor products and contractions, it also satisfies
\[
 \mathcal L_\xi[\varphi,\psi]
       =[\mathcal L_\xi\varphi,\psi]+[\varphi,\mathcal L_\xi\psi].
\]
This is the Jacobi identity with one degree-zero argument. With two such arguments it is
$[\mathcal L_\xi,\mathcal L_\zeta]=\mathcal L_{[\xi,\zeta]_{\rm vf}}$; with three it is the Jacobi identity of vector fields.

We next verify the differential identity in degree zero. For any connection, its Lie derivative is given by
\[
 (\mathcal L_\xi\nabla)(X,Y)
   =[\xi,\nabla_XY]-\nabla_{[\xi,X]}Y-\nabla_X[\xi,Y].
\]
In an affine coordinate frame $X=\partial/\partial x^i$, $Y=\partial/\partial x^j$, the first two terms vanish and the last is
$\partial_i\partial_j\xi^\alpha\,\partial/\partial x^\alpha$. Hence
\begin{equation}\label{eq:Lie-connection-hessian}
 \mathcal L_\xi\nabla=\partial\bar\partial\xi.
\end{equation}
The commutator identity for Lie derivatives, applied to the connection, yields
\[
 (\partial\bar\partial)[\xi,\zeta]_{\rm vf}
   =\mathcal L_\xi(\partial\bar\partial\zeta)
           -\mathcal L_\zeta(\partial\bar\partial\xi)
   =[\xi,d\zeta]+[d\xi,\zeta].
\]
It can also be obtained directly by differentiating the coordinate formula
$[\xi,\zeta]^\alpha=\xi^i\partial_i\zeta^\alpha-\zeta^i\partial_i\xi^\alpha$ twice.

Finally let $\varphi\in P_R^{1,q}(M;TM)$ with $q\ge1$. Write its coefficients as right exterior forms $\varphi^\beta_\alpha$, and put $J^\beta_\alpha=\partial\xi^\beta/\partial x^\alpha$. The ordinary tensor Lie derivative has coefficients
\[
 (\mathcal L_\xi\varphi)^\beta_\alpha
   =\mathcal L_\xi^{\rm form}(\varphi^\beta_\alpha)
       -J^\beta_\gamma\varphi^\gamma_\alpha
       +\varphi^\beta_\gamma J^\gamma_\alpha.
\]
Here $\mathcal L_\xi^{\rm form}$ differentiates the scalar right exterior form, including its $q$ covariant indices. The last two terms are $[J,\varphi]$ with the contraction formula~\eqref{eq:brackdef01}. The ordinary exterior identity
$\bar\partial\mathcal L_\xi^{\rm form}=\mathcal L_\xi^{\rm form}\bar\partial$, together with~\eqref{dbarbracket01}, now gives
\[
 \bar\partial\mathcal L_\xi\varphi
       -\mathcal L_\xi\bar\partial\varphi
   =\bar\partial[J,\varphi]-[J,\bar\partial\varphi]
   =[\bar\partial J,\varphi]
    =[\partial\bar\partial\xi,\varphi].
\]
Thus
$d[\xi,\varphi]=[d\xi,\varphi]+[\xi,d\varphi]$. Skew symmetry gives the reversed order as well. Lastly $d^2=0$ follows from $\bar\partial^2=0$ and $\bar\partial\partial\bar\partial=0$. This verifies every DGLA identity.
\end{proof}

We call $L$ the \emph{affine DGLA}. With our sign convention, its Maurer--Cartan set is
\begin{equation}\label{eq:MCeq}
 \operatorname{MC}(L)=\{\varphi\in L^1:d\varphi-\tfrac12[\varphi,\varphi]=0\}.
\end{equation}
With $\alpha=-\varphi$, equation~\eqref{eq:MCeq} takes the standard form $d\alpha+\tfrac12[\alpha,\alpha]=0$. For $\varphi\in\operatorname{MC}(L)$, the twisted differential
\begin{equation}\label{eq:deftwisedd}
 d^\varphi=d-[\varphi,-]
\end{equation}
satisfies $(d^\varphi)^2=0$. Indeed,
$(d^\varphi)^2=-[d\varphi-\tfrac12[\varphi,\varphi],-]$.

\begin{remark}\label{rem:dgla-models}
All subsequent constructions and proofs use this primitive DGLA and its explicit operators. Comparisons with other DGLA descriptions of affine deformation theory will be considered separately.
\end{remark}

\subsection{Diffeomorphisms and Gauge Transformations}
Theorem~\ref{thm:integrability} identifies affine structures on $M$ with $\operatorname{MC}(L)$. For a diffeomorphism $f$, define
\begin{equation}\label{eq:geometric-gauge}
 f*\varphi=f^*(\nabla+\varphi)-\nabla.
\end{equation}
This is an affine action on connection differences; the pullback reverses the order of composition. It preserves the Maurer--Cartan equation. The deformation and moduli spaces are the sets of equivalence classes
\[
 \mathfrak D(M)=\operatorname{MC}(L)/\mathsf{Diff}_0(M),
 \qquad \mathscr M(M)=\operatorname{MC}(L)/\mathsf{Diff}(M).
\]
No smooth structure on these quotients is assumed here.

\begin{proposition}\label{prop:gauge}
In background affine coordinates, let $f^\alpha=y^\alpha\circ f$ and $J=(\partial f^\mu/\partial y^\nu)$. Then $\psi=f*\varphi$ has coefficients
\begin{equation}\label{eq:defpsicoeff''}
 \psi^\alpha_{\beta\gamma}(y)
 =(J^{-1})^\alpha_\mu\left(
 \varphi^\mu_{\nu\sigma}(f(y))
 \frac{\partial f^\nu}{\partial y^\beta}
 \frac{\partial f^\sigma}{\partial y^\gamma}
 +\frac{\partial^2f^\mu}{\partial y^\beta\partial y^\gamma}\right).
\end{equation}
\end{proposition}
\begin{proof}
Let $e_\beta=\partial/\partial y^\beta$ on the source chart, and use the background affine frame on a target chart containing its image. By definition,
\[
 (f^*(\nabla+\varphi))_{e_\beta}e_\gamma
   =df^{-1}\bigl((\nabla+\varphi)_{df(e_\beta)}df(e_\gamma)\bigr).
\]
Here $df(e_\gamma)=J^\sigma_\gamma\partial/\partial y^\sigma$ along $f$. Differentiating this frame coefficient and then applying the connection gives, along $f$,
\[
 (\nabla+\varphi)_{df(e_\beta)}df(e_\gamma)
  =\left(\frac{\partial^2f^\mu}{\partial y^\beta\partial y^\gamma}
       +\varphi^\mu_{\nu\sigma}(f(y))J^\nu_\beta J^\sigma_\gamma\right)
          \frac{\partial}{\partial y^\mu}.
\]
Multiplication by $J^{-1}$ proves~\eqref{eq:defpsicoeff''}, since the background connection has zero coefficients in the source frame. The resulting lower indices are symmetric, so the difference is a primitive $(1,1)$-form. If $\nabla+\varphi$ is flat, its pulled-back parallel frames are parallel for the pulled-back connection; hence that connection is flat as well. Thus the formula preserves affine structures.
\end{proof}

\begin{proposition}\label{thm:gaugeaction}
Let $M$ be closed and let $F_t$ be the flow of a smooth vector field $\xi$. Then
\begin{equation}\label{eq:gaugeaction}
 F_t*\varphi=\varphi+\int_0^t F_s^*(D_0\xi+\mathcal L_\xi\varphi)\,ds.
\end{equation}
In particular, the infinitesimal action at $\varphi$ is
\begin{equation}\label{eq:twisedd0}
 \left.\frac{d}{dt}\right|_{t=0}F_t*\varphi
 =D_0\xi+\mathcal L_\xi\varphi=d^\varphi\xi.
\end{equation}
\end{proposition}
\begin{proof}
Since $M$ is closed, the smooth vector field $\xi$ has a flow $F_t$ for every real $t$. Put
\[
 \nabla^{(t)}=F_t^*(\nabla+\varphi),\qquad
       \varphi_t=\nabla^{(t)}-\nabla=F_t*\varphi.
\]
The difference of connections is a tensor, and the symmetry of its lower indices shows $\varphi_t\in P_R^{1,1}(M;TM)$.

We first compute the derivative at $t=0$ directly. In background affine coordinates,
\[
 F_t^\alpha(y)=y^\alpha+t\xi^\alpha(y)+O(t^2),\qquad
 (DF_t)^{-1}=I-t\partial\xi+O(t^2).
\]
Differentiating the pullback formula~\eqref{eq:defpsicoeff''} at zero gives
\[
 \left.\frac{d}{dt}\right|_0(\varphi_t)^\alpha_{\beta\gamma}
   =\partial_\beta\partial_\gamma\xi^\alpha
       +\xi^\nu\partial_\nu\varphi^\alpha_{\beta\gamma}
       -\partial_\mu\xi^\alpha\,\varphi^\mu_{\beta\gamma}
     +\varphi^\alpha_{\nu\gamma}\partial_\beta\xi^\nu
       +\varphi^\alpha_{\beta\nu}\partial_\gamma\xi^\nu.
\]
The first term is the coefficient of $\partial\bar\partial\xi$; the remaining four terms are precisely the tensor Lie derivative $\mathcal L_\xi\varphi$. Thus
\[
 \left.\frac{d}{dt}\right|_0\varphi_t
               =\partial\bar\partial\xi+\mathcal L_\xi\varphi.
\]

For a general value of $t$, the flow identity $F_{t+h}=F_h\circ F_t$ implies
\[
 \nabla^{(t+h)}-\nabla^{(t)}
   =F_t^*\bigl(F_h^*(\nabla+\varphi)-(\nabla+\varphi)\bigr).
\]
The expression in parentheses is a tensor. Dividing by $h$ and passing to the limit therefore gives
\[
 \frac{d}{dt}\varphi_t
       =F_t^*(\partial\bar\partial\xi+\mathcal L_\xi\varphi).
\]
Since $\varphi_0=\varphi$, integration from $0$ to $t$ proves~\eqref{eq:gaugeaction}. In particular,
\[
 \left.\frac{d}{dt}\right|_0\varphi_t
      =\partial\bar\partial\xi+\mathcal L_\xi\varphi
      =d\xi-[\varphi,\xi]=d^\varphi\xi,
\]
which is~\eqref{eq:twisedd0}. This derivation uses the actual smooth flow and does not require convergence of its Taylor series in $t$.
\end{proof}

\begin{remark}
Formally, \eqref{eq:gaugeaction} is written as
\[
 e^\xi*\varphi=\varphi+
 \frac{e^{\mathcal L_\xi}-1}{\mathcal L_\xi}(D_0\xi+\mathcal L_\xi\varphi).
\]
The quotient denotes its power series, with no division by an operator required. For example, after tensoring with the maximal ideal of a local Artinian real algebra, the series and the Baker--Campbell--Hausdorff formula terminate and define the formal gauge group. The smooth geometric argument uses actual diffeomorphisms and the integral identity \eqref{eq:gaugeaction}; convergence of an infinite Lie series is not assumed.
\end{remark}

\subsection{Infinitesimal Deformations and Obstructions}
For a smooth curve $\varphi(t)$ in $\operatorname{MC}(L)$ with $\varphi(0)=\varphi$, differentiating the Maurer--Cartan equation gives $d^\varphi\dot\varphi(0)=0$. Conversely, this is exactly the equation for a first-order deformation modulo $t^2$. By \eqref{eq:twisedd0}, the first-order classes modulo infinitesimal diffeomorphisms form
\begin{equation}\label{eq:first-order-classes}
 H^1(L,d^\varphi)=\frac{\ker(d^\varphi:L^1\to L^2)}{d^\varphi L^0}.
\end{equation}
This is a first-order deformation space; it need not be the space of velocities of actual curves, nor the ordinary tangent space of a smooth quotient. At $\varphi=0$ it equals $\mathfrak P_R^{1,1}(M;TM)$. With the sign convention \eqref{eqKS=1stdefor}, the KS class of a family through zero is $[-\varphi_1]$ when $\varphi(t)=t\varphi_1+O(t^2)$.

Consider a formal series $\varphi(t)=\sum_{j\ge1}\varphi_jt^j$. For a smooth family this means its formal Taylor series, without any assertion of convergence. The formal Maurer--Cartan equation is equivalent to
\begin{equation}\label{eq:recursivesystem}
 \bar\partial\varphi_1=0,\qquad
 \bar\partial\varphi_k=\tfrac12\sum_{i+j=k}[\varphi_i,\varphi_j],\quad k\ge2.
\end{equation}
For a closed primitive tensor $\eta$, the tensor $[\eta,\eta]$ is closed and primitive by \eqref{dbarbracket01} and \eqref{TRbracket01}. The cohomology class of $\tfrac12[\eta,\eta]$ in $\mathfrak P_R^{1,2}(M;TM)$ is the obstruction to solving the second equation with $\varphi_1=\eta$.

\begin{proposition}\label{prop:KNS}
Let $M$ be a closed affine manifold. If $\mathfrak P_R^{1,2}(M;TM)=0$, every closed tensor $\eta\in P_R^{1,1}(M;TM)$ extends to a formal solution of \eqref{eq:recursivesystem} with $\varphi_1=\eta$.
\end{proposition}
\begin{proof}
Set $\varphi_1=\eta$. Suppose that $\varphi_1,\ldots,\varphi_{k-1}$ are primitive and satisfy the equations of orders less than $k$. Put
\[
 b_k=\frac12\sum_{i+j=k}[\varphi_i,\varphi_j],
\]
where the indices are positive. By~\eqref{TRbracket01}, $T_Rb_k=0$. Since every $\varphi_i$ has right degree one,~\eqref{dbarbracket01} and graded skew symmetry give
\[
 \bar\partial b_k
  =\frac12\sum_{i+j=k}
       \bigl([\bar\partial\varphi_i,\varphi_j]
                         -[\varphi_i,\bar\partial\varphi_j]\bigr)
  =\sum_{i+j=k}[\bar\partial\varphi_i,\varphi_j]
   =\frac12\sum_{a+b+j=k}[[\varphi_a,\varphi_b],\varphi_j].
\]
The last sum is invariant under cyclic relabeling of $a,b,j$. For three elements of degree one, the Jacobi identity reads
\[
 [[\varphi_a,\varphi_b],\varphi_j]
  +[[\varphi_b,\varphi_j],\varphi_a]
  +[[\varphi_j,\varphi_a],\varphi_b]=0.
\]
Thus the entire sum is zero. Since $\mathfrak P_R^{1,2}(M;TM)=0$, the closed primitive form $b_k$ is $\bar\partial$-exact in the primitive complex. Choose $\varphi_k\in P_R^{1,1}(M;TM)$ with $\bar\partial\varphi_k=b_k$. This completes the induction. It constructs formal coefficients, without asserting convergence of the resulting series.
\end{proof}
This argument gives formal solutions. Section~\ref{sec:unobstructed} constructs normalized convergent solutions by elliptic methods; convergence is not asserted for arbitrary choices of the formal coefficients.

\section{Elliptic Complex and Hodge Decomposition}
\label{sec:elliptic}
Let $M$ be a closed affine manifold and let $F$ be a flat vector bundle. The right primitive sheaves of Section~\ref{sec:primitivedec} are the sheaves of smooth sections of the bundles $P_R^{1,q}\otimes F$. We put
\[
 E_0=F,\qquad E_q=P_R^{1,q}\otimes F\quad(1\le q\le n).
\]
Throughout the analytic arguments, $D_0$ is an abbreviation for the primitive differential $\partial\bar\partial$. When degree indices are useful we also write $d_0=D_0$ and $d_q=\bar\partial$ for $q\ge1$. These notations refer to the same primitive complex. Bundles and operators beyond its endpoints are zero.

\subsection{Ellipticity and Formal Adjoint Operators}
\begin{theorem}\label{thm:ec}
The complex of global primitive forms
\begin{equation}\label{eq:ec0}
 0\longrightarrow A^0(M;F)\xrightarrow{\partial\bar\partial}
 P_R^{1,1}(M;F)\xrightarrow{\bar\partial}\cdots
 \xrightarrow{\bar\partial}P_R^{1,n}(M;F)\longrightarrow0
\end{equation}
is elliptic.
\end{theorem}
\begin{proof}
We first compute the principal symbols and then verify exactness using the transfer operators. Let $f$ be a smooth scalar function and write $m_f$ for multiplication by $f$. For a form $\omega$ and a section $s$ of $F$, the product rule gives
\[
 [\bar\partial,m_f]\omega=\bar\partial f\cdot\omega,\qquad
 [\partial\bar\partial,m_f]s=(\partial\bar\partial f)s
       +\partial f\cdot\bar\partial s+\partial s\cdot\bar\partial f.
\]
Taking the commutator with $m_f$ once more, we obtain
\[
 [[\partial\bar\partial,m_f],m_f]s
       =2\partial f\cdot\bar\partial f\,s.
\]
Here the brackets are ordinary operator commutators with multiplication. At a point $x$, put $\lambda=\partial f|_x$ and $\bar\lambda=\bar\partial f|_x$, where the bar distinguishes the second exterior factor. With the convention that a derivative has symbol $\sqrt{-1}\lambda$, the symbols are
\begin{equation}\label{eq:primitive-symbols}
 \sigma_2(\partial\bar\partial)(x,\lambda)s
       =-\lambda\cdot\bar\lambda\,s,\qquad
 \sigma_1(\bar\partial)(x,\lambda)\omega
       =\sqrt{-1}\bar\lambda\cdot\omega.
\end{equation}
The factor $2$ in the iterated commutator cancels the factorial $2!$ in the symbol formula.

Fix $\lambda\ne0$. The identities
\[
 T_R\lambda=\bar\lambda,\qquad T_R\bar\lambda=0,
 \qquad \bar\lambda\cdot\bar\lambda=0
\]
and the transfer rule~\eqref{TRmult} show that the first symbol has primitive image and that multiplication by $\bar\lambda$ preserves right primitivity. Their successive compositions vanish. The first symbol is injective because $\lambda\cdot\bar\lambda$ is nonzero.

Choose $v\in T_xM$ with $\lambda(v)=1$, and let $\bar\iota_v$ denote contraction in the second exterior factor. For every double form $\omega$,
\begin{equation}\label{eq:symbol-contraction}
 \bar\iota_v(\bar\lambda\cdot\omega)
       +\bar\lambda\cdot\bar\iota_v\omega=\omega.
\end{equation}
This follows by applying the ordinary contraction rule in that factor; it is also valid with coefficients in $F_x$.

Let $\omega\in(P_R^{1,1})_x\otimes F_x$ satisfy $\bar\lambda\cdot\omega=0$. By~\eqref{eq:symbol-contraction},
$\omega=\bar\lambda\cdot\beta$, where $\beta=\bar\iota_v\omega$ has bidegree $(1,0)$. Since $T_R\omega=0$, the transfer rule gives $\bar\lambda\cdot T_R\beta=0$. Thus $T_R\beta=\bar\lambda s$ for some $s\in F_x$. The map $T_R:A_x^{1,0}\to A_x^{0,1}$ simply transfers the covector to the second factor, so $\beta=\lambda s$. Consequently
\[
 \omega=\lambda\cdot\bar\lambda\,s
       =\sigma_2(\partial\bar\partial)(x,\lambda)(-s).
\]
This proves exactness at the first primitive term.

Now let $2\le q\le n$ and suppose that
$\omega\in(P_R^{1,q})_x\otimes F_x$ satisfies $\bar\lambda\cdot\omega=0$. Again set $\beta=\bar\iota_v\omega$, so that
\[
 \omega=\bar\lambda\cdot\beta,\qquad
       \bar\lambda\cdot T_R\beta=0.
\]
Put $\gamma=\bar\iota_vT_R\beta\in A_x^{0,q-1}\otimes F_x$. Formula~\eqref{eq:symbol-contraction} gives $T_R\beta=\bar\lambda\cdot\gamma$. Every form of left degree zero is right primitive, and~\eqref{[TLTR]} therefore yields $T_RT_L\gamma=(q-1)\gamma$. Set $\theta=\frac{1}{q-1}T_L\gamma$ and $\beta'=\beta+\bar\lambda\cdot\theta$. Then
\[
 T_R\beta'=T_R\beta-\bar\lambda\cdot T_R\theta=0,
       \qquad \bar\lambda\cdot\beta'=\omega.
\]
Hence $\omega$ is in the image of the preceding symbol restricted to primitive forms. This argument includes $q=n$, where the outgoing symbol is zero. We have proved exactness at every term of the symbol sequence, and therefore~\eqref{eq:ec0} is elliptic.
\end{proof}

Choose smooth positive inner products on the bundles $E_q$ and a smooth positive density $dV$ on $M$. In particular, no orientability assumption is required. The inner products $(u,v)=\int_M\langle u,v\rangle\,dV$ define formal adjoints
\[
 (\partial\bar\partial)^*:P_R^{1,1}(M;F)\to A^0(M;F),\qquad
 \bar\partial^*:P_R^{1,q+1}(M;F)\to P_R^{1,q}(M;F).
\]
For example, $(\partial\bar\partial s,u)=(s,(\partial\bar\partial)^*u)$ and $(\bar\partial u,v)=(u,\bar\partial^*v)$. The adjoints are taken between the primitive bundles. They need not be the unrestricted double-form adjoints without projection to the primitive subbundles.

The differential $\partial\bar\partial$ and its adjoint have order two, whereas the nonzero differentials $\bar\partial$ and their adjoints have order one. Taking formal adjoints of the complex identities gives
\[
 (\bar\partial^*)^2=0,\qquad
 (\partial\bar\partial)^*\bar\partial^*=0.
\]
For instance, pairing the second expression with a smooth section $s$ gives $(\bar\partial\partial\bar\partial s,u)=0$. All operator identities below are first understood on smooth sections; their Sobolev extensions follow by continuity.

\subsection{Hodge Decomposition}
Define
\begin{equation}\label{eq:laplacians}
 \Delta_0=(\partial\bar\partial)^*\partial\bar\partial,\qquad
 \Delta_1=(\bar\partial^*\bar\partial)^2+(\partial\bar\partial)(\partial\bar\partial)^*,\qquad
 \Delta_q=\bar\partial^*\bar\partial+\bar\partial\bar\partial^*\quad(q\ge2).
\end{equation}
The source and target of each occurrence of $\bar\partial$ are determined by the degree. The square in $\Delta_1$ makes its two summands have the same order.

\begin{lemma}
The operators $\Delta_0,\Delta_1$ have nonnegative self-adjoint elliptic realizations of order four, and $\Delta_q$, $q\ge2$, have nonnegative self-adjoint elliptic realizations of order two.
\end{lemma}
\begin{proof}
The definitions and integration by parts give
\[
 (\Delta_0s,s)=\|\partial\bar\partial s\|_0^2,\quad
 (\Delta_1u,u)=\|\bar\partial^*\bar\partial u\|_0^2+\|(\partial\bar\partial)^*u\|_0^2,\quad
 (\Delta_qu,u)=\|\bar\partial u\|_0^2+\|\bar\partial^*u\|_0^2\quad(q\ge2).
\]
Thus all the operators are formally self-adjoint and nonnegative.

To prove ellipticity in degree one, let $a=\sigma_2(\partial\bar\partial)(x,\lambda)$ and $b=\sigma_1(\bar\partial)(x,\lambda)$, with $\lambda\ne0$. The principal symbol of $\Delta_1$ is $(b^*b)^2+aa^*$, and
\[
 \langle((b^*b)^2+aa^*)u,u\rangle
            =\|b^*bu\|^2+\|a^*u\|^2.
\]
If this vanishes, $b^*bu=0$ implies $bu=0$. By Theorem~\ref{thm:ec}, $u=as$ for some $s$. Since $a^*u=0$, we obtain $\|u\|^2=\langle as,u\rangle=0$. Hence the symbol is invertible. In degree zero the symbol is $a^*a$, which is invertible because $a$ is injective. In each higher degree the same argument uses the two adjacent symbols and their exactness. The self-adjoint realizations on the closed manifold have domains $H^4(E_q)$ for $q=0,1$ and $H^2(E_q)$ for $q\ge2$, by elliptic regularity.
\end{proof}

\begin{theorem}\label{thm:Hodgetheory}
Let $\mathscr H^q=\ker\Delta_q$. These spaces are finite dimensional, consist of smooth sections, and satisfy
\begin{equation}\label{eq:kerde}
 \mathscr H^0=\ker\partial\bar\partial,\qquad
 \mathscr H^1=\ker\bar\partial\cap\ker(\partial\bar\partial)^*,\qquad
 \mathscr H^q=\ker\bar\partial\cap\ker\bar\partial^*\quad(q\ge2).
\end{equation}
Equivalently, $\mathscr H^q=\ker d_q\cap\ker d_{q-1}^*$, where $d_{-1}=0$. There is an $L^2$-orthogonal decomposition of smooth sections
\begin{equation}\label{eq:hodged}
 \mathscr C^\infty(M,E_q)=\mathscr H^q\oplus\operatorname{im}d_{q-1}
                                      \oplus\operatorname{im}d_q^*.
\end{equation}
If $\mathbb H_q$ is the harmonic projection and $G_q$ the Green operator, then
\begin{equation}\label{eq:Hodgedecmap}
 I-\mathbb H_q=\Delta_qG_q=G_q\Delta_q,
 \qquad G_q\mathbb H_q=\mathbb H_qG_q=0.
\end{equation}
\end{theorem}
\begin{proof}
The elliptic operators just constructed have smooth finite dimensional kernels. Their ranges on smooth sections are exactly the smooth sections orthogonal to their kernels. This is the usual elliptic alternative on a closed manifold; see~\cite{Wells}. The energy identities prove~\eqref{eq:kerde}. In degree one it is useful to spell out that $\bar\partial^*\bar\partial u=0$ implies
\[
 0=(\bar\partial^*\bar\partial u,u)=\|\bar\partial u\|_0^2.
\]

Let $u$ be a smooth section orthogonal to $\mathscr H^q$, and solve $\Delta_qv=u$ with $v\perp\mathscr H^q$. In degree one,
\[
 u=(\partial\bar\partial)(\partial\bar\partial)^*v
           +\bar\partial^*(\bar\partial\bar\partial^*\bar\partial v).
\]
The first term is in $\operatorname{im}\partial\bar\partial$ and the second in $\operatorname{im}\bar\partial^*$. In higher degrees the corresponding expression is $u=\bar\partial\bar\partial^*v+\bar\partial^*\bar\partial v$. In degree zero it is $u=(\partial\bar\partial)^*(\partial\bar\partial v)$. These expressions prove that every section has the asserted decomposition.

The summands are orthogonal. For example, in degree one and in higher degrees, respectively,
\[
 (\partial\bar\partial s,\bar\partial^*w)=(\bar\partial\partial\bar\partial s,w)=0,\qquad
 (\bar\partial v,\bar\partial^*w)=(\bar\partial^2v,w)=0.
\]
Orthogonality to harmonic sections follows from~\eqref{eq:kerde}. Thus the decomposition is unique. Defining $G_q$ to be zero on $\mathscr H^q$ and the inverse of $\Delta_q$ on its orthogonal complement gives~\eqref{eq:Hodgedecmap}.
\end{proof}

\begin{proposition}\label{prop:green-identities}
The differential and Green operators satisfy
\begin{align}
 d_q\mathbb H_q=\mathbb H_{q+1}d_q&=0,\label{eq:harmonic-differential}\\
 (\partial\bar\partial)G_0=G_1(\partial\bar\partial),\qquad
 G_0(\partial\bar\partial)^*&=(\partial\bar\partial)^*G_1,
                                          \label{eq:green-zero}\\
 \bar\partial\bar\partial^*\bar\partial G_1&=G_2\bar\partial,
                                          \label{eq:green-one}\\
 G_1\bar\partial^*\bar\partial\bar\partial^*&=\bar\partial^*G_2,
                                          \label{eq:green-one-adjoint}\\
 \bar\partial G_q&=G_{q+1}\bar\partial\quad(q\ge2).
                                          \label{eq:green-higher}
\end{align}
The corresponding adjoint identities also hold.
\end{proposition}
\begin{proof}
Harmonic sections are closed, so $d_q\mathbb H_q=0$. If $h\in\mathscr H^{q+1}$, then $(d_qu,h)=(u,d_q^*h)=0$, proving $\mathbb H_{q+1}d_q=0$. Taking adjoints gives the analogous identities for $d_q^*$.

The relation $\bar\partial\partial\bar\partial=0$ gives
\[
 \Delta_1\partial\bar\partial
   =(\partial\bar\partial)(\partial\bar\partial)^*\partial\bar\partial
   =(\partial\bar\partial)\Delta_0.
\]
Multiplying on the right by $G_0$ and then on the left by $G_1$, we obtain
\[
 (I-\mathbb H_1)(\partial\bar\partial)G_0
       =G_1(\partial\bar\partial)(I-\mathbb H_0).
\]
Both harmonic terms vanish, so this proves the first identity in~\eqref{eq:green-zero}. Its adjoint is the second one.

At degree one the fourth-order Laplacian requires a different commutation identity. Expanding its definition gives
\[
 \bar\partial\Delta_1=\bar\partial\bar\partial^*\bar\partial\bar\partial^*\bar\partial
   =(\bar\partial^*\bar\partial+\bar\partial\bar\partial^*)\bar\partial\bar\partial^*\bar\partial
   =\Delta_2\bar\partial\bar\partial^*\bar\partial.
\]
The extra term vanishes because $\bar\partial^2=0$. Multiplication on the right by $G_1$ yields
\[
 \bar\partial(I-\mathbb H_1)
       =\Delta_2\bar\partial\bar\partial^*\bar\partial G_1.
\]
Since $\bar\partial\mathbb H_1=0$, multiplication on the left by $G_2$ now gives
\[
 G_2\bar\partial
       =(I-\mathbb H_2)\bar\partial\bar\partial^*\bar\partial G_1
       =\bar\partial\bar\partial^*\bar\partial G_1.
\]
This proves~\eqref{eq:green-one}; taking adjoints proves~\eqref{eq:green-one-adjoint}.

For $q\ge2$, expanding the two second-order Laplacians gives
$\bar\partial\Delta_q=\Delta_{q+1}\bar\partial$. Multiplication by $G_q$ and $G_{q+1}$, followed by the same cancellation of harmonic terms, gives~\eqref{eq:green-higher}. All adjoint identities follow by pairing smooth sections and using self-adjointness of the Green operators.
\end{proof}

In degree one, the Hodge formula and~\eqref{eq:green-one} give
\begin{equation}\label{eq:degree-one-decomposition}
 u=\mathbb H_1u+(\partial\bar\partial)G_0(\partial\bar\partial)^*u
                         +\bar\partial^*G_2\bar\partial u.
\end{equation}
Indeed, the second term comes from
$(\partial\bar\partial)(\partial\bar\partial)^*G_1u$ using~\eqref{eq:green-zero}, while
$(\bar\partial^*\bar\partial)^2G_1u=\bar\partial^*G_2\bar\partial u$ by~\eqref{eq:green-one}. In degrees $q\ge3$ the corresponding formula is
\[
 u=\mathbb H_qu+\bar\partial G_{q-1}\bar\partial^*u
                         +\bar\partial^*G_{q+1}\bar\partial u
       \quad(q\ge3),
\]
and in degree two one may use directly
$u=\mathbb H_2u+\bar\partial\bar\partial^*G_2u+\bar\partial^*\bar\partial G_2u$.

If $u$ is closed, its component in the image of the outgoing adjoint is zero: that component is orthogonal to the other two summands, and its pairing with $u$ vanishes by closedness. Thus every primitive cohomology class has a harmonic representative. A harmonic representative which is exact is orthogonal to itself and is zero. We have therefore proved
\[
 \mathfrak P_R^{1,q}(M;F)\cong\mathscr H^q(F),\qquad q\ge1.
\]
For $F=TM$, $\mathscr H^0=\ker\partial\bar\partial$ is the space of global affine vector fields, so it too is finite dimensional.

\subsection{Sobolev Estimates}
Let $\|\cdot\|_s$ denote a Sobolev $H^s$ norm defined using fixed smooth metrics, a finite atlas, and a partition of unity. Different such choices give equivalent norms on $M$. Elliptic estimates and the bounded inverse on the harmonic orthogonal complement give, for every fixed Sobolev index $s$,
\begin{equation}\label{eq:green-estimates}
 \|G_qu\|_{s+4}\le C_s\|u\|_s\quad(q=0,1),\qquad
 \|G_qu\|_{s+2}\le C_s\|u\|_s\quad(q\ge2).
\end{equation}
The usual estimate first contains a lower-order norm of $G_qu$. On the orthogonal complement of the kernel this is controlled by the inverse estimate; the harmonic component is annihilated by $G_q$. This gives the stated bounds, and duality extends them to negative indices when needed.

In particular, applying~\eqref{eq:green-estimates} to the order-two operator $(\partial\bar\partial)^*$ gives a bounded operator
\begin{equation}\label{eq:Q-estimate}
 Q:=G_0(\partial\bar\partial)^*=(\partial\bar\partial)^*G_1:
                H^s(E_1)\longrightarrow H^{s+2}(E_0).
\end{equation}
Similarly $\bar\partial^*G_q:H^s(E_q)\to H^{s+1}(E_{q-1})$ is bounded for $q\ge2$.

For positive degrees $q,q'$ with $q+q'\le n$, the bracket is the sum of the coefficient products displayed in~\eqref{eq:brackdef01}. The Sobolev multiplication estimate for $s>n/2$ therefore gives
\begin{equation}\label{eq:bracket-estimate}
 \|[u,v]\|_s\le C_s\|u\|_s\|v\|_s,\qquad
 \|\bar\partial^*G_{q+q'}[u,v]\|_{s+1}
                 \le C_s\|u\|_s\|v\|_s.
\end{equation}
This can be checked in a local parallel frame, where each coefficient is a finite sum of products, and then summed over the fixed cover. The second inequality follows from the first and the gain of one derivative just proved.

Fix henceforth an integer $k>n/2+2$. After increasing a single constant $C_3\ge1$ to cover the finitely many positive degrees used below, we have
\begin{equation}\label{eq:d*Gest1}
 \|\bar\partial^*G_{q+q'}[u,v]\|_k
                  \le C_3\|u\|_k\|v\|_k.
\end{equation}
The degree-zero bracket is a Lie derivative and is not part of this algebraic estimate. Its geometric action is estimated directly in Section~\ref{sec:complete}.

\section{The Kuranishi-type Equation and Unobstructedness}
\label{sec:unobstructed}
In this section, $M$ is a closed affine manifold, $F=TM$, and $k>n/2+2$ is the integer fixed in Section~\ref{sec:elliptic}. We first solve an auxiliary equation in the space of primitive $(1,1)$-forms. We then use the harmonic projection in degree two to determine which solutions define affine structures. The argument follows the Kodaira--Spencer--Kuranishi method; see~\cite{MK,LiuZ}.

\subsection{The Auxiliary Equation}
\begin{lemma}\label{lem:MC-Ku}
If $\varphi$ is a smooth solution of the Maurer--Cartan equation, then
\begin{equation}\label{eq:Kuranishi}
 \varphi=\eta+\tfrac12\bar\partial^*G_2[\varphi,\varphi],
 \qquad
 \eta=\mathbb H_1\varphi+(\partial\bar\partial)G_0(\partial\bar\partial)^*\varphi.
\end{equation}
The initial tensor $\eta$ is $\bar\partial$-closed. If $(\partial\bar\partial)^*\varphi=0$, then $\eta=\mathbb H_1\varphi$ is harmonic.
\end{lemma}
\begin{proof}
The degree-one Hodge identity~\eqref{eq:degree-one-decomposition} reads
\[
 \varphi=\mathbb H_1\varphi
    +(\partial\bar\partial)G_0(\partial\bar\partial)^*\varphi
    +\bar\partial^*G_2\bar\partial\varphi.
\]
Substituting $\bar\partial\varphi=\frac12[\varphi,\varphi]$ proves~\eqref{eq:Kuranishi}. Both terms defining $\eta$ are primitive. Moreover,
\[
 \bar\partial\eta
  =\bar\partial\mathbb H_1\varphi
       +\bar\partial\partial\bar\partial G_0(\partial\bar\partial)^*\varphi=0.
\]
The first summand is zero because harmonic forms are closed; the second is zero by the primitive-complex identity. If $(\partial\bar\partial)^*\varphi=0$, the second term of $\eta$ itself vanishes, which proves the last assertion.
\end{proof}
The formula remains valid for Sobolev tensors satisfying the Maurer--Cartan equation in distributions, by the bounded extensions of the operators established in Section~\ref{sec:elliptic}.

Define
\begin{equation}\label{eq:K}
 K(u)=\tfrac12\bar\partial^*G_2[u,u],\qquad u\in H^k(E_1).
\end{equation}
Since $[u,u]$ is primitive and the adjoint takes values in the primitive bundle, $K$ maps $H^k(E_1)$ to itself. In fact it gains one derivative. The auxiliary equation $u=\eta+K(u)$ is meaningful for every sufficiently small $\eta\in H^k(E_1)$, without any initial closedness or harmonicity assumption.

\begin{theorem}\label{thm:sloveKeq}
Put $r=(2C_3)^{-1}$. If $\|\eta\|_k\le r/2$, then $u=\eta+K(u)$ has a unique solution in $\{u:\|u\|_k\le r\}$. The solution depends real analytically on $\eta$ near zero. If $\eta$ is smooth, then $u$ is smooth. If $\eta$ is harmonic, then
\begin{equation}\label{eq:harmonic-initial}
 \mathbb H_1u=\eta,\qquad (\partial\bar\partial)^*u=0.
\end{equation}
\end{theorem}
\begin{proof}
We verify both conditions required by the contraction theorem. Since degree-one brackets are symmetric,
\[
 [u,u]-[v,v]=[u-v,u]+[v,u-v].
\]
For $\|u\|_k,\|v\|_k\le r$, estimate~\eqref{eq:d*Gest1} gives
\[
 \|K(u)-K(v)\|_k
  \le\tfrac12 C_3(\|u\|_k+\|v\|_k)\|u-v\|_k
  \le C_3r\|u-v\|_k=\tfrac12\|u-v\|_k.
\]
Also,
\[
 \|\eta+K(u)\|_k\le r/2+\tfrac12 C_3r^2=3r/4<r.
\]
Thus $u\mapsto\eta+K(u)$ maps the closed ball into itself and is a contraction there. Starting from $u_0=0$ and iterating $u_{j+1}=\eta+K(u_j)$ gives a Cauchy sequence in the complete space $H^k(E_1)$. Its limit solves the equation. If $u$ and $v$ are two solutions in the ball, the contraction estimate gives $\|u-v\|_k\le\frac12\|u-v\|_k$, hence $u=v$.

The map $K$ is a continuous quadratic polynomial between these Banach spaces. Its derivative is
\[
 DK(u)v=\bar\partial^*G_2[u,v],\qquad DK(0)=0.
\]
Consequently $(u,\eta)\mapsto u-\eta-K(u)$ is real analytic and its derivative in $u$ at $(0,0)$ is the identity. The real analytic implicit function theorem supplies analytic dependence near zero, and uniqueness identifies this solution with the contraction solution.

If $\eta$ is smooth, the equation and~\eqref{eq:bracket-estimate} imply $u\in H^{k+1}$. Applying the same estimate at index $k+1$ gives $u\in H^{k+2}$, and iteration gives membership in every Sobolev space. Sobolev embedding therefore makes $u$ smooth. Finally,
\[
 \mathbb H_1\bar\partial^*=0,\qquad
 (\partial\bar\partial)^*\bar\partial^*=0.
\]
Applying these operators to the equation yields
$\mathbb H_1u=\mathbb H_1\eta$ and $(\partial\bar\partial)^*u=(\partial\bar\partial)^*\eta$. For harmonic $\eta$ these are exactly~\eqref{eq:harmonic-initial}.
\end{proof}

\begin{remark}\label{rem:parameter-regularity}
Suppose $\eta=\eta(t)$ is a smooth family of smooth tensors with finitely many parameters and small $H^k$ norm. The solution is initially a smooth $H^k$-valued map. The map $K:H^s(E_1)\to H^{s+1}(E_1)$ is a continuous quadratic map for each $s>n/2$. Therefore the equation $u(t)=\eta(t)+K(u(t))$ makes $u(t)$ smooth as an $H^{k+1}$-valued map on the same parameter neighborhood. Repetition gives smoothness as an $H^s$-valued map for every $s$, without repeatedly shrinking that neighborhood. Equivalently, differentiating the quadratic expression gives finite sums of brackets of parameter derivatives, and each receives the same gain of one spatial derivative. Sobolev embedding then gives joint smoothness on $M\times B$. Real analyticity as an $H^k$-valued map is sufficient for the obstruction map below.
\end{remark}

\subsection{The Obstruction Condition}
\begin{theorem}\label{thm:K-MC}
Let $u$ be a sufficiently small $H^k$ solution of~\eqref{eq:Kuranishi} with $\bar\partial\eta=0$. Then $u$ satisfies the Maurer--Cartan equation if and only if
\begin{equation}\label{eq:MCob}
 \mathbb H_2[u,u]=0.
\end{equation}
\end{theorem}
\begin{proof}
If $\bar\partial u=\frac12[u,u]$, then applying $\mathbb H_2$ and using $\mathbb H_2\bar\partial=0$ proves necessity.

Conversely suppose~\eqref{eq:MCob} holds. Put $B=[u,u]$ and
\[
 \Phi=\bar\partial u-\tfrac12 B.
\]
The tensor $\Phi$ is primitive, and initially belongs to $H^{k-1}(E_2)$. Applying $\bar\partial$ to the auxiliary equation gives
\[
 \bar\partial u=\tfrac12\bar\partial\bar\partial^*G_2B,
\]
because $\bar\partial\eta=0$. The Hodge identity in degree two is
\[
 B=\mathbb H_2B+\bar\partial\bar\partial^*G_2B
                              +\bar\partial^*\bar\partial G_2B.
\]
Subtracting one half of this identity and using $\mathbb H_2B=0$ gives
\[
 \Phi=-\tfrac12\bar\partial^*\bar\partial G_2B.
\]
Since $B\in H^k$ and $G_2$ gains two derivatives, this expression shows that $\Phi$ actually lies in $H^k$.

In dimensions at least three,~\eqref{eq:green-higher} gives $\bar\partial G_2B=G_3\bar\partial B$. The Leibniz and skew-symmetry identities give
\[
 \bar\partial B=[\bar\partial u,u]-[u,\bar\partial u]
                         =2[\bar\partial u,u].
\]
Consequently
\[
 \Phi=-\bar\partial^*G_3[\bar\partial u,u]
     =-\bar\partial^*G_3[\Phi,u]-\tfrac12\bar\partial^*G_3[[u,u],u]
     =-\bar\partial^*G_3[\Phi,u].
\]
The last term vanishes by the Jacobi identity for three copies of the degree-one form $u$. Using~\eqref{eq:d*Gest1}, and choosing $\|u\|_k\le(2C_3)^{-1}$, we obtain
\[
 \|\Phi\|_k\le C_3\|u\|_k\|\Phi\|_k
                    \le\tfrac12\|\Phi\|_k.
\]
It follows that $\Phi=0$, proving sufficiency. The calculations first hold for smooth tensors and extend by density; all their terms lie in the Sobolev spaces indicated above. For $n=2$, the outgoing $\bar\partial$ on $E_2$ is zero, so the earlier expression for $\Phi$ is already zero. For $n=1$, $E_2=0$, and the assertion has the same immediate interpretation.
\end{proof}

\begin{theorem}[Kodaira--Nirenberg--Spencer-type unobstructedness]\label{thm:KNS}
If $\mathfrak P_R^{1,2}(M;TM)=0$, then every sufficiently small harmonic initial tensor gives a smooth affine structure through~\eqref{eq:Kuranishi}. These structures form a differentiable family over a ball in $\mathscr H^1$, whose Kodaira--Spencer map at zero is an isomorphism.
\end{theorem}
\begin{proof}
By Hodge theory, the hypothesis is equivalent to $\mathscr H^2=0$. The obstruction condition in Theorem~\ref{thm:K-MC} therefore holds for every sufficiently small harmonic initial tensor. The solution supplied by Theorem~\ref{thm:sloveKeq} is smooth and defines a flat torsion-free connection by Theorem~\ref{thm:integrability}. Joint smoothness in the point of $M$ and the parameters follows from Remark~\ref{rem:parameter-regularity}.

We verify the family condition in Definition~\ref{def:difamilyaffmfd}. Work on a sufficiently small simply connected coordinate neighborhood and fix a basis of covectors at one point. Parallel transport for the smoothly varying flat connections extends it to a parallel coframe on that neighborhood. The linear ordinary differential equations for transport have smooth parameter dependence; flatness gives path independence. If this coframe is $\omega^1(t),\ldots,\omega^n(t)$, torsion-freeness gives $d\omega^\alpha(t)=0$, as in the proof of Lemma~\ref{lem:affconn}. Integrating these closed forms with fixed additive constants gives functions $x^\alpha(y,t)$ smooth in both variables. Their differentials form a coframe, so they are local coordinates after restricting the neighborhood. On overlaps, parallel coframes differ by matrices constant in the spatial variable and smooth in $t$; the coordinates therefore differ by affine transformations smooth in $t$. These are the required family charts. Compactness permits finitely many such neighborhoods and a common parameter ball.

Lastly, differentiating $u(\eta)=\eta+K(u(\eta))$ at zero and using $DK(0)=0$ gives $Du(0)=I$ on $\mathscr H^1$. Formula~\eqref{eqKS=1stdefor} shows that the KS map is the negative of the harmonic cohomology isomorphism and hence is an isomorphism. In particular, to realize a prescribed class $[\eta]$ as the KS class of a curve, use the initial tensor $-t\eta$, where $\eta$ is its harmonic representative.
\end{proof}

\section{The Kuranishi-type Completeness Theorem}
\label{sec:complete}
We construct the Kuranishi parameter set and use the normalized gauge equation to obtain representatives for individual structures and for smooth families.

\subsection{Construction of the Kuranishi-type Family}
Let $\{\eta_1,\ldots,\eta_m\}$ be an orthonormal basis of $\mathscr H^1$, where
$m=\dim H^1(M;\Theta)$. We use this basis to identify $\mathbb{R}^m$ with $\mathscr H^1$ by $t\mapsto\eta(t)=\sum_\nu t^\nu\eta_\nu$.
By Theorem~\ref{thm:sloveKeq}, on a sufficiently small ball $B_\epsilon$ there is a unique small solution
\begin{equation}\label{eq:Kuranishimap}
 \varphi(t)=\eta(t)+\tfrac12\bar\partial^*G_2[\varphi(t),\varphi(t)].
\end{equation}
It is smooth on $M$, real analytic in $t$ as an $H^k$-valued map, and satisfies $D_0^*\varphi(t)=0$ and $\mathbb H_1\varphi(t)=\eta(t)$.

Define the obstruction map and its zero set by
\begin{equation}\label{eq:obstruction-map}
 \kappa(t)=\tfrac12\mathbb H_2[\varphi(t),\varphi(t)],
 \qquad S=\{t\in B_\epsilon:\kappa(t)=0\}.
\end{equation}
The map $\kappa:B_\epsilon\to\mathscr H^2$ is real analytic, with $\kappa(0)=0$ and $D\kappa(0)=0$. Thus $S$ is a real analytic subset defined by finitely many analytic equations. It is not asserted to be a real algebraic set.
By Theorem~\ref{thm:K-MC}, the tensor $\varphi(t)$ is Maurer--Cartan precisely for $t\in S$. Let $M_t$ denote the corresponding affine manifold.

\begin{definition}\label{def:Kuranishifamily}
The collection of affine structures $\{M_t\}_{t\in S}$ defined by \eqref{eq:Kuranishimap}--\eqref{eq:obstruction-map} is called the \emph{Kuranishi-type family} of $(M,\nabla)$.
\end{definition}
\begin{remark}\label{rem:singularbase}
The parameter set $S$ may be singular. The family is understood as the collection of structures obtained by restricting the tensor-valued map $\varphi(t)$ on $B_\epsilon$ to $S$. It need not be a differentiable family with a smooth base as in Definition~\ref{def:difamilyaffmfd}. For a smooth parameter manifold $B$, Proposition~\ref{prop:smooth-family-normalization} constructs a smooth map to $B_\epsilon$ whose image lies in $S$.
\end{remark}

\subsection{The Kuranishi Gauge Condition}
The condition $D_0^*\psi=0$ will be called the \emph{Kuranishi gauge condition}. Theorem~\ref{thm:sloveKeq} gives uniqueness for each fixed harmonic initial tensor, but this does not imply uniqueness of the intersection of a diffeomorphism orbit with the gauge condition. We prove the existence of a representative in this gauge by normalizing the harmonic component of a small vector field.

For a sufficiently small vector field $\xi$, define
\begin{equation}\label{eq:affine-exponential}
 f_\xi(x)=\exp_x^\nabla(\xi(x)).
\end{equation}
Compactness gives a uniform neighborhood of the zero section on which this is defined. In affine coordinates,
$f_\xi(y)=y+\xi(y)$. If $\xi$ is sufficiently small in $C^1$, the differential of every $f_{t\xi}$ is invertible. Each is a proper local diffeomorphism of the compact manifold and hence a covering on each connected component. The homotopy $s\mapsto f_{st\xi}$ makes its induced map on the fundamental group an isomorphism, so the covering has one sheet. Thus $f_{t\xi}$ is a diffeomorphism for $0\le t\le1$, giving an isotopy from the identity to $f_\xi$. The map $f_\xi$ is not in general the time-one flow of $\xi$.

Write $J_\xi=I+\partial\xi$ and $R_\xi=J_\xi^{-1}-I$. The pullback formula \eqref{eq:defpsicoeff''} gives
\begin{equation}\label{eq:gaugebyxi}
 f_\xi*\varphi=D_0\xi+N(\varphi,\xi),
\end{equation}
where the exact coordinate expression for $N$ is
\begin{equation}\label{eq:Nphixi}
 N(\varphi,\xi)^\alpha_{\beta\gamma}
   =(J_\xi^{-1})^\alpha_\mu\,\varphi^\mu_{\nu\sigma}(y+\xi(y))
     (J_\xi)^\nu_\beta(J_\xi)^\sigma_\gamma
    +(R_\xi)^\alpha_\mu
     \frac{\partial^2\xi^\mu}{\partial y^\beta\partial y^\gamma}.
\end{equation}
Both $f_\xi*\varphi$ and $\partial\bar\partial\xi$ are primitive $(1,1)$-forms, so their difference $N(\varphi,\xi)$ is a global primitive form. On affine overlaps, the matrices in~\eqref{eq:Nphixi} transform by the constant coordinate Jacobians, in agreement with this intrinsic definition. In particular, $N(\varphi,0)=\varphi$. All appearances of the coefficients of $\varphi$ on the right are evaluated at $f_\xi(y)$.

\begin{proposition}\label{prop:gauge-equivalence}
The gauge condition is equivalent to
\begin{equation}\label{eq:KGDE}
 \Delta_0\xi+D_0^*N(\varphi,\xi)=0.
\end{equation}
For a prescribed harmonic vector field $\eta\in\mathscr H^0$, the equation \eqref{eq:KGDE} together with $\mathbb H_0\xi=\eta$ is equivalent to
\begin{equation}\label{eq:KGIE}
 \xi-\eta+QN(\varphi,\xi)=0,
 \qquad Q=G_0D_0^*.
\end{equation}
\end{proposition}
\begin{proof}
The exact pullback identity gives
\[
 (\partial\bar\partial)^*(f_\xi*\varphi)
   =(\partial\bar\partial)^*\partial\bar\partial\xi
                       +(\partial\bar\partial)^*N(\varphi,\xi)
   =\Delta_0\xi+(\partial\bar\partial)^*N(\varphi,\xi).
\]
This proves the first equivalence. Suppose the expression vanishes and $\mathbb H_0\xi=\eta$. Applying $G_0$ and using $G_0\Delta_0=I-\mathbb H_0$ yields
\[
 \xi-\eta+G_0(\partial\bar\partial)^*N(\varphi,\xi)=0,
\]
which is~\eqref{eq:KGIE}.

Conversely, assume~\eqref{eq:KGIE} and $\eta\in\mathscr H^0$. Since $\mathbb H_0G_0=0$, harmonic projection gives $\mathbb H_0\xi=\eta$. For any smooth primitive form $u$ and harmonic vector field $h$,
\[
 ((\partial\bar\partial)^*u,h)=(u,\partial\bar\partial h)=0.
\]
Thus $\mathbb H_0(\partial\bar\partial)^*=0$, and
\[
 \Delta_0Q=(I-\mathbb H_0)(\partial\bar\partial)^*
                         =(\partial\bar\partial)^*.
\]
Applying $\Delta_0$ to~\eqref{eq:KGIE}, with $\Delta_0\eta=0$, proves~\eqref{eq:KGDE}. These identities extend to the Sobolev spaces used below. The prescribed harmonic part, rather than a quotient of the integral equation, is what enters this equivalence.
\end{proof}

\subsection{Solving the Normalized Gauge Equation}
Fix the integer $k>n/2+2$ as in Section~\ref{sec:elliptic}.
\begin{lemma}\label{lem:gauge-estimates}
There are constants $r_0>0$ and $C>0$ such that, for
$\|\xi\|_{k+2},\|\zeta\|_{k+2}\le r_0$, the maps $f_\xi,f_\zeta$ are $H^{k+2}$ diffeomorphisms and
\begin{align}
 \|N(\varphi,\xi)\|_k
 &\le C(\|\varphi\|_k+\|\xi\|_{k+2}^2),\label{eq:estN}\\
 \|QN(\varphi,\xi)-QN(\varphi,\zeta)\|_{k+2}
 &\le C\bigl(\|\varphi\|_{k+1}+\|\xi\|_{k+2}+\|\zeta\|_{k+2}\bigr)
              \|\xi-\zeta\|_{k+2}.\label{eq:TphiLip}
\end{align}
The estimates hold for $\varphi\in H^{k+1}(E_1)$, with constants independent of the three tensors in the stated neighborhoods.
\end{lemma}
\begin{proof}
Choose a finite collection of affine charts $U_a\Subset V_a$ such that the $U_a$ cover $M$, and choose cutoffs supported in the $V_a$. We shrink a fixed $H^{k+2}$ ball around zero so that, for $\xi,\zeta$ in this ball and $0\le t\le1$, the points
\[
 f_{u_t}(y)=y+u_t(y),\qquad u_t=t\xi+(1-t)\zeta,
\]
remain in $V_a$ for $y\in U_a$. Sobolev embedding also makes $I+\partial u_t$ invertible, with determinants bounded away from zero uniformly. The radius can be chosen once for the finite cover. In the following estimates the constant $C$ may increase, but is independent of $\varphi,\xi,\zeta$ in these neighborhoods.

We first record the composition estimate for a coefficient $a$:
\begin{equation}\label{eq:uniform-composition}
 \|a\circ f_{u_t}\|_k\le C\|a\|_k.
\end{equation}
For smooth coefficients this follows by differentiating through order $k$. A derivative of order $j$ is a sum of terms of the form
\[
 (D^\ell a)\circ f_{u_t}\,
       D^{\alpha_1}f_{u_t}\cdots D^{\alpha_\ell}f_{u_t},
       \qquad |\alpha_i|\ge1,\quad\sum_i|\alpha_i|=j.
\]
The change-of-variables formula controls the composed $L^p$ norms, using the uniform lower bound on the Jacobian. Sobolev multiplication and embedding control each product by $C\|a\|_k$, with $C$ depending on the bounded $H^{k+2}$ norms of the maps. The terms in which all derivatives fall on $a$ use the $L^\infty$ bound for $Df_{u_t}$; the other terms use the intermediate Sobolev multiplication estimates. Multiplying by the fixed cutoffs and summing over the cover proves~\eqref{eq:uniform-composition}. Density gives the same estimate for $a\in H^k$.

For the difference of the composed coefficients, the fundamental theorem of calculus gives
\[
 \varphi\circ f_\xi-\varphi\circ f_\zeta
   =\int_0^1 D\varphi\circ f_{u_t}\,(\xi-\zeta)\,dt.
\]
Since $H^k$ is a multiplication algebra,~\eqref{eq:uniform-composition} implies
\begin{equation}\label{eq:composition-Lipschitz}
 \|\varphi\circ f_\xi-\varphi\circ f_\zeta\|_k
       \le C\|\varphi\|_{k+1}\|\xi-\zeta\|_k.
\end{equation}
Approximating $\varphi$ in $H^{k+1}$ justifies the integral identity and estimate at the stated regularity. This is the step that uses one additional derivative of $\varphi$.

Next put $B_\xi=\partial\xi$, $J_\xi=I+B_\xi$, and $A_\xi=J_\xi^{-1}=I+R_\xi$. In the Banach algebra $H^{k+1}$, the Neumann series for $(I+B_\xi)^{-1}$ converges when $\|B_\xi\|_{k+1}$ is sufficiently small. It follows that
\[
 \|A_\xi\|_{k+1}+\|J_\xi\|_{k+1}\le C,
       \qquad\|R_\xi\|_{k+1}\le C\|\xi\|_{k+2}.
\]
The inverse identity
\[
 A_\xi-A_\zeta=A_\xi(J_\zeta-J_\xi)A_\zeta
\]
and $J_\xi-J_\zeta=\partial(\xi-\zeta)$ give
\[
 \|A_\xi-A_\zeta\|_{k+1}+\|J_\xi-J_\zeta\|_{k+1}
                        \le C\|\xi-\zeta\|_{k+2}.
\]

We apply these bounds to~\eqref{eq:Nphixi}. Denote its first term by $P_\xi$; its coefficients are the contractions of $A_\xi$, $\varphi\circ f_\xi$, and two factors $J_\xi$. Hence
\[
 \|P_\xi\|_k\le C\|\varphi\|_k,
       \qquad\|R_\xi\partial\bar\partial\xi\|_k
                         \le C\|\xi\|_{k+2}^2.
\]
Their sum proves~\eqref{eq:estN}.

For clarity, the difference $P_\xi-P_\zeta$ is split into four terms by changing one factor at a time:
\[
 \begin{split}
 P_\xi-P_\zeta={}&(A_\xi-A_\zeta)(\varphi\circ f_\xi)(J_\xi,J_\xi)
                  +A_\zeta(\varphi\circ f_\xi-\varphi\circ f_\zeta)(J_\xi,J_\xi)\\
                 &+A_\zeta(\varphi\circ f_\zeta)(J_\xi-J_\zeta,J_\xi)
                  +A_\zeta(\varphi\circ f_\zeta)(J_\zeta,J_\xi-J_\zeta).
 \end{split}
\]
The parentheses indicate the two lower tensor arguments, with exactly the contractions of~\eqref{eq:Nphixi}. The first, third, and fourth terms are bounded in $H^k$ by $C\|\varphi\|_k\|\xi-\zeta\|_{k+2}$; the second is bounded by $C\|\varphi\|_{k+1}\|\xi-\zeta\|_{k+2}$ using~\eqref{eq:composition-Lipschitz}. The remaining part of $N$ satisfies
\[
 \begin{split}
 R_\xi\partial\bar\partial\xi-R_\zeta\partial\bar\partial\zeta
     &=(R_\xi-R_\zeta)\partial\bar\partial\xi
                       +R_\zeta\partial\bar\partial(\xi-\zeta),\\
 \|R_\xi\partial\bar\partial\xi-R_\zeta\partial\bar\partial\zeta\|_k
     &\le C(\|\xi\|_{k+2}+\|\zeta\|_{k+2})\|\xi-\zeta\|_{k+2}.
 \end{split}
\]
Combining the estimates proves the required difference bound for $N$ in $H^k$. Finally the boundedness of
$Q=G_0(\partial\bar\partial)^*:H^k(E_1)\to H^{k+2}(E_0)$ proves~\eqref{eq:TphiLip}.
\end{proof}

\begin{theorem}\label{thm:Kuranishigauge}
There exist $r,\varepsilon>0$ such that, for every
$\varphi\in H^{k+1}(E_1)$ with $\|\varphi\|_{k+1}\le\varepsilon$ and every
$\eta\in H^{k+2}(TM)$ with $\|\eta\|_{k+2}\le r/2$, the integral equation \eqref{eq:KGIE} has a unique solution in $\{\xi:\|\xi\|_{k+2}\le r\}$.

For harmonic $\eta$, this solution satisfies \eqref{eq:KGDE} and $\mathbb H_0\xi=\eta$. In particular, when $\eta=0$, it is the unique vector field in this ball satisfying $\mathbb H_0\xi=0$ and $D_0^*(f_\xi*\varphi)=0$.

If, in addition, $\varphi$ is smooth and Maurer--Cartan and $\eta$ is harmonic, then $\xi$ and $f_\xi*\varphi$ are smooth.
\end{theorem}
\begin{proof}
Choose $r\le r_0$ and then $\varepsilon$ so that
\[
 C(\varepsilon+2r)\le\tfrac14,
 \qquad \|Q\|_{H^k\to H^{k+2}}\varepsilon\le r/4.
\]
The actual iteration map is
$\mathcal F(\xi)=\eta-QN(\varphi,\xi)$. By Lemma~\ref{lem:gauge-estimates}, its Lipschitz constant on the ball of radius $r$ is at most $1/4$. Since $N(\varphi,0)=\varphi$,
\[
 \|\mathcal F(\xi)\|_{k+2}
 \le\|\eta\|_{k+2}+\|Q\varphi\|_{k+2}
       +\tfrac14\|\xi\|_{k+2}\le r.
\]
The ball is closed in the Banach space $H^{k+2}(TM)$. Thus the sequence $\xi_0=0$, $\xi_{j+1}=\mathcal F(\xi_j)$ converges to a solution. Two solutions in the ball have distance at most one quarter of their distance, so they agree. For harmonic $\eta$, Proposition~\ref{prop:gauge-equivalence} gives both $(\partial\bar\partial)^*(f_\xi*\varphi)=0$ and $\mathbb H_0\xi=\eta$. Conversely, any vector field in this ball satisfying those two conditions solves the same integral equation. This proves the normalized uniqueness statement.

It remains to prove the smoothness assertion in the stated Maurer--Cartan case. Put $\psi=f_\xi*\varphi\in H^k(E_1)$. By the pullback formula, $\psi$ is Maurer--Cartan in distributions. To justify this at the given regularity, approximate $\xi$ by smooth vector fields in $H^{k+2}$ within the diffeomorphism neighborhood. By the estimates just proved, their pullback tensors $\psi_j$ converge to $\psi$ in $H^k$. Hence $\bar\partial\psi_j$ converges to $\bar\partial\psi$ in $H^{k-1}$ and $[\psi_j,\psi_j]$ converges to $[\psi,\psi]$ in $H^k$. The smooth pullbacks satisfy $\bar\partial\psi_j-\frac12[\psi_j,\psi_j]=0$. Passing to the limit proves the same primitive equation for $\psi$ in distributions.

We also have $D_0^*\psi=0$. Thus \eqref{eq:degree-one-decomposition} gives
\begin{equation}\label{eq:gauge-smoothing}
 \psi=\mathbb H_1\psi+\tfrac12\bar\partial^*G_2[\psi,\psi].
\end{equation}
The harmonic term is a finite linear combination of smooth primitive forms. Since $\psi\in H^k$,~\eqref{eq:bracket-estimate} first gives $\bar\partial^*G_2[\psi,\psi]\in H^{k+1}$ and therefore $\psi\in H^{k+1}$. Repeating at index $k+1$ gives $\psi\in H^{k+2}$, and induction yields $\psi\in H^s$ for every $s$. Thus $\psi$ is smooth. This argument only uses membership at each higher index; it does not require smallness in all higher Sobolev norms.

Finally rearrange the pullback formula locally as
\begin{equation}\label{eq:regularity-diffeomorphism}
 \frac{\partial^2 f^\mu}{\partial y^\beta\partial y^\gamma}
 =\frac{\partial f^\mu}{\partial y^\alpha}\psi^\alpha_{\beta\gamma}
  -\varphi^\mu_{\nu\sigma}(f(y))
       \frac{\partial f^\nu}{\partial y^\beta}
       \frac{\partial f^\sigma}{\partial y^\gamma}.
\end{equation}
Initially $f=f_\xi\in H^{k+2}$. If $f\in H^s$ for an integer $s\ge k+2$, then $Df\in H^{s-1}$ and $s-1>n/2$. The smooth coefficients of $\varphi$ give $\varphi\circ f\in H^s$ locally, by the ordinary chain and Sobolev composition rules. The coefficients of $\psi$ are already smooth. Therefore every term on the right of~\eqref{eq:regularity-diffeomorphism} lies in $H^{s-1}$. All second derivatives of $f$ consequently lie in $H^{s-1}$; applying local interior estimates for the scalar Laplacian to each component, or the equivalent local Sobolev derivative characterization, gives $f\in H^{s+1}$ on a smaller chart. This is an interior regularity argument, so compactness and a nested finite cover permit iteration. It proves that $f$ is smooth. Finally $\xi(y)=f(y)-y$ in the chosen affine charts, so $\xi$ is smooth as well.
\end{proof}

\begin{remark}
For an arbitrary initial value $\eta$, the integral equation instead gives
\[
 \mathbb H_0\xi=\mathbb H_0\eta,
 \qquad\Delta_0\xi+D_0^*N(\varphi,\xi)=\Delta_0\eta.
\]
Thus harmonicity is needed to obtain the homogeneous gauge equation, but is not needed for uniqueness of the auxiliary integral equation. The smoothness assertion above is made for the Maurer--Cartan inputs needed in the completeness theorem.
\end{remark}

\subsection{Completeness}
\begin{theorem}\label{thm:completeness}
There is a neighborhood of zero in $H^{k+1}(E_1)$ such that every smooth Maurer--Cartan tensor $\varphi$ in this neighborhood is affinely equivalent to $\varphi(t)$ for some $t\in S$. The equivalence is induced by a smooth diffeomorphism isotopic to the identity.
\end{theorem}
\begin{proof}
Apply Theorem~\ref{thm:Kuranishigauge} with $\eta=0$ and set $\psi=f_\xi*\varphi$. Then $\psi$ is smooth, Maurer--Cartan, and satisfies $D_0^*\psi=0$. The contraction estimate also gives
\[
 \|\xi\|_{k+2}\le\tfrac43\|Q\varphi\|_{k+2}.
\]
Since $Q:H^k\to H^{k+2}$ is bounded, this gives $\|\xi\|_{k+2}\le C\|\varphi\|_k$. The exact decomposition of the pullback and~\eqref{eq:estN} therefore imply
\[
 \|\psi\|_k
  \le\|\partial\bar\partial\xi\|_k+\|N(\varphi,\xi)\|_k
  \le C\bigl(\|\varphi\|_k+\|\varphi\|_k^2\bigr)
  \le C'\|\varphi\|_k
\]
after shrinking the input neighborhood. The boundedness of $\mathbb H_1$ also controls $\|\mathbb H_1\psi\|_k$. Thus both $\psi$ and its harmonic initial tensor lie in the fixed neighborhoods of Theorem~\ref{thm:sloveKeq} and~\eqref{eq:Kuranishimap}. Since $\mathscr H^1$ is finite dimensional, the coordinates of its harmonic part lie in $B_\epsilon$ after one further shrinkage.

Write $\mathbb H_1\psi=\eta(t)$. By Lemma~\ref{lem:MC-Ku}, $\psi$ solves \eqref{eq:Kuranishimap} with this initial tensor. Uniqueness in Theorem~\ref{thm:sloveKeq} yields $\psi=\varphi(t)$. Since $\psi$ is Maurer--Cartan, $\kappa(t)=0$ and $t\in S$. The smooth isotopy $f_{s\xi}$ establishes the claimed equivalence.
\end{proof}
\begin{proposition}[Smooth normalization of families]\label{prop:smooth-family-normalization}
Let $B$ be a finite-dimensional smooth manifold, $b_0\in B$, and
$\nabla+\alpha_b$ a jointly smooth family of flat torsion-free connections on the fixed closed manifold $M$, with $\alpha_{b_0}=0$.
On a neighborhood $U$ of $b_0$ there are a smooth map $t:U\to B_\epsilon$ with $t(b_0)=0$ and $\kappa\circ t=0$, and a jointly smooth family of diffeomorphisms $f_b$ of $M$, isotopic to the identity, such that $f_{b_0}=\mathrm{id}_M$ and
\[
 f_b^*(\nabla+\alpha_b)=\nabla+\varphi(t(b)).
\]
Under the identification $t\mapsto\eta(t)$ of Section~\ref{sec:complete}, the harmonic representative of $\mathsf{KS}(v)$ is $-d(\eta\circ t)_{b_0}(v)$ for $v\in T_{b_0}B$.
\end{proposition}
\begin{proof}
Fix an integer $k>n/2+2$ and choose the harmonic component of the normalizing field to be zero. In the notation of~\eqref{eq:KGIE}, set
\[
 \mathcal F(b,\xi)=\xi+QN(\alpha_b,\xi).
\]
This map is smooth near $(b_0,0)$ from $B\times H^{k+2}(TM)$ to $H^{k+2}(TM)$. Indeed, in the fixed affine charts of Lemma~\ref{lem:gauge-estimates}, the substitution in~\eqref{eq:Nphixi} has coefficients $\alpha_b(y+\xi(y))$. Its $j$th derivative in the field direction is obtained by evaluating the $j$th spatial derivative of $\alpha_b$ at $y+\xi(y)$ on the $j$ variations. Derivatives in $b$ act on the coefficients of the given smooth family. Taylor's formula on these charts and Sobolev multiplication give the corresponding continuous derivatives into $H^k$ at each order. Matrix inversion near the identity is smooth in $H^{k+1}$, the Hessian of $\xi$ belongs to $H^k$, and $Q$ has the bound~\eqref{eq:Q-estimate}. At $b=b_0$ the only term in $N$ is the product of $R_\xi$ with the Hessian of $\xi$. Thus $\mathcal F(b_0,0)=0$ and $D_\xi\mathcal F(b_0,0)=I$. The implicit function theorem gives a smooth $H^{k+2}$-valued solution $\xi_b$ on a neighborhood $U$ of $b_0$, with $\xi_{b_0}=0$.

Put $f_b=f_{\xi_b}$ and $\psi_b=f_b*\alpha_b$. By~\eqref{eq:gaugebyxi} the map $b\mapsto\psi_b$ is smooth into $H^k(E_1)$. Proposition~\ref{prop:gauge-equivalence} gives $\mathbb H_0\xi_b=0$ and $D_0^*\psi_b=0$. Shrink $U$ so that the bounds in Theorem~\ref{thm:completeness} apply. Its proof identifies $\psi_b=\varphi(t(b))$, with $\eta(t(b))=\mathbb H_1\psi_b$ and $\kappa(t(b))=0$. The harmonic projection is continuous, so $t$ is smooth.

We now keep $U$ fixed. By~\eqref{eq:gauge-smoothing} and~\eqref{eq:bracket-estimate}, smooth dependence of $\psi_b$ in $H^s$ implies smooth dependence in $H^{s+1}$ for every integer $s\ge k$. Thus $\psi_b$ is smooth in $b$ at every spatial Sobolev order. Suppose $\xi_b$ is smooth in $b$ with values in $H^s$, where $s\ge k+2$. In affine coordinates $f_b(y)=y+\xi_b(y)$, and the left side of~\eqref{eq:regularity-diffeomorphism} gives the coefficients of $D_0\xi_b$. The right side depends smoothly on $b$ in $H^{s-1}$ by Sobolev multiplication and composition with the smooth coefficients of $\alpha_b$. The fixed finite cover therefore gives a smooth $H^{s-1}(E_1)$-valued map $b\mapsto D_0\xi_b$. Since $QD_0=G_0\Delta_0=I-\mathbb H_0$, we have $\xi_b=QD_0\xi_b$. Estimate~\eqref{eq:Q-estimate} raises its spatial order to $s+1$, with smooth dependence on $b$. Induction and Sobolev embedding give joint smoothness. The maps $f_{u\xi_b}$, $0\le u\le1$, provide the isotopies.

Finally differentiate~\eqref{eq:gaugebyxi} at $b_0$ in the direction $v$. Writing a dot for this derivative, we obtain $\dot\psi=D_0\dot\xi+\dot\alpha$ since $N(\alpha,0)=\alpha$ and $D_\xi N(0,0)=0$. Thus $d(\eta\circ t)_{b_0}(v)=\mathbb H_1\dot\alpha$. Formula~\eqref{eqKS=1stdefor} gives the asserted sign.
\end{proof}
For a family in the sense of Definition~\ref{def:difamilyaffmfd}, a local smooth trivialization of the underlying bundle identifies the fibers with $M$ and gives the family of connections used in the proposition.

\begin{remark}[Relation with abstract Kuranishi theory]\label{rem:gm-kuranishi}
Goldman and Millson construct the analytic Kuranishi germ of an analytic DGLA from a continuous bracket in degrees $(1,1)$ and bounded splittings of its differential \cite[p.~342 and Theorem 2.3, pp.~343--344]{GM1990}. Give $L^0$ the $H^{k+2}$ norm and $L^q$ the $H^{k+1-q}$ norm for $q\ge1$. Each differential is bounded in these norms. The operator $Q$ gains two derivatives, and $\bar\partial^*G_q$ gains one for $q\ge2$, giving the bounded splittings of Section~\ref{sec:elliptic}. The bracket of two $H^k$ tensors of degree one takes values in $H^k\subset H^{k-1}$ by~\eqref{eq:bracket-estimate}. Thus the analytic core of Section~\ref{sec:unobstructed} is an application of their construction, here expressed in connection differences and supplemented by spatial regularity and the affine Kodaira--Spencer interpretation.

Theorem~\ref{thm:completeness} also requires an actual diffeomorphism bringing a nearby connection into the normalized family. The composition estimates, the treatment of the loss of one derivative, and the smoothness argument in Theorem~\ref{thm:Kuranishigauge} establish this geometric statement. The formal gauge coordinates of \cite[Lemma 3.5 and Corollary 3.7, pp.~348--349]{GM1990} are defined over Artin algebras; the analytic germ theorem alone does not provide these estimates for the diffeomorphism action.

The harmonic degree-zero fields are infinitesimal affine automorphisms. Fixing this component gives uniqueness for the auxiliary equation.

Moolgavkar's versality theorem already includes equivalence by diffeomorphisms for closed affine manifolds. In his Definition~2.5 the family satisfies $f_{b_0}=\mathrm{id}$ and $b\mapsto f_b(x)$ is smooth for each $x\in M$ \cite[pp.~178, 181]{Moolgavkar1975}. Proposition~\ref{prop:smooth-family-normalization} gives joint smoothness of $(b,x)\mapsto f_b(x)$ in the primitive normalization over a smooth parameter manifold. Moolgavkar also obtains uniqueness of the classifying map when the dimension of the infinitesimal automorphism space is locally constant \cite[Corollary~2, p.~196]{Moolgavkar1975}. For a Euclidean background, Theorem~\ref{thm:marked-parallel} shows that any two parallel representatives related by an element of $\mathrm{Diff}_0(M)$ coincide, for arbitrary sizes of the two representatives.
\end{remark}

\section{Quadratic Kuranishi bases at Euclidean affine structures}
\label{sec:euclideanquadratic}

We apply the primitive complex to a compact Euclidean affine manifold. The flat metrics identify the harmonic tensors explicitly. We use this identification to compute the obstruction equations and to compare their real zeros with marked affine structures.

\subsection{Parallel reduction and the exact obstruction map}
Let $M=V/\Gamma$ be a compact Euclidean affine manifold, where $V=\mathbb R^n$, the translation lattice is $\Lambda\triangleleft\Gamma$, and $H=\Gamma/\Lambda$ is the finite linear holonomy. Let $\nabla_0$ be the Euclidean connection. In this section all adjoints and harmonic projections are defined by the flat Euclidean metrics and the Euclidean volume density. Write
\[
 E_0=V,\qquad E_q=V\otimes\ker\bigl(V^*\otimes\Lambda^qV^*
 \xrightarrow{\operatorname{alt}}\Lambda^{q+1}V^*\bigr)
 \quad(1\le q\le n),\qquad K^q=E_q^H.
\]
We regard $K^q$ as the space of parallel sections of the corresponding primitive bundle on $M$.

\begin{theorem}[Exact quadratic reduction]\label{thm:euclidean-quadratic}
The harmonic space $\mathscr H^q$ of the primitive complex is $K^q$ in every degree. The inclusion $(K^\bullet,0,[-,-])\hookrightarrow(L^\bullet,d,[-,-])$ is a DGLA quasi-isomorphism. For every sufficiently small $\eta\in K^1$, the solution of the Kuranishi equation is $\varphi(\eta)=\eta$, and its obstruction map is exactly
\begin{equation}\label{eq:euclidean-kappa}
 \kappa(\eta)=\frac12[\eta,\eta]\in K^2.
\end{equation}
Consequently, the normalized Kuranishi base is the germ at zero of the quadratic set
\begin{equation}\label{eq:euclidean-base}
 S_H=\{\mu\in\operatorname{Hom}_H(\operatorname{Sym}^2V,V):
       [A_x,A_y]=0\text{ for all }x,y\in V\},\qquad A_x(y)=\mu(x,y).
\end{equation}
The equation ideal is generated by the entries of $[A_{e_i},A_{e_j}]$ for a basis of $V$, before taking any radical. Its points are precisely the $H$-invariant commutative associative products on $V$. Every sufficiently small smooth flat torsion-free deformation of $\nabla_0$ is equivalent, by a diffeomorphism isotopic to the identity, to $\nabla_0+\mu$ for some $\mu$ in this germ.
\end{theorem}
\begin{proof}
Complexify the pulled-back complex on the flat torus $V/\Lambda$ and expand a smooth section in modes $e^{2\pi i\lambda(x)}$, with $\lambda\in\Lambda^*$. In a parallel frame, the Fourier differentials are exactly
\[
 \widehat D_0(\lambda)s=-4\pi^2\lambda\otimes\lambda\otimes s,
 \qquad \widehat d_q(\lambda)=2\pi i\,(1\otimes\lambda\wedge)
 \quad(q\ge1).
\]
There are no lower-order terms. For $\lambda\ne0$, this is the exact symbol complex of Theorem~\ref{thm:ec}, up to nonzero scalar factors. Since the metrics are parallel, the adjoints also preserve Fourier modes. In degree one the energy identity reads
\[
 (\widehat\Delta_1(\lambda)u,u)
 =\|\widehat d_1(\lambda)^*\widehat d_1(\lambda)u\|^2
   +\|\widehat D_0(\lambda)^*u\|^2.
\]
Its vanishing implies that $u$ lies in both the kernel of the outgoing differential and the orthogonal complement of the incoming image. Exactness makes $u=0$. The same argument uses the usual two-term energy identity in degrees $q\ge2$, and injectivity of $\widehat D_0(\lambda)$ in degree zero. Thus every harmonic section has only its zero Fourier mode. Conversely, every constant tensor is annihilated by the differentials and their adjoints, so is harmonic.

The deck transformations are isometries and commute with the primitive operators. Harmonic tensors on $M$ therefore pull back to the $H$-invariant constant tensors, and every such tensor descends. Hence $\mathscr H^q=K^q$. The bracket of parallel positive-degree tensors is parallel, and the Lie derivative of a parallel tensor along a parallel vector field vanishes. Thus $K^\bullet$ is a zero-differential sub-DGLA. The Hodge theorem shows that its inclusion induces an isomorphism on cohomology in every degree.

For $\eta\in K^1$, the tensor $[\eta,\eta]$ is parallel and harmonic, so $G_2[\eta,\eta]=0$. Consequently $\eta$ itself solves the auxiliary equation, and uniqueness in Theorem~\ref{thm:sloveKeq} gives $\varphi(\eta)=\eta$. Harmonic projection fixes the bracket, proving \eqref{eq:euclidean-kappa}. In dimension one the degree-two space is zero and the same assertion has its evident meaning.

The zero-curvature equation for $\nabla_0+\mu$ is $[A_x,A_y]=0$. Since the product is commutative, this equation gives
\[
 (xy)z=A_zA_xy=A_xA_zy=x(yz),
\]
so it is equivalent to associativity. Theorem~\ref{thm:completeness} gives the required representative.
\end{proof}

Write $I_H$ for this quadratic ideal. Its analytic extension gives the obstruction equation germ, while the real zero set $S_H$ parametrizes the actual normalized structures. When considering the reduced real-algebraic support, we will explicitly use the real radical of $I_H$.

\begin{proposition}[Euler characteristic]\label{prop:euclidean-euler}
Let $M=V/\Gamma$ be a compact Euclidean affine manifold of positive dimension. Then $\chi(M)=0$.
\end{proposition}
\begin{proof}
Put $n=\dim V$ and $W=V^*$, with its dual $H$-action. The scalar primitive complex has constant tensors $C^0=\mathbb R$ and
\[
 C^q=\ker\bigl(W\otimes\Lambda^q W\xrightarrow{\ \wedge\ }\Lambda^{q+1} W\bigr)
 \qquad (1\le q\le n).
\]
The Fourier argument in the proof of Theorem~\ref{thm:euclidean-quadratic}, applied with scalar coefficients, identifies its harmonic spaces with $(C^q)^H$. By Theorem~\ref{thm:cohomologyaffp} these spaces compute the cohomology of the affine function sheaf $\mathcal{AF}^0$. This locally constant sheaf has rank $n+1$, so its Euler characteristic is $(n+1)\chi(M)$ by the cellular formula with local coefficients. See also \cite[Theorem~5, p.~3 and Theorem~17, p.~48, (138)]{LiLiuPrimitiveI}.

For $h\in H$, write $L_q=\tr(h\mid\Lambda^q W)$, with $L_0=1$ and $L_{n+1}=0$. Exterior multiplication is surjective, whence $\tr(h\mid C^q)=L_1L_q-L_{q+1}$ for $q\ge1$. Including the scalar term in degree zero gives
\[
 \sum_{q=0}^n(-1)^q\tr(h\mid C^q)
 =(1+L_1)\sum_{q=0}^n(-1)^qL_q
 =(1+L_1)\det(I-h\mid W).
\]
For $h\ne I$, take a lift $x\mapsto hx+a$ in $\Gamma$. If $I-h$ were invertible on $V$, the lift would fix $(I-h)^{-1}a$, contrary to freeness. Thus $1$ is an eigenvalue of $h$ on $V$ and on its dual. For $h=I$ the determinant also vanishes since $n>0$. Averaging over $H$ gives
\[
 (n+1)\chi(M)=\sum_{q=0}^n(-1)^q\dim (C^q)^H=0.
\]
\end{proof}
A shorter proof in this case is topological. The torus $V/\Lambda$ covers $M$ with degree $|H|$, so $|H|\chi(M)=\chi(V/\Lambda)=0$. Kostant and Sullivan proved Euler vanishing for all closed complete affine manifolds \cite[p.~937]{KostantSullivan1975}. Since Euler characteristic depends only on the underlying smooth manifold, the same vanishing holds for every affine structure on $M$.

\begin{example}[An affine Hopf manifold]\label{ex:affine-hopf}
Let $V=\mathbb R^4$, $U=V\setminus\{0\}$, and $M_{\mathrm H}=U/\langle g\rangle$, where $g(x)=2x$. The standard flat connection on $U$ descends to $M_{\mathrm H}$. A parallel symmetric $TM_{\mathrm H}$-valued two-tensor lifts to a constant tensor $\mu$ on $U$. Invariance under $g$ gives $4\mu=2\mu$, so every such tensor vanishes.

Nevertheless there are nonzero infinitesimal affine deformations. Given $B\in\End(V)$, put $Y_B(x)=(\log|x|)Bx$ on $U$ and set $\Phi_B=\partial\bar\partial Y_B$. Under the dilation we have
\begin{equation}\label{eq:hopf-defect}
 Y_B(2x)-2Y_B(x)=2(\log 2)Bx.
\end{equation}
Taking two derivatives gives $4\Phi_B(2x)=2\Phi_B(x)$, the descent law for a section of $TM\otimes S^2T^*M$. Thus $\Phi_B$ descends to $M_{\mathrm H}$. It is symmetric and $\bar\partial$-closed. If $\Phi_B=\partial\bar\partial Z$ for a vector field on $M_{\mathrm H}$, then the lift $\widetilde Z$ satisfies $\widetilde Z(2x)=2\widetilde Z(x)$, and $Y_B-\widetilde Z=Cx+a$ for some $C\in\End(V)$ and $a\in V$. For $Cx+a$ the left side of \eqref{eq:hopf-defect} equals $-a$. Comparing defects gives $2(\log 2)Bx=-a$ for every $x$, so $B=0$. Applying the same argument to a difference shows that $B\mapsto[\Phi_B]$ is injective. For $B=I$ an explicit family is obtained from the maps $D_t(x)=|x|^t x$ for $t$ near zero. Since $D_t(2x)=2^{1+t}D_t(x)$, the pullbacks $D_t^*\nabla_{\mathrm{std}}$ descend to the fixed quotient. The derivative of the connection difference at zero is $\Phi_I$, so its Kodaira--Spencer class in the convention of \eqref{eqKS=1stdefor} is $-[\Phi_I]$.

In polar coordinates $M_{\mathrm H}$ is diffeomorphic to $S^3\times S^1$, and $\Theta$ is pulled back from the circle. The pushforward by $g$ takes the affine field $x\mapsto a+Cx$ to $x\mapsto 2a+Cx$. Denote this action on $V\oplus\End(V)$ by $T$. The cellular complex of the circle with these coefficients has differential $T-I$. Since $H^1(S^3;\mathbb R)=H^2(S^3;\mathbb R)=0$, it follows that
\[
 H^1(M_{\mathrm H};\Theta)\cong\operatorname{coker}(T-I)\cong\End(V),
 \qquad H^2(M_{\mathrm H};\Theta)=0.
\]
Thus the classes $[\Phi_B]$ exhaust the infinitesimal deformations. Theorem~\ref{thm:KNS} gives a smooth normalized Kuranishi base of dimension $16$, although no nonzero class of degree one has a parallel representative.
\end{example}

Baues proved that every marked homogeneous affine two-torus has a unique translation-invariant representative \cite[Lemma~6.6]{Baues2014Torus}. His proof uses conjugacy of tori in the affine automorphism group. The same argument applies on the torus cover in any dimension.

\begin{theorem}[Marked uniqueness at a Euclidean structure]\label{thm:marked-parallel}
Let $M=V/\Gamma$ be a compact connected Euclidean affine manifold with finite linear holonomy $H$. If $\mu,\nu\in S_H$ and a diffeomorphism isotopic to the identity pulls $\nabla_0+\nu$ back to $\nabla_0+\mu$, then $\mu=\nu$. With the $C^\infty$ quotient topology on $\mathfrak D(M)$, the map $\mu\mapsto[\nabla_0+\mu]$ induces a homeomorphism of real topological germs
\[
                 (S_H,0)\ \longrightarrow\ (\mathfrak D(M),[\nabla_0]).
\]
\end{theorem}
\begin{proof}
Lift an isotopy from the identity to the given diffeomorphism to the torus cover $T=V/\Lambda$, starting with the identity lift. Write $f$ for its endpoint and $\nabla^\mu,\nabla^\nu$ for the lifted connections. Then $f^*\nabla^\nu=\nabla^\mu$, and $f$ is isotopic to the identity on $T$. Let $K$ be the group of translations of $T$. Since both connections are translation invariant, $K$ and $fKf^{-1}$ are compact connected tori in $G=\operatorname{Aff}(T,\nabla^\nu)^0$. The group $G$ is a Lie group by the affine transformation group theorem \cite[p.~71]{HanoMorimoto1955}.

Any diffeomorphism $u$ commuting with all translations satisfies $u(x)=x+u(0)$. Thus the centralizer of $K$ in the diffeomorphism group of $T$ is $K$, and conjugation gives the same assertion for $fKf^{-1}$. Both are therefore maximal tori in $G$. In a connected Lie group every compact subgroup lies in a maximal compact subgroup, and the maximal compact subgroups are conjugate \cite[Chapter~H, Theorem~32.5]{Stroppel2006}. We may consequently conjugate the two tori into a common maximal compact subgroup. They lie in its identity component, where maximal tori are conjugate. Hence there is $g\in G$ such that $h=gf$ normalizes $K$.

Conjugation by $h$ induces an automorphism $Q$ of the torus $K\simeq T$. Writing $t_x$ for translation by $x$, the identity $h t_x h^{-1}=t_{Qx}$ gives $h(x)=Qx+h(0)$. Both $g$ and $f$ are isotopic to the identity, so $Q$ induces the identity on the lattice $\Lambda$. Thus $Q=I$ and $h$ is a translation. Now $h^*\nabla^\nu=f^*\nabla^\nu=\nabla^\mu$, whereas translation invariance gives $h^*\nabla^\nu=\nabla^\nu$. Equality on the cover gives $\mu=\nu$.

For the assertion about germs, let $U$ be a sufficiently small $H^{k+1}$-neighborhood of zero in the space of smooth Maurer--Cartan tensors. For $\varphi\in U$, normalize with harmonic vector-field component zero, and denote the solution of \eqref{eq:KGIE} by $\xi(\varphi)$. Write $a(\varphi)=f_{\xi(\varphi)}*\varphi$. The proof of Theorem~\ref{thm:completeness} identifies $a(\varphi)$ with the Kuranishi solution having initial tensor $\mathbb H_1a(\varphi)$. By Theorem~\ref{thm:euclidean-quadratic} this solution equals its initial tensor. Hence $a(\varphi)$ is a parallel law in $S_H$. To see that $a$ is continuous, use the uniform contraction constant $c<1$ from Theorem~\ref{thm:Kuranishigauge}. At fixed $\xi$, \eqref{eq:Nphixi} and \eqref{eq:uniform-composition} give
$\|N(\varphi,\xi)-N(\varphi',\xi)\|_k\le C\|\varphi-\varphi'\|_k$.
Subtracting the two fixed-point equations yields
\[
 (1-c)\|\xi(\varphi)-\xi(\varphi')\|_{k+2}
       \le C\|\varphi-\varphi'\|_k .
\]
The pullback formula \eqref{eq:gaugebyxi} and Lemma~\ref{lem:gauge-estimates} now give continuity of $a$ into the finite-dimensional space $K^1$.

Let $\pi$ be the marked quotient map. By the first part, $a$ is constant on the fibers of $\pi|_U$. This restriction is an open quotient map onto $\pi(U)$, since the saturation of an open set is a union of its pullbacks by diffeomorphisms. Hence $a$ descends to a continuous map on $\pi(U)$. On a sufficiently small relatively open neighborhood $W$ of $0$ in $S_H$ with $W\subset U$, uniqueness gives $a(\mu)=\mu$. Over $W$ the descended map has continuous inverse $\mu\mapsto[\nabla_0+\mu]$, since $a(\varphi)$ represents the class of $\varphi$. The inverse image of $W$ is open in $\mathfrak D(M)$ and contains $[\nabla_0]$. This proves the assertion.
\end{proof}

\subsection{Completeness, parallel volume, and the real algebraic problem}
\label{sec:euclidean-completeness}
Each $\mu\in S_H$ defines a flat torsion-free connection $\nabla_0+\mu$. Theorem~\ref{thm:euclidean-quadratic} describes all nearby affine deformations. We now determine which connections in $S_H$ are geodesically complete.

\begin{proposition}[Trace and volume criteria]\label{prop:euclidean-complete}
For $\mu\in S_H$, the following conditions are equivalent:
\begin{equation}\label{eq:euclidean-complete}
\begin{gathered}
 \nabla_0+\mu\text{ is geodesically complete};\qquad
 \tr A_x=0\quad\text{for all }x\in V;\\
 (V,\mu)\text{ is a nilpotent algebra};\qquad
 \nabla_0+\mu\text{ admits a parallel positive volume density}.
\end{gathered}
\end{equation}
When $M$ is orientable, the last condition is equivalent to the existence of a nowhere-vanishing parallel volume form. The complete locus in $S_H$ is therefore defined by the additional linear equations $\tr A_{e_i}=0$, $1\le i\le n$, for any basis of $V$.
\end{proposition}
\begin{proof}
Write $\mathcal A=(V,\mu)$. Associativity gives $A_x^k=A_{x^k}$. If all traces vanish, then $\tr(A_x^k)=0$ for every positive integer $k$. Newton identities imply that each $A_x$ is nilpotent. The operators $A_x$ commute and can be simultaneously put in strictly triangular form over $\mathbb C$. Every product of $n$ of them vanishes, so $\mathcal A^{n+1}=0$. Conversely, nilpotence of $\mathcal A$ makes every $A_x$ nilpotent and hence traceless.

On $V$, the geodesic equation is $\dot v=-v^2$. If $\mathcal A^{n+1}=0$, its solution with initial position $z_0$ and velocity $v_0$ is obtained by differentiating
\[
 z(t)=z_0+\sum_{k=1}^{n}\frac{(-1)^{k-1}t^k}{k}v_0^k.
\]
This polynomial is defined for every real $t$, proving completeness. If $\mathcal A$ is not nilpotent, it contains a nonzero idempotent $e$. To see this directly, first choose a nonnilpotent element $x$; otherwise the commuting operators $A_x$ would all be nilpotent and the preceding triangularization would make $\mathcal A$ nilpotent. In the unitization of $\mathcal A$, the minimal polynomial of $x$ is $t^r q(t)$ with $r\ge1$, $q(0)\ne0$, and $q$ nonconstant. Choose a polynomial $p$ with $p=0$ modulo $t^r$ and $p=1$ modulo $q$. Then $e=p(x)$ belongs to $\mathcal A$ and is a nonzero idempotent. The geodesic
\[
 z(t)=z_0+\log(1+t)e,\qquad v(t)=\frac{e}{1+t},\qquad t>-1,
\]
does not extend through $t=-1$. Completeness is unchanged under covering, so these arguments apply to $V/\Gamma$ as well.

Let $\nu_0$ be the Euclidean volume density. For a constant vector $x$ on the covering space,
\begin{equation}\label{eq:volume-trace}
 (\nabla_0+\mu)_x\nu_0=-\tr(A_x)\nu_0.
\end{equation}
Thus the trace equations make $\nu_0$ parallel. Conversely, pull any parallel positive density back to $V/\Lambda$ and write it as $\rho\nu_0$, where $\rho>0$ is $\Lambda$-periodic. If $\alpha(x)=\tr A_x$, parallelism gives $d\log\rho=\alpha$. Integration around each lattice loop gives $\alpha(\lambda)=0$ for every $\lambda\in\Lambda$. Since the lattice spans $V$, $\alpha=0$. This proves that the existence of a parallel density, not only parallelism of the prescribed density, is equivalent to the trace condition. On an oriented manifold a positive density determines a volume form, completing the proof.
\end{proof}

The trace criterion is the commutative associative case of the classical completeness criterion for left-symmetric algebras \cite[Definition 3.30 and Theorem 3.31]{Burde}. Here the left and right multiplication operators agree. The proof above also identifies the relevant volume condition directly in the primitive coordinates.

\begin{corollary}[Geodesic completeness and the first Betti number]\label{cor:betti-completeness}
Let $M=V/\Gamma$ be a compact connected Euclidean affine manifold with Euclidean connection $\nabla_0$. The following conditions are equivalent.
\begin{enumerate}
 \item $b_1(M)=0$.
 \item Every sufficiently small smooth affine deformation of $\nabla_0$ is geodesically complete.
 \item Every flat torsion-free connection on the underlying smooth manifold $M$ is geodesically complete.
\end{enumerate}
\end{corollary}
\begin{proof}
On the finite torus cover $T=V/\Lambda$, pullback and averaging over the deck group identify $H^1(M;\mathbb R)$ with $H^1(T;\mathbb R)^H=(V^*)^H$. For $\mu\in S_H$ the covector $\tau_\mu(x)=\tr A_x$ is $H$-invariant, since $A_{hx}=hA_xh^{-1}$. If $b_1(M)=0$, then $\tau_\mu=0$ for every $\mu$. Proposition~\ref{prop:euclidean-complete} and Theorem~\ref{thm:euclidean-quadratic} give (2).

If $b_1(M)>0$, take an $H$-invariant unit vector $e$ and let $\ell$ be its metric dual. For $s\in\mathbb R$ set
\[
 \mu_s(x,y)=s\,\ell(x)\ell(y)e .
\]
The product is $H$-invariant and associative, since either bracketing of a triple gives $s^2\ell(x)\ell(y)\ell(z)e$. Its trace covector is $s\ell$. By Proposition~\ref{prop:euclidean-complete} the structures with $s\ne0$ are incomplete, and they approach $\nabla_0$ as $s\to0$. This proves that (2) implies (1).

For the global implication from (1) to (3), take any flat torsion-free connection on $M$, with affine holonomy $\rho$. The homomorphism
\[
 \gamma\longmapsto\log|\det\operatorname{Lin}\rho(\gamma)|
\]
defines a class in $H^1(M;\mathbb R)$. When $b_1(M)=0$, the homomorphism vanishes and parallel transport preserves a positive density. On the oriented torus cover this gives a parallel volume form. The affine holonomy of the cover is abelian, so the theorem of Fried, Goldman and Hirsch \cite[Theorem~A, p.~488]{FGH1981} gives geodesic completeness there. Completeness descends to $M$, and (3) implies (2).
\end{proof}

\begin{remark}[Relation with the Markus conjecture]\label{rem:markus}
The Markus conjecture asks whether a closed affine manifold with parallel volume is geodesically complete; parallel volume may be expressed using a density, or a volume form on the orientable double cover. See \cite[Chapter 11, p.~263]{Goldman2022} for the statement and its history. Proposition~\ref{prop:euclidean-complete} proves this implication, as well as its converse, for the parallel algebraic family $S_H$. In view of Theorem~\ref{thm:euclidean-quadratic}, it applies to all sufficiently small affine deformations near the Euclidean connection, since completeness and the existence of parallel volume are preserved by diffeomorphisms.

For any affine structure on the underlying Bieberbach manifold, the same torus covering argument as in Corollary~\ref{cor:betti-completeness} gives the classical Markus equivalence from the theorem for nilpotent affine holonomy \cite[Theorem~A]{FGH1981}. In the direction from completeness to parallel volume, one may average the parallel positive density on the cover over the finite deck group to descend it to $M$. See also \cite[Corollary~11.2.4, p.~266]{Goldman2022}. Proposition~\ref{prop:euclidean-complete} expresses this equivalence by linear equations in the primitive coordinates.
\end{remark}

Let $T=V/\Lambda$ be the torus cover of $M$. Baues identifies the marked deformation space of complete affine structures on $T$, up to homeomorphism, with the real algebraic variety of simply transitive abelian subgroups of $\mathsf{Aff}(V)$. Restriction to $T$ identifies the corresponding space for $M$ homeomorphically with the fixed point set of $H$ in the torus deformation space \cite[Corollary~2.7 and the proof of Corollary~3.40]{Baues2008Cryst}. In our normalized family, \eqref{eq:euclidean-base} gives the equations for all nearby affine deformations, including the incomplete ones. Proposition~\ref{prop:euclidean-complete} then identifies the complete members by the trace equations.

The quadratic equations in \eqref{eq:euclidean-base} and the linear trace equations should be kept as ideals over $\mathbb R$. Their real point sets, their complexifications, and their reduced real-algebraic supports can have different dimensions and singular loci. Appendix~\ref{app:atlas} records these distinctions explicitly.

\subsection{The eight real holonomy representations}\label{sec:eight-holonomy}
In dimension three the six orientable and four nonorientable Bieberbach types give eight real linear holonomy representations \cite[Theorems~3.5.5 and~3.5.9, pp.~117--121]{Wolf}. The table gives the dimensions of the invariant tensor spaces $K^q$. The rank $r_2$ of the bracket map $\Sym^2K^1\to K^2$ counts the linearly independent scalar quadratic equations. The last column gives the dimensions of the irreducible components of the reduced real-algebraic support.
\[
\begin{array}{c|rrrr|l}
 &\dim K^0&\dim K^1&\dim K^2&r_2&\text{real support dimensions}\\\hline
\mathcal G_1&3&18&24&21&9\\
\mathcal G_2&1&8&12&11&4,3,1,1\\
\mathcal G_3&1&6&8&7&3,1\\
\mathcal G_4&1&4&6&5&1,1,1\\
\mathcal G_5&1&4&6&5&1,1,1\\
\mathcal G_6&0&3&6&3&1,1,1\\
\mathcal B_1,\mathcal B_2&2&10&12&10&5,4\\
\mathcal B_3,\mathcal B_4&1&5&6&6&2,2,2,1,1
\end{array}
\]
Here $b_1(M)=\dim(V^*)^H=\dim K^0$. Hence $\mathcal G_6$ is the only row in which every sufficiently small deformation is geodesically complete, by Corollary~\ref{cor:betti-completeness}. In this case the complete locus consists of the three axes computed in Appendix~\ref{sec:hw}. Appendix~\ref{app:atlas} gives the ideals and their complete loci for all eight representations.

\subsection{The two-dimensional torus and Goldman's twisted cubic}
\label{sec:two-torus}
For the standard Euclidean affine two-torus, Theorem~\ref{thm:euclidean-quadratic} gives
\[
 K^1=V\otimes\operatorname{Sym}^2V^*,\qquad
 K^2=V\otimes V^*\otimes\Lambda^2V^*,\qquad
 \dim K^1=6,\quad\dim K^2=4.
\]
These are also the dimensions of $\mathfrak P_R^{1,1}$ and $\mathfrak P_R^{1,2}$. The base is determined by the bracket equations, not by subtracting these dimensions.

Choose a basis $e_1,e_2$ and write
\[
 e_1^2=ae_1+be_2,\qquad e_1e_2=ce_1+de_2,\qquad
 e_2^2=ee_1+fe_2.
\]
Here the scalar $e$ in the last expression is a structure coefficient. The multiplication matrices are
\[
 A_1=\begin{pmatrix}a&c\\b&d\end{pmatrix},\qquad
 A_2=\begin{pmatrix}c&e\\d&f\end{pmatrix}.
\]
The three scalar flatness equations obtained from $[A_1,A_2]=0$ are
\[
 cd-be=0,\qquad ae+cf-c^2-de=0,\qquad
 bc+d^2-ad-bf=0.
\]
The trace equations are $a+d=0$ and $c+f=0$. On eliminating $d$ and $f$, the complete locus is therefore
\[
 a^2+bc=0,\qquad ac+be=0,\qquad c^2-ae=0.
\]
Under the linear change of coordinates
\[
 (U,X,Y,Z)=(b,a,-c,e),
\]
these become
\begin{equation}\label{eq:goldman-twisted-cubic}
 X^2=UY,\qquad UZ=XY,\qquad Y^2=XZ.
\end{equation}
Their real zero set is the cubic Veronese cone
\[
 (U,X,Y,Z)=(s^3,s^2t,st^2,t^3),\qquad (s,t)\in\mathbb R^2.
\]
It is a two-dimensional algebraic cone with its unique singularity at the origin. For example, the charts $U\ne0$ and $Z\ne0$ are smooth by the displayed equations, while the tangent space at the origin is all of $\mathbb R^4$.

The invariant tensor description is equally simple. A two-dimensional nilpotent commutative associative algebra satisfies $\mathcal A^3=0$. If it is nonzero, then $\mathcal A^2$ is a line contained in its annihilator, and the product has the form
\[
 \mu(x,y)=\ell(x)\ell(y)w,\qquad \ell(w)=0.
\]
Fix an area form $\omega$ and set $\omega_v(x)=\omega(x,v)$. Since the covectors annihilating a fixed nonzero vector form a line, rescaling by a real cube root expresses every such tensor as $\omega_v\otimes\omega_v\otimes v$. Taking $\omega(e_1,e_2)=1$ and $v=te_1+se_2$ gives precisely the cubic parametrization above.

Goldman's theorem in \emph{Affine structures on surfaces and the twisted cubic cone} \cite[p.~84]{Goldman2025TwistedCubic} identifies this cone with the deformation space of marked complete affine structures on $T^2$. The cubic parametrization and equations appear on p.~86. Theorem 3.1 on p.~88 gives $\mathcal A^3=0$, and the Christoffel-symbol calculation on pp.~89--91 gives the same equations. In fact our coordinates are his
\[
 (U,X,Y,Z)=(\Gamma^2_{11},\Gamma^1_{11},\Gamma^2_{22},\Gamma^1_{22}).
\]
Thus the primitive calculation recovers the complete tensor cone and its defining ideal directly from the obstruction map and the trace criterion.

Restricting Theorem~\ref{thm:marked-parallel} to the complete locus identifies the germ of marked geodesically complete affine structures at the Euclidean two-torus with the germ of this cone. Goldman's classification gives the identification with marked complete affine two-tori over the whole cone.

Baues and Goldman give period coordinates in which the marked deformation space of complete affine two-tori is homeomorphic to $\mathbb R^2$ \cite[\S5, Theorem~5.2]{BaGo2005}. Their example at the end of \S5 illustrates the relation with \eqref{eq:goldman-twisted-cubic}. Consider the smooth family of developing maps
\[
 \Phi_r(x,y)=\bigl(x,y+\tfrac12 r x^2\bigr),\qquad r\in\mathbb R.
\]
Pulling back the standard connection by $\Phi_r$ gives $\nabla_{\partial_x}\partial_x=r\,\partial_y$, with all other Christoffel symbols zero. Thus the family describes the line $(U,X,Y,Z)=(r,0,0,0)$ on the cone. In the period coordinates of Baues and Goldman the same family is $r\mapsto(0,-\sqrt[3]{r})$. Its classifying map in those coordinates fails to be differentiable at the Euclidean structure $r=0$.

\clearpage
\appendix
\section{The Kuranishi equations for Euclidean affine three-manifolds}
\label{app:atlas}
Let \(M=V/\Gamma\) be a compact Euclidean affine three-manifold with
linear holonomy \(H\). Choose a basis \(e_1,e_2,e_3\) of \(V\). For an \(H\)-invariant
symmetric bilinear product \(\mu\), let \(A_i y=\mu(e_i,y)\). In the
polynomial ring on the coefficients of \(\mu\), put
\[
 I_H=\bigl( ([A_i,A_j])_{k\ell}:i<j,\ 1\leq k,\ell\leq 3\bigr),
 \qquad J_H=I_H+(\tr A_1,\tr A_2,\tr A_3).
\]
By Theorem~\ref{thm:euclidean-quadratic}, the real zeros of \(I_H\)
are the associative products, and the germ of this cone at zero is
the normalized Kuranishi base \eqref{eq:euclidean-base}.
Proposition~\ref{prop:euclidean-complete} identifies the real zeros of
\(J_H\) with the geodesically complete members of the family.
All these products are taken on the fixed space \(V\).

We use Wolf's notation for the ten Bieberbach types
\cite[Theorems 3.5.5 and 3.5.9, pp.~117--121]{Wolf}.
For each real holonomy representation, equivariance first determines
the possible structure constants. Substitution in the commutators then
gives the component dimensions in Section~\ref{sec:eight-holonomy} for the unrestricted base. Imposing the trace equations gives the following table. Its dimensions
are those of the irreducible components defined by the real radical
\(\sqrt[\R]{J_H}\). The last column gives the real points at which
this reduced algebraic set is singular.

\begin{center}
\begin{tabular}{@{}lcl@{}}
\toprule
Bieberbach type & Component dimensions & Singular real points\\
\midrule
\(\mathcal G_6\) & \(1,1,1\) & the origin\\
\(\mathcal B_3,\mathcal B_4\) & \(2\) & empty\\
\(\mathcal G_3,\mathcal G_4,\mathcal G_5\) & \(1\) & empty\\
\(\mathcal G_2\) & \(3,3\) & a two-dimensional quadric cone\\
\(\mathcal B_1,\mathcal B_2\) & \(3\) & the origin\\
\(\mathcal G_1\) & \(6\) & the products with \(\mu(V,\mu(V,V))=0\)\\
\bottomrule
\end{tabular}
\end{center}

The component decompositions can be checked in the polynomial ring \(\mathbb Q[\mathbf x]\). For ideals \(P,Q\)
of this ring one has
\[
 P\cap Q=\bigl(tP+(1-t)Q\bigr)\cap\mathbb Q[\mathbf x],
\]
where \(t\) is an additional variable. Indeed, evaluation at \(t=1\)
and \(t=0\) puts any element of the right side in both ideals.
Conversely, if \(f\in P\cap Q\), write \(f=tf+(1-t)f\).
A lexicographic Gr\"obner basis with \(t\) first therefore gives
generators of \(P\cap Q\) by retaining the polynomials free of \(t\).
Iteration gives the intersections below. To check equality with the
commutator ideal one reduces the generators of each ideal by a
Gr\"obner basis of the other in graded reverse lexicographic order. These equalities extend to \(\R\).

\subsection{Hantzsche--Wendt holonomy}\label{sec:hw}

For $\mathcal G_6$ take $S=\diag(1,-1,-1)$ and $T=\diag(-1,1,-1)$. The characters of
$e_1,e_2,e_3$ are $(+,-)$, $(-,+)$, and $(-,-)$, respectively. The square
of each character is trivial and does not occur in $V$, whereas the product
of two distinct characters is the third. Hence the invariant commutative
products have the form
\[
 e_i^2=0,\qquad e_2e_3=ae_1,\quad e_3e_1=be_2,\quad e_1e_2=ce_3.
\]
In the basis $(e_1,e_2,e_3)$,
\[
 A_1=\begin{pmatrix}0&0&0\\0&0&b\\0&c&0\end{pmatrix},\quad
 A_2=\begin{pmatrix}0&0&a\\0&0&0\\c&0&0\end{pmatrix},\quad
 A_3=\begin{pmatrix}0&a&0\\b&0&0\\0&0&0\end{pmatrix}.
\]
For example, the first commutator maps $e_1$ to $bc\,e_2$ and
$e_2$ to $-ac\,e_1$, while $[A_2,A_3]e_3=-ab\,e_2$. All other
entries are zero or multiples of the same three monomials. Thus
\[
 I_{\mathrm{HW}}=(ab,ac,bc)
              =(a,b)\cap(a,c)\cap(b,c).
\]
To check the intersection, it suffices to test monomials. Membership in all three coordinate
prime ideals is equivalent to divisibility by at least one of $ab,ac,bc$.
Thus the reduced base consists of the three coordinate axes. Away from their
common origin the localized ideal defines a smooth line. At the origin all
quadratic differentials vanish, so the tangent space has dimension three,
whereas the local dimension is one. It follows that
\[
                         \Sing S_{\mathrm{HW}}=\{0\}.
\]

Each $A_i$ has zero trace. Hence all three lines consist of complete
structures. On each axis the geodesics are polynomials of degree at
most two, since $V^3=0$. For instance, a first-order deformation with velocity $(1,1,0)$
has $a(t)b(t)=t^2+O(t^3)$ for every choice of its second-order
coefficients. It is obstructed at order two. The velocity $(1,0,0)$
extends to the family $(t,0,0)$.

\subsection{Nonorientable Klein-four holonomy}\label{sec:nonorient}

Take $S=\diag(1,-1,-1)$ and $T=\diag(1,1,-1)$. The vector $e_1$ is
invariant, and $e_2,e_3$ have distinct nontrivial characters whose product
does not occur in $V$. The invariant products are therefore
\[
 e_1^2=ae_1,\quad e_2^2=pe_1,\quad e_3^2=qe_1,\quad
 e_1e_2=be_2,\quad e_1e_3=ce_3,\quad e_2e_3=0.
\]
This representation occurs for both $\mathcal B_3$ and $\mathcal B_4$.
The multiplication matrices are
\[
 A_1=\diag(a,b,c),\quad
 A_2=\begin{pmatrix}0&p&0\\b&0&0\\0&0&0\end{pmatrix},\quad
 A_3=\begin{pmatrix}0&0&q\\0&0&0\\c&0&0\end{pmatrix}.
\]
The commutator equations give the ideal
\begin{equation}\label{eq:nonorientideal}
 I=(p(a-b),q(a-c),b(a-b),c(a-c),pc,qb).
\end{equation}
Its exact prime decomposition is
\begin{align*}
 I={}&(a,b,c)\cap(b,c,p,q)\cap(b-a,c,q)\\
    &\cap(b,c-a,p)\cap(b-a,c-a,p,q).
\end{align*}
The five components are the planes and lines
\begin{center}
\begin{tabular}{@{}lll@{}}\toprule
Component & Equations & Free coordinates\\\midrule
$P_N$ & $a=b=c=0$ & $p,q$\\
$L_0$ & $b=c=p=q=0$ & $a$\\
$P_b$ & $b=a,\ c=q=0$ & $a,p$\\
$P_c$ & $c=a,\ b=p=0$ & $a,q$\\
$L_1$ & $b=c=a,\ p=q=0$ & $a$\\\bottomrule
\end{tabular}
\end{center}
To see the real point decomposition directly, first suppose $a\ne0$. The
equations $b(a-b)=c(a-c)=0$ give $b,c\in\{0,a\}$. The four choices, with
the remaining equations in \eqref{eq:nonorientideal}, give $L_0,P_b,P_c,L_1$.
If $a=0$, the equations $b^2=c^2=0$ imply $b=c=0$ at real points, giving
$P_N$. The ideal decomposition records the scheme structure as well. The
intersections $P_N\cap P_b$ and $P_N\cap P_c$ are the $p$- and $q$-axes;
all other pairwise intersections are the origin. Since the components are
linear, the singular locus of the base is
\[
             \{a=b=c=0,\ pq=0\}.
\]
At a nonzero point of either axis two planes meet. At the origin all five
components meet, and the tangent space to the original equations has
dimension five.

Only $A_1$ can have nonzero trace, and $\tr A_1=a+b+c$. Its vanishing on
$L_0$ and $L_1$ leaves only the origin. On $P_b$ and $P_c$ it leaves,
respectively, the $p$- and $q$-axes, both contained in $P_N$. Hence the
complete real locus is
\[
                     S^{\mathrm{comp}}=P_N\simeq\R^2.
\]
It is a smooth plane, including at the origin, although the full Kuranishi
base is singular there. On $P_N$ products lie in $\R e_1$, and $e_1V=0$,
so $V^3=0$. The trace-equation ideal $I+(a+b+c)$ retains further
infinitesimal information. Its tangent space at the origin has dimension
four, while the reduced complete plane has tangent dimension two.

\subsection{Cyclic holonomy of orders three, four, and six}\label{sec:cyclic}

For $\mathcal G_3,\mathcal G_4,\mathcal G_5$ the orders are respectively $3,4,6$. Write $V=\R e_0\oplus W$, and identify the oriented Euclidean plane $W$
with $\C$ as a real vector space. A generator fixes $e_0$ and acts on $W$
by $z\mapsto\omega z$, where $\omega=\exp(2\pi i/m)$. For $m=3,4,6$,
an equivariant map $e_0W\to W$ is multiplication by $b+ic$, and an invariant
symmetric form $W\times W\to\R e_0$ is
$q\operatorname{Re}(z\overline w)e_0$. A further equivariant map
$W\times W\to W$ of the form $\gamma\overline z\,\overline w$ is allowed
exactly when $\overline\omega^2=\omega$, which among these orders means
$m=3$. Thus the order-four and order-six representations have the same
invariant product model in an orthonormal basis, while order three has two
additional real parameters.

\subsubsection{Orders four and six}

The invariant product is
\[
 e_0^2=ae_0,\qquad e_0z=(b+ic)z,\qquad
 zw=q\operatorname{Re}(z\overline w)e_0.
\]
In the real basis $(e_0,1,i)$ its multiplication matrices are
\[
 A_0=\begin{pmatrix}a&0&0\\0&b&-c\\0&c&b\end{pmatrix},\quad
 A_1=\begin{pmatrix}0&q&0\\b&0&0\\c&0&0\end{pmatrix},\quad
 A_2=\begin{pmatrix}0&0&q\\-c&0&0\\b&0&0\end{pmatrix}.
\]
A linearly independent set of quadratic generators is
\begin{equation}\label{eq:c46}
 I_{4,6}=(aq,bq,cq,ab-b^2+c^2,c(a-2b)).
\end{equation}
Indeed, on $W$ the operator $B=A_0|_W=bI+cJ$, where $Jz=iz$, satisfies $B^2=aB$,
giving the last two equations. The commutators involving $A_1,A_2$ give
$aq=bq=cq=0$.

The exact prime decomposition over $\R$ is
\begin{align}\label{eq:c46decomp}
 I_{4,6}={}&(q,b,c)\cap(q,b-a,c)\cap(a,b,c)\notag\\
          &\cap(q,a-2b,b^2+c^2).
\end{align}
The first three primes define the lines
\[
 L_0:\ q=b=c=0,\qquad
 L_1:\ q=c=0,\ b=a,\qquad
 L_q:\ a=b=c=0.
\]
The last prime has only the origin as a real point. Over $\C$ it splits
into the two lines $q=0$, $a=2b$, $c=\pm ib$. Thus there are five complex
line components and three nonzero real line components. They meet at the
origin, which is the singular point of both the original scheme and the
reduced real support.

The tangent spaces distinguish the equation ideal from the reduced real
support. Since $I_{4,6}$ has no linear generators, its tangent space at zero
is $\R^4$. The real radical is
\[
 \sqrt[\R]{I_{4,6}}=(c,aq,bq,b(b-a)),
\]
whose tangent space is the hyperplane $c=0$. Thus the direction $c\ne0$
is present in the tangent space to the original equations but is not the
velocity of a real solution curve. The trace is $a+2b$. Its vanishing on
the three nonzero real lines leaves only $L_q$, and hence
\[
                 S_{4,6}^{\mathrm{comp}}=L_q\simeq\R.
\]
On this line $W^2\subset\R e_0$ and $e_0V=0$. The same product equations
and complete locus therefore describe the order-four and order-six
representations.

\subsubsection{Order three}

Write $\gamma=u+iv$. The additional equivariant product gives
\[
 e_0^2=ae_0,\qquad e_0z=(b+ic)z,\qquad
 zw=q\operatorname{Re}(z\overline w)e_0+\gamma\overline z\,\overline w.
\]
In the basis $(e_0,e_1,e_2)=(e_0,1,i)$ this is
\begin{align*}
 e_1^2&=qe_0+ue_1+ve_2,&
 e_1e_2&=ve_1-ue_2,&
 e_2^2&=qe_0-ue_1-ve_2.
\end{align*}
The corresponding matrices are
\[
 A_0=\begin{pmatrix}a&0&0\\0&b&-c\\0&c&b\end{pmatrix},\quad
 A_1=\begin{pmatrix}0&q&0\\b&u&v\\c&v&-u\end{pmatrix},\quad
 A_2=\begin{pmatrix}0&0&q\\-c&v&-u\\b&-u&-v\end{pmatrix}.
\]
Put $r=u^2+v^2$. The commutator equations generate
\begin{equation}\label{eq:c3}
 I_3=(q(a-b),qc,ab-b^2+c^2,c(a-2b),cu,cv,bq-2r).
\end{equation}
Their exact decomposition over $\R$ is
\begin{align*}
 I_3&=P\cap Q\cap R_0,\\
 P&=(c,a-b,bq-2(u^2+v^2)),\\
 Q&=(b,c,q,u^2+v^2),\\
 R_0&=(q,u,v,a-2b,b^2+c^2).
\end{align*}
The component $P$ is a three-dimensional quadric cone. The prime $Q$
splits into two planes over $\C$ and has the $a$-axis as its real point
set. The prime $R_0$ splits into two complex lines and has only the origin
as a real point.

The real point set can be read from \eqref{eq:c3}. If $c\ne0$, then
$q=u=v=0$, $a=2b$, and $b^2+c^2=0$, which is impossible over $\R$.
Hence $c=0$. If $b\ne0$, the equations give $a=b$ and
$bq=2(u^2+v^2)$. If $b=0$, they give $u=v=0$ and $aq=0$. Therefore
the maximal components of the real point set are
\[
 X:\ c=0,\ a=b,\ bq=2(u^2+v^2),
 \qquad
 L:\ b=c=q=u=v=0.
\]
They meet only at the origin. The gradient of the quadric defining $X$
in its free variables $(b,q,u,v)$ is $(q,b,-4u,-4v)$, which vanishes
only at the origin. The real radical is
$P\cap(b,c,q,u,v)$, so the reduced real support $X\cup L$ is singular
only at zero.

The original equation scheme has a different real singular locus. At
each nonzero point of $L$, the two conjugate planes contained in $Q$ have
transverse equation $u^2+v^2=0$. The local algebraic dimension is two
and the tangent dimension is three. At nonzero points of $X$ the original
scheme is smooth of dimension three. Consequently,
\[
 \Sing(\Spec\R[a,q,b,c,u,v]/I_3)(\R)=L.
\]
The factor $Q$ contributes the transverse equation at every nonzero point of $L$.
Passing to the real radical replaces that equation by $u=v=0$.

Finally, the trace is $a+2b$. On $X$ its vanishing gives $a=b=0$ and
then $u=v=0$; on $L$ it leaves only the origin. The complete real locus is
\[
                    S_3^{\mathrm{comp}}=\{a=b=c=u=v=0\},
\]
the same smooth $q$-axis as for orders four and six. The trace-equation
ideal retains infinitesimal directions that are absent from this set of
actual complete real structures.

\subsection{The axial involution}\label{sec:axial}

For $\mathcal G_2$ write $V=\R e_0\oplus W$, where the generator
fixes $e_0$ and acts by $-1$ on the two-dimensional space $W$.
The product of two vectors of $W$ lies on the fixed line, and
multiplication by $e_0$ preserves both summands. Thus an invariant
commutative product is determined by
\[
 e_0^2=ae_0,\qquad e_0w=Bw,\qquad ww'=Q(w,w')e_0,
\]
where $a\in\R$, $B\in\End(W)$, and $Q\in\Sym^2W^*$. In a basis
$(e_1,e_2)$ of $W$, write
\[
 B=\begin{pmatrix}b&c\\d&f\end{pmatrix},\qquad
 Q=\begin{pmatrix}p&q\\q&r\end{pmatrix}.
\]
The eight coefficients give coordinates on $K^1=\Hom_H(\Sym^2 V,V)$. The multiplication
operators in the basis $(e_0,e_1,e_2)$ are
\[
 A_0=\begin{pmatrix}a&0&0\\0&b&c\\0&d&f\end{pmatrix},\quad
 A_1=\begin{pmatrix}0&p&q\\b&0&0\\d&0&0\end{pmatrix},\quad
 A_2=\begin{pmatrix}0&q&r\\c&0&0\\f&0&0\end{pmatrix}.
\]
Associativity for the triples $(e_0,e_0,w)$ and $(e_0,w,w')$
gives $B^2=aB$ and $QB=aQ$, respectively. For $x,y,z\in W$ it
gives $Q(x,y)Bz=Q(y,z)Bx$. In coordinates these identities read
\begin{align}
 b^2+cd-ab&=0,&c(b+f-a)&=0,\notag\\
 d(b+f-a)&=0,&f^2+cd-af&=0,\notag\\
 p(b-a)+qd&=0,&pc+q(f-a)&=0,\notag\\
 q(b-a)+rd&=0,&qc+r(f-a)&=0,\label{eq:axialquadrics}\\
 cp-bq&=0,&fp-dq&=0,\notag\\
 cq-br&=0,&fq-dr&=0.\notag
\end{align}
Let $I_{\mathrm{ax}}$ be the ideal of their left-hand sides. They
span an eleven-dimensional space of quadrics. In fact, subtracting
the first entry of the fourth row from the second entry of the third
row gives the sum of $cp-bq$ and $fq-dr$.

\subsubsection{Components of the base}
When $a\ne0$, the equation $B^2=aB$ makes $B/a$ a projection. If $B=0$, the identity
$QB=aQ$ gives $Q=0$. If $B=aI$, the identity on $W^3$ gives
$Q(x,y)z=Q(y,z)x$. Taking $x,z$ independent shows that $Q=0$
in this case as well. These solutions give the two lines $L_0$ and
$L_2$ defined by $Q=0$ and $B=0$ or $B=aI$, respectively.

Suppose now that $B$ has rank one and write $B=u\ell$ with
$0\ne u\in W$ and $0\ne\ell\in W^*$. From $B^2=aB$ we get
$a=\ell(u)$. In the identity $Q(x,y)\ell(z)=Q(y,z)\ell(x)$
choose $z$ with $\ell(z)=1$. Symmetry of $Q$ then gives
$Q=s\ell^2$ for some scalar $s$. Conversely these expressions
satisfy all of \eqref{eq:axialquadrics}. This includes $a=0$ and
$B\ne0$, since a nonzero square-zero endomorphism of $W$ has rank
one. The closure $X$ of the rank-one solutions therefore has the
parametrization
\[
 B=u\ell,\qquad Q=s\ell^2,\qquad a=\ell(u).
\]
At $a=B=0$ the equations also admit arbitrary $Q$. These solutions
form a linear space $N$ of dimension three, of which only the forms
of rank at most one belong to $X$.

The four components have the following prime ideals, where $I_2(M)$
denotes the ideal of the $2\times2$ minors of a matrix $M$:
\begin{align*}
 I(L_0)&=(p,q,r,b,c,d,f),&
 I(L_2)&=(p,q,r,b-a,c,d,f-a),\\
 I(N)&=(a,b,c,d,f),&
 I(X)&=(a-b-f)+I_2\begin{pmatrix}b&d&p&q\\c&f&q&r\end{pmatrix}.
\end{align*}
The parametrization identifies $X$ as the affine cone over the
rational normal scroll $S(1,1,2)$, with the displayed minors as its
defining ideal. Indeed, for $\ell=(\ell_1,\ell_2)$ the two rows of
the matrix are $\ell_1$ and $\ell_2$ times the same row
$(u_1,u_2,s\ell_1,s\ell_2)$. On the chart $\ell_i\ne0$ one can
normalize $\ell_i=1$, leaving its other coordinate, the two
coordinates of $u$, and $s$. These charts describe all nonzero points
of $X$ and give its dimension four and its smoothness off the vertex.
All four components have Zariski-dense real points.

At the level of ideals the decomposition is
\[
 I_{\mathrm{ax}}= I(L_0)\cap I(L_2)\cap I(N)\cap I(X).
\]
One obtains this equality by eliminating an auxiliary variable from
the successive intersections of the four displayed ideals and reducing
the resulting generators against \eqref{eq:axialquadrics} in both
directions. In this calculation the six minors defining $I(X)$ are
$bf-cd$, $pr-q^2$, $cp-bq$, $fp-dq$, $cq-br$, and $fq-dr$, up to
sign. In particular $I_{\mathrm{ax}}$ is radical.

Each line meets the other components only at the origin. The remaining
intersection is
\[
 D=X\cap N=\{a=B=0,\ pr-q^2=0\},\qquad \dim D=2.
\]
Since each component is smooth outside $D$, and two components meet at
every point of $D$, the singular real locus is $D$. At a point of $N$
with $Q$ of rank two the tangent space has dimension three. For $Q$
of rank one, linearization of \eqref{eq:axialquadrics} at $a=B=0$
gives dimension five, while the local dimension is four. On $X$ with
$B\ne0$ the tangent dimension is four, and at the origin it is eight.

\subsubsection{Complete products}
Proposition~\ref{prop:euclidean-complete} gives a single trace
condition, $a+b+f=0$. It holds throughout $N$. On $L_0$ and $L_2$
the trace is $a$ and $3a$, respectively. On $X$ it is $2a$, since
$a=b+f$. Hence the reduced real-algebraic support of the complete
locus is $N\cup Y$, where
\[
 Y=\{a=0,\ B=u\ell,\ Q=s\ell^2,\ \ell(u)=0\}.
\]
If $\ell=(\ell_1,\ell_2)\ne0$, write $u=h(-\ell_2,\ell_1)$. The
coefficients of $B$ and $Q$ are then two scalar multiples, up to
fixed signs and order, of the three quadrics
$\ell_1^2,\ell_1\ell_2,\ell_2^2$. Thus $Y$ is the cone over
$S(2,2)$, of dimension three and smooth away from the vertex.
It meets the three-plane $N$ along $D$, so the singular locus of the
reduced complete union is $D$. The trace equation itself gives the
ideal $I_{\mathrm{ax}}+(a+b+f)$.

The two components can also be distinguished by their products. On $N$
we have $W^2\subset\R e_0$ and $e_0V=0$, hence $V^3=0$. On $Y$ a
product can have $V^3\ne0$. For example, take $Be_2=e_1$, $Be_1=0$,
and $Q(e_2,e_2)=1$, with its other entries zero. Then $e_2^2=e_0$
and $e_2^3=e_1$. The algebra has $V^4=0$, and the geodesic with
initial velocity $e_2$ has a nonzero cubic term.

\subsection{Reflection holonomy}\label{sec:reflection}

For $\mathcal B_1$ and $\mathcal B_2$ the generator acts by $+1$ on
$U=\langle e_1,e_2\rangle$ and by $-1$ on $\R t$. An invariant
product on $V=U\oplus\R t$ is determined by the even product $B$ on
$U$, a linear form $\lambda\in U^*$, and a vector $v\in U$, by
\[
 xy=B(x,y),\qquad xt=\lambda(x)t,\qquad t^2=v
 \qquad(x,y\in U).
\]
Applying associativity first to three vectors of $U$, then to triples
containing one or two copies of $t$, gives
\begin{equation}\label{eq:reflectionintrinsic}
 B\text{ is associative},\qquad
 \lambda(B(x,y))=\lambda(x)\lambda(y),\qquad
 B(x,v)=\lambda(x)v .
\end{equation}
Thus $\lambda$ is a possibly zero character of $(U,B)$ and $v$ lies
in the corresponding simultaneous eigenspace. The triple $(t,t,t)$
satisfies associativity for every value of $\lambda(v)$.

Use coordinates
\begin{align*}
 e_1^2&=ae_1+be_2,& e_1e_2&=ce_1+de_2,& e_2^2&=ee_1+fe_2,\\
 \lambda(e_1)&=l,& \lambda(e_2)&=m,& v&=pe_1+qe_2.
\end{align*}
Here $e$ is the coefficient of $e_1$ in $e_2^2$. In the basis
$(e_1,e_2,t)$ the multiplication matrices are
\[
 A_1=\begin{pmatrix}a&c&0\\b&d&0\\0&0&l\end{pmatrix},\quad
 A_2=\begin{pmatrix}c&e&0\\d&f&0\\0&0&m\end{pmatrix},\quad
 A_t=\begin{pmatrix}0&0&p\\0&0&q\\l&m&0\end{pmatrix}.
\]
Denote the obstruction ideal in these ten variables by $I$. Its ten
linearly independent quadratic generators are the left-hand sides of
\begin{align}
 cd-be&=0,&ae-c^2+cf-de&=0,&ad-bc+bf-d^2&=0,\notag\\
 al+bm-l^2&=0,&cl+dm-lm&=0,&el+fm-m^2&=0,\label{eq:reflectionideal}\\
 ap+cq-lp&=0,&bp+dq-lq&=0,\notag\\
 cp+eq-mp&=0,&dp+fq-mq&=0.\notag
\end{align}
The rows express the three conditions in \eqref{eq:reflectionintrinsic}
in the same order.

\subsubsection{Components and their singular points}
Putting $\lambda=v=0$ leaves the component $C_0$ of associative laws
on $U$. Its ideal is
\[
 I(C_0)=(l,m,p,q,cd-be,ae-c^2+cf-de,ad-bc+bf-d^2).
\]
The last three generators are, up to signs, the maximal minors of
$\left(\begin{smallmatrix}b&d-a&-c\\d&f-c&-e\end{smallmatrix}\right)$.
Since its entries are independent linear coordinates, this identifies
$C_0$ with the rank-at-most-one locus of a general $2\times3$ matrix.
It is irreducible of dimension four and smooth away from zero.

For $\lambda\ne0$ choose a basis $(u,w)$ of $U$ with
$\lambda(u)=1$ and $\lambda(w)=0$. The character condition gives
\[
 u^2=u+\alpha w,\qquad uw=\beta w,\qquad w^2=\gamma w .
\]
The remaining associativity equation is
\begin{equation}\label{eq:refquad}
 \alpha\gamma=\beta(\beta-1).
\end{equation}
This is a smooth irreducible quadric surface. Its gradient is
$(\gamma,1-2\beta,\alpha)$, which has no zero on the surface.
Writing $v=hu+kw$, the last equation of
\eqref{eq:reflectionintrinsic} becomes
\[
 \begin{pmatrix}\alpha&\beta-1\\\beta&\gamma\end{pmatrix}
 \begin{pmatrix}h\\ k\end{pmatrix}=0.
\]
By \eqref{eq:refquad} this matrix has determinant zero. It has rank
one everywhere since $\beta$ and $\beta-1$ cannot vanish together.
The permissible vectors $v$ therefore form a line bundle over the
quadric for each $\lambda$. An adapted basis can be chosen
algebraically on either chart $l\ne0$ or $m\ne0$ in $U^*$. Varying
$\lambda$ gives a smooth irreducible locus of dimension $2+2+1=5$.
Write $C_1$ for its closure.

To describe the closure at $\lambda=0$, put $L_x^By=B(x,y)$ and
expand $\det(L^B_x-\lambda(x)I)$ as a quadratic form in $x$.
The coefficients of $x_1^2,x_2^2,x_1x_2$, respectively, are
\begin{align*}
 D_1&=(a-l)(d-l)-bc,\\
 D_2&=(c-m)(f-m)-de,\\
 D_{12}&=(a-l)(f-m)+(c-m)(d-l)-be-cd .
\end{align*}
The component ideals satisfy
\begin{equation}\label{eq:reflectiondecomp}
 I(C_1)=I+(D_1,D_2,D_{12}),\qquad I=I(C_0)\cap I(C_1).
\end{equation}
For the first equality, elimination of $z$ from $I+(1-zl)$ gives
$I:l^\infty=I+(D_1,D_2,D_{12})$. This is the closure of the
smooth irreducible chart $l\ne0$ with its reduced structure, so
$I(C_1)$ is prime. For the second equality, elimination of $z$ from
$zI(C_0)+(1-z)I(C_1)$ gives the ideal generated by
\eqref{eq:reflectionideal}. Both computations are over the rationals
and extend to the real coefficient ring. In particular the original
ideal $I$ is radical.

At $\lambda=0$, \eqref{eq:reflectionintrinsic} requires
$v\in\Ann(B)$, where $\Ann(B)=\{y\in U:L^B_xy=0\text{ for all }x\}$.
The three additional equations of $C_1$ say that every $L^B_x$ is
singular. For a commuting family of endomorphisms of a real plane,
with all linear combinations singular, this is equivalent to having
a nonzero common kernel. Indeed, if some $L$ has rank one and nonzero
trace, all members preserve its two distinct eigenspaces.
The identity $\det(L+sL')=0$ for all $s$ forces $L'$ to vanish on
$\ker L$. Otherwise all members are nilpotent. Taking a nonzero one
in Jordan form, every commuting nilpotent matrix is a scalar multiple
of it. For the zero family the common kernel is the whole plane.

It follows that the two components meet along
\[
 D=C_0\cap C_1=\{\lambda=v=0,\ \Ann(B)\ne0\}.
\]
For a nonzero $B$ on $D$, its annihilator is a line $L$ and $B$ is
given by a nonzero linear map $\Sym^2(U/L)\to U$. Every such map is
associative, as is seen by choosing a lift $u$ of a generator of
$U/L$ and a generator $w$ of $L$. There is only one possibly
nonzero product, $u^2$. Hence $\dim D=1+2=3$. If $u^2$ has nonzero
image in $U/L$, the basis can be chosen with $u^2=u$. Otherwise one
can take $u^2=w$. In both cases $uw=w^2=0$.

Linearization of \eqref{eq:reflectionideal} and
\eqref{eq:reflectiondecomp} at these two laws gives the following
tangent dimensions. When $v\in\Ann(B)$ is nonzero it is a multiple
of $w$. In the table $S_{\mathrm{ref}}$ denotes the scheme defined
by $I$.
\[
 \begin{array}{l|cc}
  \lambda=0 & \dim T C_1 & \dim T S_{\mathrm{ref}}\\ \hline
  B\ne0,\ \Ann(B)\ne0,\ v\ne0 &5&5\\
  B\ne0,\ \Ann(B)\ne0,\ v=0   &5&6\\
  B=0,\ v\ne0                  &6&6\\
  B=0,\ v=0                     &10&10
 \end{array}
\]
For example, with $B=0$ and $v=e_1$, the four independent linear
equations are $\delta a=\delta l$, $\delta b=0$, $\delta c=\delta m$,
and $\delta d=0$. When $\lambda\ne0$ the locus is the smooth chart
of dimension five. At a point of $C_0$ with $\Ann(B)=0$ only $C_0$
passes through the point, and its tangent dimension is four. Thus
\begin{equation}\label{eq:refsing}
 \Sing(S_{\mathrm{ref}})(\R)=D\ \cup\ \{B=\lambda=0,\ v\in U\}.
\end{equation}
Both components contain a Zariski-dense set of real points, so
\eqref{eq:refsing} applies also to the reduced real-algebraic support.

\subsubsection{Complete products}
By Proposition~\ref{prop:euclidean-complete}, completeness is equivalent
to $a+d+l=c+f+m=0$, or equivalently to nilpotence of the product on $V$.
For a nilpotent product each $A_x$ is nilpotent. Taking $x\in U$
shows that its eigenvalue $\lambda(x)$ on $\R t$ vanishes.
Consequently $B$ is nilpotent and $v\in\Ann(B)$. Conversely a
nilpotent law $B$ on the plane has $U^3=0$. Together with
$Ut=0$ and $t^2\in\Ann(B)$ this gives $V^3=0$.

If $B\ne0$, its image and its annihilator are the same line $\R u$.
Choose a linear form $\ell$ with kernel $\R u$. Then
$B=k u\otimes\ell^2$ and $v=z u$. When $B=0$, any $v$ is allowed.
The reduced complete locus is therefore an irreducible cone of
dimension three, with two scalar parameters over the projective line
of choices of $\R u$. Explicitly, set $l=m=0$, $a=-d$, $c=-f$.
In the remaining coordinates its ideal has the generators
\begin{align}\label{eq:refcomplete}
 be+df&=0,& bf-d^2&=0,& de+f^2&=0,\\
 bp+dq&=0,& dp+fq&=0,& eq-fp&=0.\notag
\end{align}
To see this, take $u=(s,t')$ and $\ell=(-t',s)$. Then
$(e,f,-d,b)=k(s^3,s^2t',s{t'}^2,{t'}^3)$ and
$(p,q)=z(s,t')$. Equations \eqref{eq:refcomplete} are the six
maximal minors of
$\left(\begin{smallmatrix}e&f&-d&p\\f&-d&b&q\end{smallmatrix}\right)$,
the defining matrix of the scroll $S(3,1)$. The cone is smooth off
the vertex, where its tangent space has dimension six.

The original trace ideal is $J=I+(a+d+l,c+f+m)$. Reduction of
$l^3,l^2m,lm^2,m^3$ modulo a Gr\"obner basis of $J$ gives zero in
each case, while $l$ and $m$ have nonzero residues. Thus the character
coordinates vanish at every complete real product and survive as
nilpotents in the trace presentation.

\subsection{The three-torus}
\label{sec:torus}

For $\mathcal G_1$ the linear holonomy is trivial. Every constant symmetric
tensor is therefore allowed, and the normalized parameter space is the space
of commutative associative products on the fixed vector space $V=\R^3$.
Write $S_{\mathrm{tor}}$ for the scheme of these laws in $\Hom(\Sym^2 V,V)$ and $\mathcal O_\mu$ for the orbit of a law $\mu$ under change of basis.

\subsubsection{The associativity ideal}
Use the six products
\[
 a=e_1^2,\quad b=e_1e_2,\quad c=e_1e_3,\quad
 d=e_2^2,\quad e=e_2e_3,\quad f=e_3^2
\]
as structure vectors in $V$. Thus $a=(a_1,a_2,a_3)^T$, and similarly for
the other five vectors. The multiplication operators in this basis are
\[
 A_1=[a\ b\ c],\qquad A_2=[b\ d\ e],\qquad A_3=[c\ e\ f].
\]
Commutativity is built into these matrices. Associativity is equivalent to
their pairwise commutation, so the original equation ideal is
\begin{equation}\label{eq:torusideal}
 I_{\mathrm{tor}}=(\text{all entries of }[A_1,A_2],
 [A_1,A_3],[A_2,A_3]).
\end{equation}
The twenty-seven scalar entries are the components of
\begin{align*}
 A_1b-A_2a,&\quad A_1d-A_2b,\quad A_1e-A_2c,\\
 A_1c-A_3a,&\quad A_1e-A_3b,\quad A_1f-A_3c,\\
 A_2c-A_3b,&\quad A_2e-A_3d,\quad A_2f-A_3e.
\end{align*}
Their linear span has dimension $21$, so this is a redundant generating set.
For instance, the first component of $A_1d-A_2b$ is
\[
 a_1d_1+b_1d_2+c_1d_3-b_1^2-d_1b_2-e_1b_3.
\]
The commutators give the full associativity equations, with no higher-order
terms. By Proposition~\ref{prop:euclidean-complete}, the complete products
are cut out by $I_{\mathrm{tor}}$ and the three trace equations
\begin{equation}\label{eq:torustraces}
 a_1+b_2+c_3=0,\qquad b_1+d_2+e_3=0,\qquad
 c_1+e_2+f_3=0.
\end{equation}

\subsubsection{Algebra types and the singular locus}
Over $\C$, the variety of three-dimensional commutative associative laws is
irreducible, with dense orbit the semisimple algebra $\C^3$; see
Kaygorodov--Khrypchenko--P\'aez-Guill\'an
\cite[\S1.4 and \S1.4.3, pp.~200--201]{Survey}. The ground-field convention
is stated on p.~187 of that survey. The orbit has dimension $9$, since its
automorphism group is finite. The real orbit of $\R^3$ is Zariski dense in
the complex variety: its orbit map is defined over $\R$, and
$\GL_3(\R)$ is Zariski dense in $\GL_3(\C)$. It follows that the reduced
real-algebraic support is irreducible of dimension $9$. The algebra $\R\oplus\C$ has a second open orbit in the ordinary real
topology. Thus the $\R^3$ orbit is Zariski dense and misses an open set
of real products.

We do not assume that the eighteen-variable ideal $I_{\mathrm{tor}}$ is
radical. The singularity test below uses the dimension $9$ of its reduced
support and the tangent dimensions of the displayed equation ideal.

We list the real algebra types in order to apply that test at every real
point. The Kuranishi parameter space remains unquotiented by changes of basis.
Every finite-dimensional commutative associative real algebra $A$, possibly
without a unit, is a direct sum of a unital algebra and a nilpotent algebra.
Indeed, adjoin a unit and decompose the resulting finite-dimensional
commutative Artinian algebra into local factors by its orthogonal idempotents.
The augmentation to $\R$ selects one local factor. Its kernel in that factor
is the nilpotent maximal ideal, while the other factors lie in $A$ as unital
algebras. This gives the asserted splitting.

A three-dimensional unital local algebra with residue field $\R$ has
a two-dimensional maximal ideal $\mathfrak m$. If $\mathfrak m^2=0$ it
is $\R[x,y]/(x,y)^2$. Otherwise a lift of a basis of
$\mathfrak m/\mathfrak m^2$ generates the ideal and the algebra is
$\R[t]/(t^3)$. A local factor with residue field $\C$ has even real
dimension, since the successive quotients of its maximal ideal
filtration are complex vector spaces. In the dimensions under
consideration it is therefore $\C$. The two-dimensional unital algebras are
$\R^2$, $\C$, and the dual numbers $D=\R[\varepsilon]/(\varepsilon^2)$.
For a nilpotent algebra $A$ of dimension three, there are three cases.
If $\dim A^2=2$, then $A/A^2$ is one-dimensional, and a lift $x$ of its
generator gives the basis $x,x^2,x^3$ with $x^4=0$. If $\dim A^2=1$,
then $A^3=0$, and multiplication is a nonzero symmetric form on
$A/A^2$ with values in $A^2$. Up to change of basis and rescaling the
output line, this form has rank one, definite rank two, or indefinite rank
two. If $A^2=0$, the product vanishes. Table~\ref{tab:torus-laws}
lists the resulting fifteen isomorphism types. Here $Z_k$ denotes the $k$-dimensional zero
algebra and $N_2$ has basis $(x,y)$ with $x^2=y$. Direct sums have zero
cross-products, and unlisted products in the nilpotent laws vanish.

\begin{table}[tbp]
\centering
\caption{Real algebra laws of dimension three and their tangent and orbit dimensions.}
\label{tab:torus-laws}
\begin{tabular}{@{}p{88mm}rr@{}}
\toprule
Real algebra type $\mu$ & $\dim T_\mu S_{\mathrm{tor}}$ & $\dim\mathcal O_\mu$\\
\midrule
$\R^3$ &9&9\\
$\R\oplus\C$ &9&9\\
$D\oplus\R$ &9&8\\
$\R[t]/(t^3)$ &9&7\\
$\R[x,y]/(x,y)^2$ &9&5\\
\midrule
$\R^2\oplus Z_1$ &9&8\\
$\C\oplus Z_1$ &9&8\\
$D\oplus Z_1$ &9&7\\
$\R\oplus N_2$ &9&7\\
$\R\oplus Z_2$ &11&5\\
\midrule
$F$: $e_1^2=e_2,\ e_1e_2=e_3$ &9&6\\
$N_+$: $e_1^2=e_3,\ e_2^2=e_3$ &9&5\\
$N_-$: $e_1^2=e_3,\ e_2^2=-e_3$ &9&5\\
$N_1$: $e_1^2=e_3$ &11&4\\
$Z_3$ &18&0\\
\bottomrule
\end{tabular}
\end{table}
To obtain the middle column of Table~\ref{tab:torus-laws}, let $\nu$ be a symmetric bilinear map
and put $B_i=\nu(e_i,-)$. The coefficient of $t$ in
$[A_i+tB_i,A_j+tB_j]$ is
\[
 [B_i,A_j]+[A_i,B_j].
\]
The nullity of these equations for $i<j$ gives $\dim T_\mu S_{\mathrm{tor}}$.
For the last column one takes the rank of the infinitesimal change-of-basis map
\begin{equation}\label{eq:app-orbit-action}
 B\longmapsto B\mu-\mu(B\,\cdot,\cdot)-\mu(\cdot,B\,\cdot),
 \qquad B\in\End(V).
\end{equation}
The structure constants in the table are rational, so ordinary row reduction
over $\mathbb Q$ gives both columns.

At $Z_3$ all first derivatives of the quadratic equations vanish, so the
tangent dimension is $18$. At $\R^3$ the linearized equations are precisely
the infinitesimal changes of basis, and the tangent dimension is $9$. At
$\R\oplus Z_2$, let $e$ be its nonzero idempotent. The derivative in $x$
of $\mu(x,x)-x$ at $e$ is $2A_e-I$, which is invertible since $A_e$ is
a projection. The implicit function theorem therefore gives a unique
nearby idempotent $e'$ for each nearby law. For an associative law
$A_{e'}$ is again a projection of rank one. Its image $\R e'$ and its
kernel $W'$ are ideals with zero cross-products. Conversely, a vector
$e'$ near $e$, a complementary plane $W'$, and an associative product
on $W'$ recover the law. Local coordinates for the vector and plane
give $3+2$ parameters. The laws on the plane form the determinantal
cone of Section~\ref{sec:reflection}, of dimension four and tangent
dimension six at zero. The product description gives local dimension
nine and tangent dimension eleven.

The irreducible complex support has local dimension nine at every closed
point. Comparing this dimension with the tangent column shows that the real
points singular for the original equations are exactly the types
$\R\oplus Z_2$, $N_1$, and $Z_3$. They are characterized by
\begin{equation}\label{eq:torussing}
 \Sing(S_{\mathrm{tor}})(\R)
 =\{\mu=v\otimes\ell^2:\ v\in V,\ \ell\in V^*\}.
\end{equation}
Each product on the right is associative, since
$(xy)z=\ell(x)\ell(y)\ell(z)\ell(v)v=x(yz)$. If $\ell(v)\ne0$,
the algebra is $\R\oplus Z_2$. If $\ell(v)=0$ and $\mu\ne0$, it is $N_1$.
The scaling redundancy in $(v,\ell)$ gives dimension $3+3-1=5$.

The reduced support has the same singular real locus. At $\R\oplus Z_2$,
the plane factor in the preceding product description is reduced and singular
at its vertex. Varying $v$ with $\ell$ fixed in \eqref{eq:torussing} shows that the closure
of the $\R\oplus Z_2$ orbit contains $N_1$ and $Z_3$. Closedness of the
algebraic singular locus gives singularity at both types. At every other real
point, the original equation scheme is regular by the tangent-dimension
test and hence agrees locally with its reduction. 

\subsubsection{The complete locus}
By the trace criterion, a real product is complete precisely when the three
traces in \eqref{eq:torustraces} vanish. The complete products are the five nilpotent types in Table~\ref{tab:torus-laws}. Their reduced real-algebraic support is
irreducible of dimension $6$, with dense complex orbit that of $F$, the
algebra $x\R[x]/(x^4)$. To see this, first note that the orbit of $F$ has
dimension $6$. For $t\ne0$, the moving basis
\[
 E_1=t e_1,\qquad E_2=e_2,\qquad E_3=t e_3
\]
gives $E_1^2=t^2E_2$, $E_1E_2=E_3$, with all other products zero. At $t=0$
this tends to the indefinite rank-two product, expressed in an off-diagonal
basis. Over $\C$ the definite and indefinite rank-two forms are equivalent.
Scaling one direction gives the rank-one law, and scaling the product gives
the zero law. The classification above then places every complex nilpotent
law in the Zariski closure of the orbit of $F$. Since the real orbit of $F$
is Zariski dense in its complex orbit closure, the same closure statement
holds over $\R$.

To determine which of the rank-two laws occur as ordinary real limits of $F$,
we examine the trace equations near each of them.
The tangent dimensions for the original trace presentation
$J_{\mathrm{tor}}=I_{\mathrm{tor}}+(\tr A_1,\tr A_2,\tr A_3)$ are
\[
 \begin{array}{c|rrrrr}
 \text{type}&F&N_+&N_-&N_1&Z_3\\\hline
 \text{tangent dimension}&6&7&7&8&15
 \end{array}
\]
At $F$ the complete scheme is regular of dimension $6$. At $N_\pm$ the
linearized equations do not determine the full local structure, so we give
the exact analytic equations.

\subsubsection{Local equations at the rank-two laws}
\begin{proposition}\label{prop:torus-transverse-germ}
For $\sigma=\pm1$, let $\mu_\sigma$ denote the law with $e_1^2=e_3$,
$e_2^2=\sigma e_3$ and all remaining products zero. The real-analytic
germ defined by $J_{\mathrm{tor}}$ at $\mu_\sigma$ is isomorphic to
\begin{equation}\label{eq:fullnode}
 (\R^5,0)\times\bigl(\{U^2+\sigma W^2=0\},0\bigr),
\end{equation}
where the second factor is defined by the displayed equation ideal.
\end{proposition}

\begin{proof}
Consider the affine two-plane of trace-zero symmetric products
\begin{align}\label{eq:nilslice}
 e_1^2&=e_3-Ue_1-\sigma W e_2,\notag\\
 e_1e_2&=-W e_1+Ue_2,\\
 e_2^2&=\sigma e_3+\sigma Ue_1+W e_2,\qquad e_3V=0.\notag
\end{align}
On this plane the $e_2$ coefficient of $(e_1^2)e_2-e_1(e_1e_2)$ is
$-2(U^2+\sigma W^2)$. The commutator entries computed below show that
the restricted ideal is generated by the left side of
\begin{equation}\label{eq:node}
 U^2+\sigma W^2=0.
\end{equation}

For a general law write $R_{ij}^{k\ell}=([A_i,A_j])_{k\ell}$ and
$T_i=\tr A_i$. Consider the following element of $J_{\mathrm{tor}}$:
\begin{equation}\label{eq:node-certificate}
 F_\sigma=\frac16\bigl(-2\sigma R_{12}^{12}+R_{12}^{21}
                       +R_{13}^{31}+T_3\bigr).
\end{equation}
In the structure-vector notation of \eqref{eq:torusideal},
\[
 dR_{12}^{12}=\sigma\,dc_1,\quad dR_{12}^{21}=-de_2,\quad
 dR_{13}^{31}=dc_1-df_3,\quad dT_3=dc_1+de_2+df_3
\]
at $\mu_\sigma$. Hence $dF_\sigma|_{\mu_\sigma}=0$. On
\eqref{eq:nilslice}, the only nonzero commutator entries are
\[
 R_{12}^{12}=-2\sigma(U^2+\sigma W^2),\qquad
 R_{12}^{21}=2(U^2+\sigma W^2),
\]
and all traces vanish. Thus $F_\sigma$ restricts to
$U^2+\sigma W^2$.

The following eleven equations,
\[
 R_{12}^{11},R_{12}^{12},R_{12}^{21},R_{12}^{22},R_{12}^{31},
 R_{12}^{32},R_{13}^{11},R_{13}^{21},R_{13}^{31},T_1,T_2,
\]
have Jacobian determinant $-1$ with respect to
\[
 a_1,a_2,b_1,b_2,c_1,c_2,e_1,e_2,f_1,f_2,f_3
\]
at either base law. They are independent normal equations. The kernel of the
full Jacobian has dimension seven and is spanned by the two slice directions
and the five infinitesimal basis-change directions. For the action \eqref{eq:app-orbit-action}, the images of the five matrix units $E_{11},E_{12},E_{13},E_{22},E_{23}$, followed by the
$U,W$ directions and the eleven normal coordinate directions, have
determinant $-4$ for $\sigma=1$ and $4$ for $\sigma=-1$ in the ambient
coordinate order
\[
 (a_1,a_2,a_3,b_1,b_2,b_3,c_1,c_2,c_3,
   d_1,d_2,d_3,e_1,e_2,e_3,f_1,f_2,f_3).
\]

Replace $R_{12}^{12}$ among the normal equations by
$R_{12}^{12}+2\sigma F_\sigma$ and $R_{12}^{21}$ by
$R_{12}^{21}-2F_\sigma$. Since $dF_\sigma|_{\mu_\sigma}=0$, the normal
differentials do not change. The modified normal equations vanish
identically on the slice. In the affine subspace formed by the slice and the
eleven normal directions, the implicit function theorem therefore solves
the normal variables uniquely as zero. The remaining equations restrict to
multiples of \eqref{eq:node}, and \eqref{eq:node-certificate} shows that
they generate its principal ideal. Restoring the five orbit directions by
the local change-of-basis action proves \eqref{eq:fullnode}, since the
associativity and trace ideals are invariant under this action.
\end{proof}

When $\sigma=-1$, equation \eqref{eq:node} factors as
$(U-W)(U+W)=0$. It gives two smooth six-dimensional real branches meeting
along the five-dimensional orbit of $N_-$. On both transverse lines, \eqref{eq:nilslice} gives
$e_1^3=-Ue_3$ when $U^2=W^2$. Hence every point off the intersection
has a nonzero cube and is of type $F$.

When $\sigma=1$, the real point set of \eqref{eq:node} is $U=W=0$. Thus the
real points form a smooth five-dimensional orbit, although the equation
scheme has local dimension $6$ and tangent dimension $7$. Over $\C$ the
transverse equation has the two branches $U=\pm iW$, which meet at the transverse origin.

To pass from the trace equations to the global reduced real-algebraic
support, recall that its complexification is the reduced nilpotent
variety: the real $F$ orbit is Zariski dense in the complex orbit
closure. At either rank-two law the complexified transverse polynomial
has two distinct linear factors. Its local analytic ring is already
reduced, so reduction preserves the algebraic singularity at both
laws. At $N_+$ the ideal of the \emph{local real points} in the
transverse plane is instead $(U,W)$.

The algebraic singular locus is closed and contains both rank-two
orbits. Their closures contain $N_1$ and the zero law. The only
remaining complete type is $F$, where the trace equations are regular.
For the reduced real-algebraic support this gives
\begin{equation}\label{eq:toruscompsing}
 \Sing(S_{\mathrm{tor}}^{\mathrm{comp}})(\R)
       =\{\mu:V^3=0\},\qquad \dim\{V^3=0\}=5,
\end{equation}
inside the complete locus. Indeed a rank-two product is determined
by its output line $L\subset V$ and a nondegenerate element of
$\Hom(\Sym^2(V/L),L)$, giving $2+3=5$ parameters. Products of rank one
and zero belong to its closure. Thus $N_\pm$ are singular points of the
complete locus lying in the smooth part of the full Kuranishi base.

\medskip
\noindent\textbf{Acknowledgments:} This study was funded by the National Key R \& D Program of China (Grant No. 2024YFA1013201) and the Science and Technology Research Program of Chongqing Municipal Education Commission (Grant No. KJZD-K202301110). The authors used ChatGPT 6 Astra to draft and revise text, to develop and check proofs, and to compare the paper's statements about the cited literature with the sources. The authors reviewed and verified all such output and take full responsibility for the content of this paper.

\clearpage
\phantomsection


\addcontentsline{toc}{section}{\refname}
\begin{thebibliography}{10}

\bibitem{Baues2008Cryst}
O.~Baues.
\newblock Deformation spaces for affine crystallographic groups.
\newblock \href{https://arxiv.org/abs/0809.0829}{arXiv:0809.0829}, 2008.

\bibitem{Baues2010Prehomogeneous}
O.~Baues.
\newblock Prehomogeneous affine representations and flat pseudo-Riemannian manifolds.
\newblock In \emph{Handbook of Pseudo-Riemannian Geometry and Supersymmetry}, pp.~731--817. European Mathematical Society, 2010.
\newblock \href{https://doi.org/10.4171/079-1/22}{doi:10.4171/079-1/22}.

\bibitem{Baues2014Torus}
O.~Baues.
\newblock The deformation of flat affine structures on the two-torus.
\newblock In \emph{Handbook of Teichm\"uller Theory}, Vol.~IV, IRMA Lectures in Mathematics and Theoretical Physics 19, pp.~461--537. European Mathematical Society, 2014.
\newblock \href{https://doi.org/10.4171/117-1/13}{doi:10.4171/117-1/13}.

\bibitem{BaGo2005}
O.~Baues and W.~M. Goldman.
\newblock Is the deformation space of complete affine structures on the 2-torus
  smooth?
\newblock In {\em Geometry and Dynamics}, volume 389 of {\em Contemporary
  Mathematics}, pages 69--89. American Mathematical Society, Providence, RI,
  2005.
\newblock
  \href{https://doi.org/10.1090/conm/389/07272}{doi:10.1090/conm/389/07272}.

\bibitem{Burde}
D.~Burde.
\newblock Left-symmetric algebras, or pre-lie algebras in geometry and physics.
\newblock {\em Central European Journal of Mathematics}, 4(3):323--357, 2006.

\bibitem{Cal}
E.~Calabi.
\newblock On compact {R}iemannian manifolds with constant curvature {I}.
\newblock {\em AMS Proc. Sympos. Pure Math.}, III:155--180, 1961.

\bibitem{FGH1981}
D.~Fried, W.~M. Goldman, and M.~W. Hirsch.
\newblock Affine manifolds with nilpotent holonomy.
\newblock \emph{Comment. Math. Helv.}, 56:487--523, 1981.
\newblock \href{https://doi.org/10.1007/BF02566225}{doi:10.1007/BF02566225}.

\bibitem{GoldmanHirsch1984}
W.~M. Goldman and M.~W. Hirsch.
\newblock The radiance obstruction and parallel forms on affine manifolds.
\newblock \emph{Trans. Amer. Math. Soc.}, 286(2):629--649, 1984.
\newblock \href{https://doi.org/10.1090/S0002-9947-1984-0760977-7}{doi:10.1090/S0002-9947-1984-0760977-7}.

\bibitem{GM1990}
W.~M. Goldman and J.~J. Millson.
\newblock The homotopy invariance of the {Kuranishi} space.
\newblock \emph{Illinois J. Math.}, 34(2):337--367, 1990.
\newblock \href{https://doi.org/10.1215/ijm/1255988270}{doi:10.1215/ijm/1255988270}.

\bibitem{Goldman2022}
W.~M. Goldman.
\newblock {\em Geometric Structures on Manifolds}, volume 227 of {\em Graduate
  Studies in Mathematics}.
\newblock American Mathematical Society, 2022.

\bibitem{Goldman2025TwistedCubic}
W.~M. Goldman.
\newblock Affine structures on surfaces and the twisted cubic cone.
\newblock {\em Contemporary Mathematics}, 811:83--92, 2025.
\newblock \href{https://doi.org/10.1090/conm/811/16239}{doi:10.1090/conm/811/16239}.

\bibitem{Goldschmidt1985}
H.~Goldschmidt.
\newblock Duality theorems in deformation theory.
\newblock \emph{Trans. Amer. Math. Soc.}, 292(1):1--49, 1985.
\newblock \href{https://doi.org/10.1090/S0002-9947-1985-0805952-X}{doi:10.1090/S0002-9947-1985-0805952-X}.

\bibitem{GH}
P.~Griffiths and J.~Harris.
\newblock {\em Principles of Algebraic Geometry}.
\newblock John Wiley \& Sons, Inc., New York, 1978.

\bibitem{HanoMorimoto1955}
J.-I. Hano and A.~Morimoto.
\newblock Note on the group of affine transformations of an affinely connected manifold.
\newblock \emph{Nagoya Math. J.}, 8:71--81, 1955.
\newblock \href{https://doi.org/10.1017/S0027763000023187}{doi:10.1017/S0027763000023187}.

\bibitem{Survey}
I.~Kaygorodov, M.~Khrypchenko, and P.~P{\'a}ez-Guill{\'a}n.
\newblock The geometric classification of non-associative algebras: a survey.
\newblock {\em Communications in Mathematics}, 32(2):185--284, 2024.

\bibitem{KoBook}
K.~Kodaira.
\newblock {\em Complex manifolds and deformation of complex structures}.
\newblock Springer, Berlin Heidelberg, 2005.

\bibitem{KodS12}
K.~Kodaira and D.~C. Spencer.
\newblock On deformations of complex analytic structures, {I} and {II}.
\newblock \emph{Ann. of Math.}, 67, issues 2 and 3, 1958.
\newblock \href{https://doi.org/10.2307/1970009}{Part I} and \href{https://doi.org/10.2307/1969867}{Part II}.

\bibitem{KodS3}
K.~Kodaira and D.~C. Spencer.
\newblock On deformations of complex analytic structures, {III}. Stability theorems for complex structures.
\newblock {\em Ann. of Math.}, 71(1):43--76, 1960.
\newblock \href{https://doi.org/10.2307/1969879}{doi:10.2307/1969879}.

\bibitem{KostantSullivan1975}
B.~Kostant and D.~Sullivan.
\newblock The Euler characteristic of an affine space form is zero.
\newblock \emph{Bull. Amer. Math. Soc.}, 81(5):937--938, 1975.
\newblock \href{https://doi.org/10.1090/S0002-9904-1975-13896-1}{doi:10.1090/S0002-9904-1975-13896-1}.

\bibitem{Kul72}
R.~Kulkarni.
\newblock On the {B}ianchi identities.
\newblock {\em Math. Ann.}, 199:175--204, 1972.

\bibitem{Lab05}
M.-L. Labbi.
\newblock Double forms, curvature structures and the (p,q)-curvatures.
\newblock {\em Transactions of the American Mathematical Society},
  357(10):3971--3992, 2005.

\bibitem{LiLiuPrimitiveI}
M.~Li and K.~Liu.
\newblock \emph{Right Primitive Cohomology of Affine Manifolds: I}.
\newblock Submitted manuscript.

\bibitem{LiuZ}
K.~Liu and S.~Zhu.
\newblock Global methods of solving equations on manifolds.
\newblock \emph{Surveys in Differential Geometry}, 23(1):241--276, 2018.
\newblock \href{https://doi.org/10.4310/SDG.2018.v23.n1.a6}{doi:10.4310/SDG.2018.v23.n1.a6}.

\bibitem{Moolgavkar1975}
S.~H. Moolgavkar.
\newblock On the existence of a universal germ of deformations for elliptic pseudogroup structures on compact manifolds.
\newblock \emph{Trans. Amer. Math. Soc.}, 212:173--197, 1975.
\newblock \href{https://doi.org/10.1090/S0002-9947-1975-0458515-6}{doi:10.1090/S0002-9947-1975-0458515-6}.

\bibitem{MK}
J.~Morrow and K.~Kodaira.
\newblock {\em Complex Manifolds}.
\newblock AMS Chelsea Publishing, Providence, RI, 2006.
\newblock \href{https://doi.org/10.1090/chel/355}{doi:10.1090/chel/355}.

\bibitem{Ngo1969}
Ng\^o Van Qu\^e.
\newblock Nonabelian Spencer cohomology and deformation theory.
\newblock \emph{J. Differential Geom.}, 3:165--211, 1969.
\newblock \href{https://doi.org/10.4310/jdg/1214428825}{doi:10.4310/jdg/1214428825}.

\bibitem{Shi86}
H.~Shima.
\newblock Vanishing theorems for compact {H}essian manifolds.
\newblock \emph{Ann. Inst. Fourier (Grenoble)}, 36(3):183--205, 1986.
\newblock \href{https://doi.org/10.5802/aif.1065}{doi:10.5802/aif.1065}.

\bibitem{Shi}
H.~Shima.
\newblock {\em The Geometry of Hessian Structure}.
\newblock World Scientific Publishing Co. Pte. Ltd., Singapore, 2007.

\bibitem{Sp60}
D.~C. Spencer.
\newblock {\em Some remarks on perturbation of structure. Analytic functions.},
  pages 67--78.
\newblock Number~24 in Princeton Math. Ser. Princeton University Press,
  Princeton, NJ, 1960.

\bibitem{Sp1}
D.~C. Spencer.
\newblock Deformation of structures on manifolds defined by transitive, continuous pseudogroups. Part I. Infinitesimal deformations of structure.
\newblock \emph{Ann. of Math.}, 76(2):306--398, 1962.
\newblock \href{https://doi.org/10.2307/1970277}{doi:10.2307/1970277}.

\bibitem{Sp1b}
D.~C. Spencer.
\newblock Deformation of structures on manifolds defined by transitive, continuous pseudogroups. Part II. Deformations of structure.
\newblock \emph{Ann. of Math.}, 76(3):399--445, 1962.
\newblock \href{https://doi.org/10.2307/1970367}{doi:10.2307/1970367}.

\bibitem{Sp2}
D.~C. Spencer.
\newblock Deformation of structures on manifolds defined by transitive, continuous pseudogroups. Part III. Structures defined by elliptic pseudogroups.
\newblock \emph{Ann. of Math.}, 81(2):389--450, 1965.
\newblock \href{https://doi.org/10.2307/1970623}{doi:10.2307/1970623}.

\bibitem{Stroppel2006}
M.~Stroppel.
\newblock \emph{Locally Compact Groups}.
\newblock EMS Textbooks in Mathematics. European Mathematical Society, 2006.
\newblock \href{https://doi.org/10.4171/016}{doi:10.4171/016}.

\bibitem{Weil}
A.~Weil.
\newblock {\em Introduction \`a l'\'Etude des Vari\'et\'es K\"ahl\'eriennes}.
\newblock Hermann \& Cie., Paris, 1958.

\bibitem{Wells}
R.~O. Wells.
\newblock {\em Differential Analysis on Complex Manifolds}.
\newblock Springer Science + Business Media, LLC, New York, 3rd edition, 2008.

\bibitem{Wolf}
J.~A. Wolf.
\newblock {\em Spaces of Constant Curvature}.
\newblock AMS Chelsea Publishing, 6th edition, 2011.

\end{thebibliography}
\end{document}